\documentclass[11pt,reqno]{amsart}
\usepackage[T1]{fontenc}
\usepackage{lmodern,amsmath,amssymb,mathtools,mathrsfs,booktabs,xcolor}
\usepackage[expansion=false]{microtype}
\usepackage[a4paper,textwidth=162mm,textheight=239mm,headheight=14pt,headsep=7mm]{geometry}
\usepackage[unicode,hidelinks,
pdfauthor={Lina Ji, Xu Yang, Wenjing Zhang, Xiaowen Zhou},
pdftitle={A Sharp Threshold for Pathwise Uniqueness in the Stochastic Heat Equation with Stable Branching}]{hyperref}
\usepackage{bookmark}
\numberwithin{equation}{section}
\newtheorem{theorem}{Theorem}[section]
\newtheorem{proposition}[theorem]{Proposition}
\newtheorem{lemma}[theorem]{Lemma}

\newtheorem{definition}[theorem]{Definition}
\theoremstyle{remark}
\newtheorem{remark}[theorem]{Remark}
\newcommand{\E}{\mathbb E}
\newcommand{\Prob}{\mathbb P}
\newcommand{\R}{\mathbb R}
\newcommand{\1}{\mathbf{1}}
\newcommand{\dd}{\mathrm{d}}
\newcommand{\MF}{\mathcal M_F(\R)}
\newcommand{\doi}[1]{\href{https://doi.org/#1}{\texttt{doi:#1}}}
\DeclareMathOperator{\supp}{supp}
\DeclareMathOperator{\Var}{Var}
\DeclareMathOperator{\Cov}{Cov}
\DeclareMathOperator{\dist}{dist}
\allowdisplaybreaks[2]
\def\beqlb{\begin{eqnarray}}\def\eeqlb{\end{eqnarray}}
\def\beqnn{\begin{eqnarray*}}\def\eeqnn{\end{eqnarray*}}

\title[Pathwise Uniqueness with Stable Branching]{A Sharp Threshold for Pathwise Uniqueness in the Stochastic Heat Equation with Stable Branching}
\makeatletter
\renewcommand{\@setauthors}{%
  \begin{center}
    \normalfont\normalsize\authors
  \end{center}}
\makeatother
\author[L. Ji, X. Yang, W. Zhang and X. Zhou]{%
  {\itshape Communicated by}\hyperlink{note-ai}{\textsuperscript{\P}}\\[5pt]
  \large
  Lina Ji\hyperlink{note-ji}{\textsuperscript{*}}\qquad
  Xu Yang\hyperlink{note-yang}{\textsuperscript{\textdagger}}\qquad
  Wenjing Zhang\hyperlink{note-zhang}{\textsuperscript{\textdaggerdbl}}\qquad
  Xiaowen Zhou\hyperlink{note-zhou}{\textsuperscript{\S}}}
\thanks{\hangindent=\parindent\leavevmode
  \llap{\hypertarget{note-ji}{\textsuperscript{*}}\,}%
  \textls[-22]{MSU-BIT-SMBU Joint Research Center of Applied Mathematics,
  Shenzhen MSU-BIT University, Shenzhen, China.}\\
  \href{mailto:jiln@smbu.edu.cn}{\texttt{jiln@smbu.edu.cn}}\nopunct}
\thanks{\hangindent=\parindent\leavevmode
  \llap{\hypertarget{note-yang}{\textsuperscript{\textdagger}}\,}%
  School of Mathematics and Information Science, North Minzu University, Yinchuan, China.\\
  \href{mailto:xuyang@mail.bnu.edu.cn}{\texttt{xuyang@mail.bnu.edu.cn}}\nopunct}
\thanks{\hangindent=\parindent\leavevmode
  \llap{\hypertarget{note-zhang}{\textsuperscript{\textdaggerdbl}}\,}%
  School of Mathematical Sciences, Beijing Normal University, Beijing, China.\\
  \href{mailto:zhangwenjing@mail.bnu.edu.cn}{\texttt{zhangwenjing@mail.bnu.edu.cn}}\nopunct}
\thanks{\hangindent=\parindent\leavevmode
  \llap{\hypertarget{note-zhou}{\textsuperscript{\S}}\,}%
  Department of Mathematics and Statistics, Concordia University, Montreal, Canada.\\
  \href{mailto:xiaowen.zhou@concordia.ca}{\texttt{xiaowen.zhou@concordia.ca}}\nopunct}
\thanks{\hangindent=\parindent\leavevmode
  \llap{\hypertarget{note-ai}{\textsuperscript{\P}}\,}%
  \textit{Use of AI.}
  ChatGPT (OpenAI) contributed the main idea and the development of the proofs, including the use of the
  geometric mean of two local martingales at the critical index and the construction based on
  changing the size of a single Poisson mark above that index. We also used ChatGPT to
  check estimates, review the literature and help write and revise the manuscript.
  We take responsibility for the mathematical arguments and all other content of the paper.}

\begin{document}
\begin{abstract}
We study nonnegative solutions of the one-dimensional stochastic heat equation driven by spectrally positive $\alpha$-stable noise with coefficient $u^{1/\alpha}$. We identify a critical index $\alpha_c$
as the unique value at which the lowest eigenvalue of a killed Ornstein--Uhlenbeck operator equals one. 
For $1<\alpha\le\alpha_c$, pathwise uniqueness holds for every finite initial measure. For $\alpha_c<\alpha<2$, every nonzero finite initial measure admits two solutions that are driven by the same Poisson random measure and differ with
positive probability. At the critical index we control the contribution of small densities by the loss of mass in the geometric mean of two
local martingales. Above the critical index we change the size of one Poisson mark at a time. A growth estimate for ordered solutions and a second moment bound show that the regularized solutions cannot be Cauchy in probability on the given noise space.
		
	\end{abstract}
	\maketitle

	\section{Introduction}
	
	In this paper, we study pathwise uniqueness among nonnegative solutions of the stochastic heat
	equation
	\begin{equation}\label{spde}
		\frac{\partial u_t(x)}{\partial t}
		=\frac12\Delta u_t(x)+u_t(x)^{1/\alpha}\dot L(t,x),
		\qquad t>0,\quad x\in\R,
	\end{equation}
	where the initial state $\mu$ is a finite nonnegative measure on $\R$.
	Here $1<\alpha<2$ and $\dot L$ is an $\alpha$-stable space--time
	white noise without negative jumps. More precisely, let $N$ be a
	Poisson random measure on $(0,\infty)\times\R\times(0,\infty)$
	with intensity $\dd s\,\dd y\,\nu(\dd z)$, where
	\[
	\nu(\dd z)=c_\alpha z^{-1-\alpha}\,\dd z,\qquad
	c_\alpha=\frac{\alpha(\alpha-1)}{\Gamma(2-\alpha)}.
	\]
	We assume that $N$ is adapted to $(\mathcal F_t)_{t\ge0}$ and that, for each $s\ge0$,
	the restriction of $N$ to $(s,\infty)\times\R\times(0,\infty)$ is independent
	of $\mathcal F_s$. Writing $\widetilde N$ for
	the compensated measure, we have formally
	\begin{equation}\label{L}
		\dot L(t,x)\,\dd t\,\dd x
		=\int_0^\infty z\,\widetilde N(\dd t,\dd x,\dd z).
	\end{equation}
	
	For $\alpha=2$ and Gaussian space--time white noise, the corresponding
	equation describes the density of
	one-dimensional super-Brownian motion with quadratic branching.
	Konno and Shiga~\cite{KS} and Reimers~\cite{Reimers} established
	weak existence, and uniqueness in law among nonnegative solutions
	follows from the Laplace functional of super-Brownian motion.
	Pathwise uniqueness in this class remained open for several decades.
	Li and Sun~\cite{LS} recently constructed two distinct nonnegative
	solutions driven by the same white noise with the common initial
	function $u_0(x)=(1-|x|)_+$.
	
	For $1<\alpha<2$, Mytnik~\cite[Theorem~1.6]{Mytnik} proved weak
	existence and uniqueness in law for \eqref{spde} and identified
	the corresponding measure-valued process as super-Brownian motion
	with branching mechanism $\lambda\mapsto\lambda^\alpha$.
	For noise coefficients $u^\beta$ with $1/\alpha<\beta<1$,
	Maitra~\cite[Theorem~1.3]{Maitra} proved uniqueness in law for
	finite initial measures.
	
	For the coefficient $u^{1/\alpha}$, Mytnik and Perkins~\cite{MP03} used the mild form
	of \eqref{spde} to show that, at each fixed $t>0$, the super-Brownian measure $X_t$
	almost surely has a continuous density. Fleischmann, Mytnik and Wachtel~\cite{FMW} identified
	$2/\alpha-1$ as the optimal local H\"older exponent on every open
	interval of positive mass. Mytnik and Wachtel~\cite{MW} studied the
	multifractal structure of the density. For a broader class of
	stochastic heat equations driven by stable noise,
	Hughes~\cite{Hughes25} established a stochastic integral
	representation of the density and associated moment estimates.
	
	Combining spatial H\"older estimates with a Yamada--Watanabe
	argument, Yang and Zhou~\cite{YZ} proved pathwise uniqueness for
	\eqref{spde} when $1<\alpha<\sqrt{5}-1$. Our aim is to determine
	precisely for which $\alpha\in(1,2)$ pathwise uniqueness holds.
	
	Since super-Brownian motion with stable branching acquires atoms
	at jump times, we adopt a measure-valued formulation of \eqref{spde}.
	Following Mytnik~\cite[Definition~1.3]{Mytnik}, we use the term
	\emph{weak solution} in the probabilistic sense. Let $\MF$ denote
	the space of finite nonnegative Borel measures on $\R$ endowed
	with the topology of weak convergence, and let $\mathcal S(\R)$
	denote the Schwartz space on $\R$. For $\mu\in\MF$ and a bounded
	Borel function $\phi$, write $\mu(\phi)=\int_\R\phi(x)\,\mu(\dd x)$.
	
	\begin{definition}\label{def:solution}
		A weak solution of \eqref{spde} with initial state $\mu\in\MF$
		is a pair $(X,N)$ on a filtered probability space
		$(\Omega,\mathcal F,(\mathcal F_t)_{t\ge0},\Prob)$ satisfying
		the usual conditions, where $N$ is as in \eqref{L} and $X$ is an
		adapted c\`adl\`ag $\MF$-valued process with $X_0=\mu$ a.s.
		We require $X$ to admit a nonnegative predictable density $u$
		in the sense that
		\[
		X_{s-}(\dd y)=u_s(y)\,\dd y
		\quad\text{for }\Prob(\dd\omega)\,\dd s
		\text{-almost every }(\omega,s).
		\]
		Moreover, for each $\phi\in\mathcal S(\R)$, almost surely for all
		$t\ge0$,
		\begin{equation}\label{eq:spde}
			\begin{aligned}
				X_t(\phi)
				&=\mu(\phi)+\tfrac12\int_0^t X_s(\phi'')\,\dd s\\
				&\quad+\int_{(0,t]\times\R\times(0,\infty)}
				\phi(y)u_s(y)^{1/\alpha}z\,
				\widetilde N(\dd s,\dd y,\dd z).
			\end{aligned}
		\end{equation}
	\end{definition}
	
	The stochastic integral in \eqref{eq:spde} is well defined since
	$\phi$ is bounded and the total mass process has c\`adl\`ag paths.
	By a smooth cutoff approximation and localization of the total
	mass, one may equivalently take $\phi\in C_c^\infty(\R)$ in
	Definition~\ref{def:solution}.
	
	We say that \emph{pathwise uniqueness} holds for \eqref{spde}
	with initial state $\mu$ if any two weak solutions $(X^1,N)$ and
	$(X^2,N)$ starting from $\mu$ and defined on the same filtered probability space  satisfy
	\[
	\Prob\{X_t^1=X_t^2\text{ for all }t\ge0\}=1.
	\]
	
	We can now state our main result.
	
	\begin{theorem}\label{thm:main}
		There exists a unique critical index $\alpha_c\in(1,2)$ with the
		following properties.
		\begin{enumerate}
			\item[\rm (i)] If $1<\alpha\le\alpha_c$, pathwise uniqueness holds
			for \eqref{spde} with any initial state $\mu\in\MF$.
			\item[\rm (ii)] If $\alpha_c<\alpha<2$, then for every nonzero
			$\mu\in\MF$ there exist two weak solutions $X^1$ and $X^2$ of
			\eqref{spde} with initial state $\mu$ on the same filtered
			probability space, driven
			by the same Poisson random measure $N$, such that
			\begin{equation}\label{eq:separation-times}
				\int_1^3\Prob\{X_s^1\ne X_s^2\}\,\dd s>0.
			\end{equation}
		\end{enumerate}
		For $\mu=0$, the zero process is the unique solution for every
		$1<\alpha<2$.
	\end{theorem}
	
	\begin{remark}
		The critical index in Theorem~\ref{thm:main} satisfies
		\begin{equation}\label{eq:enclosure}
			1.91668358684080516<\alpha_c<1.91668358684080517.
		\end{equation}
		We obtain these bounds in Section~\ref{sec:cert} using the spectral
		characterization below.
	\end{remark}
	
	The two solutions in Theorem~\ref{thm:main}{\rm (ii)} have the
	same law by
	Proposition~\ref{prop:marginal}. By Tonelli's theorem,
	\eqref{eq:separation-times} means that with positive probability
	they differ on a set of times in $[1,3]$ of positive Lebesgue
	measure. This holds even when $\mu$ is a single unit point mass.
	
	\pagebreak[3]
	\subsection{Spectral characterization of the critical index}
	
	To characterize $\alpha_c$, we start from the Laplace functional
	of super-Brownian motion with stable branching. Let $(P_t)_{t\ge0}$
	denote the Brownian  semigroup on $\R$ with generator $\tfrac12\Delta$.
	For $\mu\in\MF$ and any bounded nonnegative Borel function $f$ on
	$\R$, we have
	\[
	\E_\mu\big[\exp\{-X_t(f)\}\big]
	=\exp\{-\mu(V_t(f))\},\qquad t\ge0,
	\]
	where $\E_\mu$ denotes expectation for $X_0=\mu$ and
	$(V_t(f))_{t\ge0}$ is the unique nonnegative solution of
	\begin{equation}\label{eq:absorption}
		V_t(f)=P_t f-\int_0^t P_{t-s}\big(V_s(f)^\alpha\big)\,\dd s.
	\end{equation}
	See Ren, Song and Yang~\cite[(2.6)--(2.7)]{RSY} for this
	representation and Proposition~\ref{prop:marginal} below for its
	conditional form in the filtration of Definition~\ref{def:solution}.
	
	For $\mu\in\MF$, we similarly denote by $V_t(\mu)$
	the unique nonnegative solution of \eqref{eq:absorption}
	with $P_t f$ replaced by
	\[
	P_t\mu(x)=\int_\R p_t(x-y)\,\mu(\dd y),
	\]
	where $p_t$ is the heat kernel of $\tfrac12\Delta$.
	See Mytnik~\cite[Lemma~2.1]{Mytnik}. For $\lambda>0$, write $V_t^\lambda=V_t(\lambda\delta_0)$,
	where $\delta_0$ is the unit mass at the origin.
	By Lemma~\ref{lem:comparison} and the uniform upper bound in
	Section~\ref{sec:point-source},
	for each $x\in\R$, $V_1^\lambda(x)$ increases to a finite
	limit as $\lambda\to\infty$. We denote this limit by
	\[
	F_\alpha(x):=\lim_{\lambda\to\infty}V_1^\lambda(x).
	\]
	The function $F_\alpha$ is the time-one profile of the
	very singular solution of the heat equation with
	absorption~\cite{BPT,KP}.
	To estimate $F_\alpha-V_1^\lambda$, we write the equation in similarity variables
	and linearize the absorption term $v^\alpha$ at $v=F_\alpha$. This leads us to
	consider the Ornstein--Uhlenbeck process with killing rate $\alpha F_\alpha^{\alpha-1}$.
	Let $m$ be the standard Gaussian measure on $\R$.
	The negative of the generator of the killed Ornstein–Uhlenbeck process is the self-adjoint operator 
	\[
	K_\alpha=-\frac12\partial_{xx}+\frac{x}{2}\partial_x
	+\alpha F_\alpha^{\alpha-1}
	\]
	on $L^2(m)$. Its lowest eigenvalue is given by
	\begin{equation}\label{eq:lambda}
		\Lambda_\alpha
		=\inf_{\substack{g\in H^1(m)\\ \|g\|_{L^2(m)}=1}}
		\int_\R\left(\frac12|g'|^2
		+\alpha F_\alpha^{\alpha-1}g^2\right)\,\dd m,
	\end{equation}
	where $H^1(m)=\{g\in L^2(m):g'\in L^2(m)\}$ and $g'$ denotes
	the weak derivative. 
	
	In the case of quadratic branching, Mueller, Mytnik and
	Perkins~\cite{MMP} related small positive values of the
	density to the principal eigenvalue of a killed
	Ornstein--Uhlenbeck process. Hughes and Perkins~\cite{HP}
	subsequently showed that the same eigenvalue determines
	the Hausdorff dimension of the boundary of the zero set.
	For stable branching, we show that the corresponding
	eigenvalue determines the threshold for pathwise uniqueness.
	More precisely, by Proposition~\ref{prop:spectral}, the map
	$\alpha\mapsto\Lambda_\alpha$ is continuous and strictly
	decreasing on $(1,2)$. For the two endpoints $\alpha_-<\alpha_+$ in \eqref{eq:enclosure},
	Proposition~\ref{prop:certificate} gives $\Lambda_{\alpha_-}>1>\Lambda_{\alpha_+}$. Thus
	the critical index $\alpha_c$ in Theorem~\ref{thm:main} is the unique solution in $(1,2)$ of
	\[
	\Lambda_{\alpha_c}=1.
	\]
	Equivalently, for each nonzero initial measure, pathwise uniqueness holds
	if and only if $\Lambda_\alpha\ge1$.

	\medskip
	\noindent\emph{Notation.}
	We write $\delta_x$ for the unit mass at $x$ and identify a nonnegative
	function $f$ with the measure $f(x)\,\dd x$. The space of bounded
	nonnegative Borel functions on $\R$ is denoted by $B_b^+(\R)$.
	For $t>0$ let $p_t(x)=(2\pi t)^{-1/2}\exp(-x^2/(2t))$. For a finite
	signed measure $\lambda$, we write
	$P_t\lambda(x)=\int_\R p_t(x-y)\,\lambda(\dd y)$ and
	$(\lambda P_t)(\dd x)=P_t\lambda(x)\,\dd x$, with $\lambda P_0=\lambda$.
	Thus $\lambda(P_t f)=\int_\R f(x)P_t\lambda(x)\,\dd x$ for bounded
	Borel $f$ and $t>0$. We write $\langle f,g\rangle_m=\int fg\,\dd m$.
	Throughout, $c$ and $C$ denote finite positive
	constants that may depend on $\alpha$ and may change from line to line.
	We indicate other dependencies when relevant. For nonnegative $f$ and $g$,
	we write $f\asymp g$ if $cg\le f\le Cg$.
	
	Section~\ref{sec:prelim}  establishes the spectral estimates, locates $\alpha_c$ and proves the pathwise
	uniqueness for $1<\alpha\leq\alpha_c$. In Section~\ref{sec:construction} we construct the
	regularized processes and select the Poisson marks whose sizes we shall vary one at a time.
	The growth and separation estimates in Section~\ref{sec:growth} complete the proof
	of Theorem~\ref{thm:main}.

	\section{The critical index and pathwise uniqueness}\label{sec:prelim}

	We begin by computing the Laplace exponent of the driving noise and deriving a maximal
	inequality for stochastic integrals. For $v\ge0$, integration by parts gives
	\begin{equation}\label{eq:levy}
		\int_0^\infty (e^{-vz}-1+vz)\,\nu(\dd z)=v^\alpha,\qquad
		\int_0^\infty z(1-e^{-vz})\,\nu(\dd z)=\alpha v^{\alpha-1}.
	\end{equation}

	Fix $T>0$. For a real-valued predictable integrand $H(s,y)$, define
	\[
		I_t:=\int_{(0,t]\times\R\times(0,\infty)} zH(s,y)\,
		\widetilde N(\dd s,\dd y,\dd z),\qquad
		B_T:=\E\int_0^T\int_\R |H(s,y)|^\alpha\,\dd y\,\dd s.
	\]

	If $B_T<\infty$, then for every $v>0$,
	\begin{equation}\label{eq:weakLp}
		\Prob\big\{\sup_{t\le T}|I_t|>v\big\}\le 1\wedge(Cv^{-\alpha}B_T),
		\qquad \E\sup_{t\le T}|I_t|\le C B_T^{1/\alpha}.
	\end{equation}
	To see this, we split $I$ according as $z|H|\le v$ or $z|H|>v$. The expected quadratic
	variation of the first integral up to time $T$ is at most $Cv^{2-\alpha}B_T$.
	For the second integral, the expected total variation on $[0,T]$, including the contribution
	of the compensator, is at most $Cv^{1-\alpha}B_T$. Applying Doob's $L^2$ inequality
	to the first integral and Markov's inequality to the second, both at level $v/2$, we obtain
	the first bound in \eqref{eq:weakLp}. Integration over $v>0$ gives the second. The same
	argument applies to any predictable integrand bounded in absolute value by $z|H(s,y)|$.

	\subsection{The Laplace functional of a solution}

	For $\mu\in\MF$, Mytnik~\cite[Lemma~2.1]{Mytnik} gives existence and uniqueness
	of the nonnegative solution of \eqref{eq:absorption} with initial measure $\mu$.
	For $t>0$ this solution is of class $C^{1,2}$ and satisfies
	\[
		\partial_t V_t(\mu)=\tfrac12\Delta V_t(\mu)-V_t(\mu)^\alpha,\qquad
		V_t(\mu)(x)\,\dd x\Rightarrow\mu\quad\text{as }t\downarrow0.
	\]

	\begin{lemma}\label{lem:comparison}
		For $\mu_1,\mu_2\in\MF$ and $s,t>0$,
		\[
			V_t(V_s(\mu_1))=V_{t+s}(\mu_1),\qquad 0\le V_t(\mu_1+\mu_2)-V_t(\mu_1)\le V_t(\mu_2)\le P_t\mu_2 .
		\]
		For bounded nonnegative Borel functions $f,g$ on $\R$ and $t>0$,
		\begin{equation}\label{eq:comparison}
			(V_t(f)-V_t(g))_+\le P_t\big((f-g)_+\big).
		\end{equation}
	\end{lemma}
	\begin{proof}
		The inequalities for $\mu_1,\mu_2$ follow from Mytnik~\cite[Lemmas~2.1(b) and~2.6]{Mytnik}.
		To prove the semigroup identity, we split \eqref{eq:absorption} at time $s$ to obtain
		\[
			V_{s+t}(\mu_1)=P_t V_s(\mu_1)
			-\int_0^t P_{t-r}\big(V_{s+r}(\mu_1)^\alpha\big)\,\dd r.
		\]
		Uniqueness with initial datum $V_s(\mu_1)$ gives the semigroup identity.

		For bounded nonnegative Borel functions, monotonicity of $V_s$ follows
		from the Laplace functional with initial measure $\delta_x$ \cite[(2.6)]{RSY}.
		To prove \eqref{eq:comparison}, we subtract \eqref{eq:absorption} for $g$ from the same
		equation for $f\vee g$. Since $V_s(f\vee g)\ge V_s(g)$, the integral enters
		with a nonpositive sign and we obtain
		\[
			(V_t(f)-V_t(g))_+
			\le V_t(f\vee g)-V_t(g)
			\le P_t\big((f\vee g)-g\big)=P_t\big((f-g)_+\big).\qedhere
		\]
	\end{proof}

	For bounded nonnegative Borel $f$, the same differential equation holds at positive times.
	Indeed, \eqref{eq:comparison} gives $0\le V_t(f)\le\|f\|_\infty$. Differentiating
	the heat kernel in \eqref{eq:absorption} and using $\|\partial_x p_s\|_1\le Cs^{-1/2}$,
	we see that $\partial_x V_t(f)$ is bounded on each strip $[\varepsilon,T]\times\R$,
	$0<\varepsilon<T$. To differentiate once more, we restart the equation at $\varepsilon/2$.
	Since $\partial_x(V_s(f)^\alpha)$ is bounded for $\varepsilon/2\le s\le T$,
	we can put one derivative on $V_s(f)^\alpha$ and the other on the heat kernel.
	Differentiation in time now gives $\partial_t V_t(f)=\tfrac12\Delta V_t(f)-V_t(f)^\alpha$.

	Comparing $V_t(f)$ with the spatially constant solution starting at $\|f\|_\infty$, we have
	\[
		V_t(f)\le\bigl(\|f\|_\infty^{1-\alpha}+(\alpha-1)t\bigr)^{-1/(\alpha-1)},
	\]
	with the usual limiting convention for zero initial data. For $c\ge1$, comparison
	with the supersolution $cV_t(f)$ gives $V_t(cf)\le cV_t(f)$. For two bounded solutions $v,w$
	of \eqref{eq:absorption}, subtraction shows that $v-w$ solves the heat equation with killing
	rate $(v^\alpha-w^\alpha)/(v-w)$, interpreted as $\alpha v^{\alpha-1}$ at $v=w$.

	For the Laplace functional and first moment of a superprocess, see Li~\cite[Chapter~2]{Li}
	and Ren, Song and Yang~\cite[(2.6)--(2.7) and Proposition~2.1]{RSY}. In our setting
	the branching mechanism is purely local and has derivative zero at the origin, so the first
	moment semigroup is $(P_t)_{t\ge0}$. When we compare two solutions driven by the same noise,
	the $\sigma$-field $\mathcal F_s$ of Definition~\ref{def:solution} contains the
	histories of both solutions up to time $s$. We shall therefore need both
	formulas conditional on this common $\sigma$-field.

	\begin{proposition}\label{prop:marginal}
		For every solution $X$ of \eqref{eq:spde}, $0\le s\le t$ and $f\in B_b^+(\R)$, we have
		\begin{equation}\label{eq:conditional}
			\E[e^{-X_t(f)}\mid\mathcal F_s]=e^{-X_s(V_{t-s}(f))},
			\qquad \E[X_t(f)\mid\mathcal F_s]=X_s(P_{t-s}f).
		\end{equation}
		In particular, the law of the measure-valued process is determined by its initial measure.
	\end{proposition}
	\begin{proof}
		We use the martingale problem of Mytnik~\cite[(1.8) and the proof of Theorem~1.6]{Mytnik}.
		For $\phi=\varepsilon+\phi_0$, where $\varepsilon>0$ and $\phi_0\in\mathcal S(\R)$
		is nonnegative, It\^o's formula and \eqref{eq:levy} show that
		\[
			e^{-X_r(\phi)}-e^{-\mu(\phi)}
			-\int_0^r e^{-X_v(\phi)}
			X_v\big(\phi^\alpha-\tfrac12\phi''\big)\,\dd v
		\]
		is an $(\mathcal F_r)$-martingale. To justify the use of the constant $\varepsilon$,
		we first stop when $X_v(1)$ exceeds $n$ and replace $\varepsilon$
		by $\varepsilon\chi(\cdot/R)$, where $\chi\in C_c^\infty(\R)$, $0\le\chi\le1$
		and $\chi=1$ near zero. By \eqref{eq:weakLp} applied to the stopped stochastic integral,
		we may let $R\to\infty$. We may then let $n\to\infty$, since the exponential is bounded
		by one and the drift integrand by $C_\phi X_v(1)e^{-\varepsilon X_v(1)}$.

		Fix $B\in\mathcal F_s$ with $\Prob(B)>0$. For $t\ge s$, $r\ge0$ and $C\in\mathcal F_t$,
		the increment of this martingale over $[t,t+r]$ has mean zero when multiplied
		by $\1_{B\cap C}$, since $B\cap C\in\mathcal F_t$. Hence under $\Prob(\cdot\mid B)$
		the shifted process $(X_{s+r})_{r\ge0}$ solves the same martingale problem with initial
		state $X_s$. Disintegrating the shifted path law with respect to $X_s$ preserves these
		identities, first at rational times for a countable dense family of tests and then
		by right continuity and approximation. By uniqueness of the martingale problem,
		the resulting conditional law is that of super-Brownian motion started from $X_s$.
		We apply the Laplace functional and first moment formulas at time $t-s$ under
		this law. Integrating over the distribution of $X_s$ under $\Prob(\cdot\mid B)$
		and multiplying by $\Prob(B)$ gives \eqref{eq:conditional}, since $B$ was arbitrary.
		Uniqueness in law is also part of Mytnik~\cite[Theorem~1.6]{Mytnik}.
	\end{proof}

	\subsection{The point source and the spectral exponent}\label{sec:point-source}

	Write $F=F_\alpha$. For the heat equation with a Dirac mass as initial datum,
	see Brezis and Friedman~\cite{BF}. For fixed $t,\lambda>0$, the function
	$(s,y)\mapsto t^{1/(\alpha-1)}V_{ts}^\lambda(\sqrt t\,y)$ solves \eqref{eq:absorption}
	with initial measure $\lambda t^{1/(\alpha-1)-1/2}\delta_0$. Uniqueness and evaluation
	at $(s,y)=(1,x/\sqrt t)$ give
	\begin{equation}\label{eq:scal}
		V_t^\lambda(x)=t^{-1/(\alpha-1)}V_1^{\lambda t^{1/(\alpha-1)-1/2}}(x/\sqrt t).
	\end{equation}

	By Mytnik~\cite[Lemma~2.1(d)]{Mytnik}, $V_t(\lambda p_\eta)$ converges pointwise
	to $V_t^\lambda$ as $\eta\downarrow0$ for each $t>0$. Near time zero, \eqref{eq:absorption}
	and Lemma~\ref{lem:comparison} give, uniformly in $\eta>0$,
	\[
		\|\lambda p_{s+\eta}-V_s(\lambda p_\eta)\|_1
		\le \lambda^\alpha\int_0^s\|p_{r+\eta}\|_\alpha^\alpha\,\dd r
		\le C\lambda^\alpha s^{(3-\alpha)/2},
	\]
	since $\|p_t\|_\alpha^\alpha=Ct^{(1-\alpha)/2}$. For fixed $t>0$ and $0<\eta\le t/2$,
	we have $V_{t/2}(\lambda p_\eta)\le\lambda p_{t/2+\eta}\le\sqrt2\lambda p_t$.
	Thus convergence holds in $L^1(\R)$ at time $t/2$, and \eqref{eq:comparison} on the remaining
	half of the interval gives uniform convergence at time $t$.

	We shall also need the approximation
	\[
		V_t(\lambda p_\eta+g)(x)\longrightarrow V_t(\lambda\delta_0+g)(x),
		\qquad \eta\downarrow0,\quad g\in B_b^+(\R).
	\]
	For integrable $g$ the same argument applies with $P_{t/2}g$ added to the dominating function.
	For general $g$ we define the right-hand side by monotone approximation with $g\1_{[-j,j]}$
	as $j\uparrow\infty$. By \eqref{eq:comparison}, the error on the left is bounded uniformly
	in $\eta$ by $P_t(g\1_{[-j,j]^c})(x)\to0$.

	Fix $1/4<d<1/2$. For $C$ sufficiently large, $Ct^{-1/(\alpha-1)}e^{-d x^2/t}$
	is a supersolution. Indeed, its residual divided by the function and multiplied by $t$ is
	\[
		-\frac{1}{\alpha-1}+d+(d-2d^2)x^2/t
		+C^{\alpha-1}e^{-(\alpha-1)d x^2/t}.
	\]
	Since $d-2d^2>0$, the first three terms have nonnegative sum for $x^2/t$ large.
	For bounded $x^2/t$ we can make the last term as large as needed by increasing $C$.
	For each fixed $\lambda$ the supersolution dominates $\lambda p_t$ at sufficiently small times.
	For the lower bound we use the subsolution $b_\lambda(t)p_t(x)$, where
	\[
		b_\lambda(t)^{1-\alpha}=\lambda^{1-\alpha}
		+\frac{2(\alpha-1)}{3-\alpha}(2\pi)^{(1-\alpha)/2}t^{(3-\alpha)/2}.
	\]
	Indeed, $b_\lambda'(t)=-p_t(0)^{\alpha-1}b_\lambda(t)^\alpha$, so
	\[
		(\partial_t-\tfrac12\partial_{xx})(b_\lambda p_t)+(b_\lambda p_t)^\alpha
		= b_\lambda^\alpha p_t\big(p_t^{\alpha-1}-p_t(0)^{\alpha-1}\big)\le0 .
	\]
	Since $b_\lambda(\eta)\le\lambda$, comparison gives
	$b_\lambda(t+\eta)p_{t+\eta}\le V_t(\lambda p_\eta)$. Letting $\eta\downarrow0$ and using
	the supersolution for the upper bound, we obtain
	\[
		b_\lambda(t)p_t(x)\le V_t^\lambda(x)
		\le Ct^{-1/(\alpha-1)}e^{-d x^2/t}.
	\]
	In particular, $F$ is finite and strictly positive. It is even by symmetry.
	For $a>0$ and $x\ge a$, $p_\eta(x)\le p_\eta(2a-x)$. Comparison on $[a,\infty)$ preserves
	this inequality for $V_t(\lambda p_\eta)$. For $0\le y<x$ we take $a=(x+y)/2$. Setting $t=1$
	and letting $\eta\downarrow0$ and then $\lambda\uparrow\infty$, we obtain $F(x)\le F(y)$.

	By \eqref{eq:scal}, $V_t^\lambda(x)$ increases to $t^{-1/(\alpha-1)}F(x/\sqrt t)$ as
	$\lambda\uparrow\infty$. We restart \eqref{eq:absorption} at time $\varepsilon>0$.
	The preceding upper bound allows us to let $\lambda\uparrow\infty$ under the integral.
	Thus $t^{-1/(\alpha-1)}F(x/\sqrt t)$ solves the equation classically for $t>\varepsilon$.
	As $\varepsilon$ is arbitrary, substitution in the differential equation
	and the bounds at $t=1$ give
	\begin{equation}\label{eq:profile}
		c e^{-x^2/2}\le F(x)\le C_d e^{-d x^2},\qquad
		\tfrac12(F''+xF')+\frac{F}{\alpha-1}=F^\alpha .
	\end{equation}
	Integrating
	\[
		(e^{x^2/2}F')'=2e^{x^2/2}F\left(F^{\alpha-1}-\frac{1}{\alpha-1}\right)
	\]
	from zero and using \eqref{eq:profile} again gives $|F'(x)|+|F''(x)|\le C_d(1+x^2)e^{-d x^2}$.
	These bounds are locally uniform in $\alpha$.

	To estimate $F-V_1^\lambda$, we linearize the equation about $F$. Define
	\[
		\mathcal A:=\tfrac12\partial_{xx}-\tfrac x2\partial_x,\qquad
		K_\alpha:=-\mathcal A+W_\alpha,\qquad
		W_\alpha:=\alpha F_\alpha^{\alpha-1}.
	\]
	The measure $m$ is invariant for the Ornstein--Uhlenbeck semigroup generated by $\mathcal A$
	\cite{LMP}. For $f,g\in C_c^\infty(\R)$, we have by integration by parts
	\[
		\langle f,-\mathcal A g\rangle_m
		=\tfrac12\int_\R f'g'\,\dd m .
	\]
	Smooth compactly supported functions are dense in $H^1(m)$ by cutoff and mollification,
	since on compact intervals the Gaussian density is bounded above and away from zero.
	Adding the bounded potential $W_\alpha$ leaves the form domain $H^1(m)$ unchanged.
	Let $\Lambda=\Lambda_\alpha$ be the lowest eigenvalue of $K_\alpha$ and let $\varphi$ be its
	positive eigenfunction, normalized by $\|\varphi\|_{L^2(m)}=1$. Set
	\[
		\rho=\Lambda+\frac12-\frac{1}{\alpha-1},\qquad
		q=\frac{2(\alpha-1)\rho}{3-\alpha}.
	\]

	\begin{proposition}\label{prop:spectral}
		The lowest eigenvalue $\Lambda_\alpha$ is simple, and the map $\alpha\mapsto\Lambda_\alpha$
		is continuous and strictly decreasing on $(1,2)$. Moreover,
		\begin{equation}\label{eq:exponents}
			\rho>0,\qquad 0<q<\alpha-1.
		\end{equation}
		For each $d<1/2$ there is a constant $C_d$ such that
		\begin{equation}\label{eq:deficit}
			0\le F(x)-V_1^\lambda(x)
			\le C_d\lambda^{-q}e^{-d x^2},\qquad x\in\R,\quad \lambda>0.
		\end{equation}
	\end{proposition}

	\begin{proof}
		\emph{Step 1. Bounds on the eigenvalue.}
		Multiplication by the square root of the density of $m$ takes $K_\alpha$
		to $-\partial_{xx}/2+x^2/8-1/4+W_\alpha$ on $L^2(\dd x)$. After addition of a constant
		times $\|g\|_2^2$, the quadratic form controls $\|g'\|_2^2+\|xg\|_2^2$. A normalized
		minimizing sequence is therefore relatively compact in $L^2(\dd x)$ by Rellich's
		theorem on bounded intervals and the bound $\int_{|x|>R}g^2\,\dd x\le R^{-2}\|xg\|_2^2$.
		By lower semicontinuity the infimum is attained. If $g$ is a real minimizer, so is $|g|$.
		At a zero of $|g|$ its derivative would also vanish, and uniqueness for the eigenvalue
		equation would give $|g|\equiv0$. Hence every real minimizer has constant sign.
		Two such functions cannot be orthogonal, so $\Lambda$ is simple.
		Since $W_\alpha$ is even, so is $\varphi$.

		By \eqref{eq:profile}, $e^{x^2/2}F$ is a positive eigenfunction of $-\mathcal A+F^{\alpha-1}$
		with eigenvalue $1/(\alpha-1)-1/2$, which is therefore its lowest eigenvalue.
		Using $\varphi$ as a test function in the variational formula for this operator,
		we obtain $\Lambda\ge 1/(\alpha-1)-1/2+(\alpha-1)\int F^{\alpha-1}\varphi^2\,\dd m$.
		The integral is strictly positive. Differentiating the profile equation shows that
		$e^{x^2/2}F'$ is a nonzero odd eigenfunction of $K_\alpha$ with eigenvalue $1/(\alpha-1)$.
		The derivative bounds above with $d>1/4$ put both functions in the corresponding
		operator domains. Since $\varphi$ is even and $\Lambda$ is simple, the odd
		eigenfunction $e^{x^2/2}F'$ must have eigenvalue strictly greater than $\Lambda$.
		Combining the two bounds, we obtain
		\[
			\frac{1}{\alpha-1}-\frac12<\Lambda<\frac{1}{\alpha-1}.
		\]
		Hence $0<\rho<1/2$ and $0<q<(\alpha-1)/(3-\alpha)<\alpha-1$, which
		proves \eqref{eq:exponents}.

		\emph{Step 2. An upper bound on $F-V_1^\lambda$.}
		Define $U_l:=V_1^{\exp\{l/(\alpha-1)-l/2\}}$ and $D_l:=F-U_l$. By \eqref{eq:scal},
		$U_l(x)=e^{l/(\alpha-1)}V_{e^l}^1(e^{l/2}x)$. Differentiating with respect to $l$, we obtain
		\[
			\partial_l U_l=\tfrac12(U_l''+xU_l')+\tfrac{1}{\alpha-1}U_l-U_l^\alpha.
		\]
		Subtract this equation from \eqref{eq:profile}. To express the equation for $D_l$
		in terms of $\mathcal A$, note that
		\[
			e^{x^2/2}\tfrac12(\partial_{xx}+x\partial_x)(e^{-x^2/2}g)
			=\mathcal A g-\tfrac12g.
		\]
		Thus the operator in the equation for $e^{x^2/2}D_l$ is
		\[
			\frac{1}{\alpha-1}-\frac12-K_\alpha+e_l,\qquad
			e_l=\alpha F^{\alpha-1}-\frac{F^\alpha-U_l^\alpha}{F-U_l},
			\qquad 0\le e_l\le D_l^{\alpha-1} .
		\]
		The quotient is understood by continuity when $U_l=F$. For the upper bound on $e_l$,
		we write the quotient as $\alpha\int_0^1(F-rD_l)^{\alpha-1}\,\dd r$ and use
		$F^{\alpha-1}-(F-rD_l)^{\alpha-1}\le(rD_l)^{\alpha-1}$. The conjugated equation
		holds first on smooth compactly supported tests. These are an operator core by cutoff
		approximation of the Hermite functions and bounded perturbation. The Gaussian bounds give
		continuity in $L^2(m)$, so testing against eigenfunctions yields variation of constants.
		By Dini's theorem $U_l\uparrow F$ uniformly on compact intervals, and hence uniformly
		on $\R$ since $0\le D_l\le F$ and $F$ vanishes at infinity. Thus $\|e_l\|_\infty\to0$.
		The largest eigenvalue of $1/(\alpha-1)-1/2-K_\alpha$ is $-\rho$.
		Applying Gronwall's inequality to the variation of constants formula gives
		\[
			\|e^{x^2/2}D_l\|_{L^2(m)}
			\le C\exp\left\{-\rho l+\int_0^l\|e_v\|_\infty\,\dd v\right\}
			\le Ce^{-\rho l/2},\qquad l\ge0 .
		\]
		The last bound uses $\|e_v\|_\infty\le\rho/2$ for all sufficiently large $v$.
		By Cauchy--Schwarz it also bounds $\|D_l\|_1$.

		To improve the exponent from $\rho/2$ to $\rho$, it suffices to show
		that $\int_0^\infty\|e_v\|_\infty\,\dd v<\infty$. To see this, we drop the nonnegative
		killing rate $(F^\alpha-U_v^\alpha)/(F-U_v)$ in the equation for $D_v$ on $[l,l+1]$.
		The resulting kernel is $e^{1/(\alpha-1)}$ times the Gaussian density with mean
		$e^{1/2}x$ and variance $e-1$. Hence
		\[
			\|D_{l+1}\|_\infty\le C\|D_l\|_1,\qquad
			\|e_{l+1}\|_\infty\le Ce^{-(\alpha-1)\rho l/2}.
		\]
		The last bound is integrable in $l$. Returning to Gronwall's inequality now gives
		$\|e^{x^2/2}D_l\|_{L^2(m)}\le Ce^{-\rho l}$.

		For $l\ge A>0$ we use the same comparison on $[l-A,l]$. The Gaussian density now has mean
		$e^{A/2}x$ and variance $e^A-1$. Applying the Cauchy--Schwarz inequality and the preceding
		bound on $e^{x^2/2}D_{l-A}$, we obtain
		\[
			D_l(x)\le C_A e^{-\rho l}
			\exp\{-e^A x^2/[2(e^A+1)]\},\qquad l\ge A .
		\]
		Choose $A$ so that $e^A/[2(e^A+1)]\ge d$. Since $\lambda=\exp\{l/(\alpha-1)-l/2\}$
		gives $e^{-\rho l}=\lambda^{-q}$, this proves \eqref{eq:deficit} for $l\ge A$.
		For smaller $\lambda$ use \eqref{eq:profile}.

		\emph{Step 3. Dependence on $\alpha$.}
		We first show that the profile equation has at most one positive even solution
		satisfying the Gaussian bounds in \eqref{eq:profile}.
		If two such profiles satisfy $F(0)>G(0)$, then
		\[
			(e^{x^2/2}(F'G-FG'))'=2e^{x^2/2}FG(F^{\alpha-1}-G^{\alpha-1})
		\]
		shows that $F/G$ increases strictly as long as $F>G$, since $F'(0)=G'(0)=0$.
		Thus $F>G$ on $[0,\infty)$. But then $e^{x^2/2}(F'G-FG')$ increases strictly
		from zero and tends to zero by the bounds on $F',G'$ with $d>1/4$. The reverse
		inequality gives the same contradiction. Equal initial values give identical profiles.
		Compactness and the locally uniform Gaussian bounds therefore imply continuity in $\alpha$
		in $C^2_{\rm loc}$ for $F_\alpha$ and in the uniform norm for $W_\alpha$.

		For $v>0$ set
		\[
			\mathcal D_\alpha v=\tfrac12(v''+xv')+
			\frac{2-\alpha}{2(\alpha-1)}\frac{(v')^2}{v}
			+v-\frac{\alpha-1}{\alpha}v^2.
		\]
		Substituting $W_\alpha=\alpha F_\alpha^{\alpha-1}$ in the above expression
		gives $\mathcal D_\alpha W_\alpha=0$ by the profile equation. For $\alpha<b<2$
		we use $\mathcal D_b W_b=0$ to obtain
		\[
			\mathcal D_\alpha W_b
			=(\mathcal D_\alpha-\mathcal D_b)W_b
			=\frac{b-\alpha}{2(\alpha-1)(b-1)}
			\frac{(W_b')^2}{W_b}+\frac{b-\alpha}{\alpha b}W_b^2>0 .
		\]
		By \eqref{eq:profile}, $W_b/W_\alpha\to0$ at infinity if we choose $d<1/2$
		with $(b-1)d>(\alpha-1)/2$. At a maximum of this ratio with value at least one
		the logarithmic derivatives agree and $W_b''/W_b\le W_\alpha''/W_\alpha$. This would give
		\[
			0<\frac{\mathcal D_\alpha W_b}{W_b}
			-\frac{\mathcal D_\alpha W_\alpha}{W_\alpha}
			\le-\frac{\alpha-1}{\alpha}(W_b-W_\alpha)\le0 .
		\]
		Consequently $W_b<W_\alpha$ everywhere.
		Using $\varphi$ in the variational formula for $\Lambda_b$ gives
		$\Lambda_b\le\Lambda_\alpha+\int(W_b-W_\alpha)\varphi^2\,\dd m<\Lambda_\alpha$.
		The same formula gives $|\Lambda_b-\Lambda_\alpha|\le\|W_b-W_\alpha\|_\infty$,
		which proves continuity.
	\end{proof}

	We next estimate nonnegative subsolutions of the equation obtained by linearizing
	\eqref{eq:absorption} about $V_{t+\eta}^\lambda$. We shall use this estimate for heat
	averages at nearby points and again in Section~\ref{sec:mix} for a Gaussian test function.

	\begin{lemma}\label{lem:linear}
		Let $t_0>0$, $\eta\ge0$, $H=t_0+\eta$, and $\lambda H^{1/(\alpha-1)-1/2}\ge c>0$.
		Suppose that $Z$ is a nonnegative classical subsolution of
		\[
			\partial_t Z\le \tfrac12\partial_{xx} Z
			-\alpha (V_{t+\eta}^\lambda)^{\alpha-1} Z,\qquad t>t_0,
		\]
		continuous and bounded on each strip $[t_0,t_1]\times\R$.
		If $Z_{t_0}(x)\le D H^{-1/(\alpha-1)}\exp(-x^2/(c'H))$ with $0<c'<4$, then
		\begin{equation}\label{eq:linear}
			\|Z_t\|_\infty\le C_{c,c'}D H^\rho(t+\eta)^{-\Lambda-1/2},
			\qquad t\ge t_0 .
		\end{equation}
	\end{lemma}
	\begin{proof}
		Since $Z$ is bounded on each strip, we may compare it with the solution of the linear
		equation. Indeed, we subtract $\delta e^{2(t-t_0)}(1+x^2)$ from the difference,
		apply the maximum principle on a large rectangle and let $\delta\downarrow0$.
		Set $l=\log((t+\eta)/H)$ and $z=x/\sqrt{t+\eta}$. Multiplication
		of $(t+\eta)^{1/(\alpha-1)} Z_t(x)$ by $e^{z^2/2}$ gives initial $L^2(m)$ norm
		at most $CD$, since $c'<4$.
		After this change of variables, the generator of the corresponding linear
		evolution is $1/(\alpha-1)-1/2-K_\alpha$ plus the potential
		\[
			\alpha\left\{F^{\alpha-1}
			-\left(V_1^{\lambda(t+\eta)^{1/(\alpha-1)-1/2}}\right)^{\alpha-1}\right\},
		\]
		whose supremum is at most $C_c e^{-(\alpha-1)\rho l}$ by \eqref{eq:deficit}.
		Since $\int_0^\infty e^{-(\alpha-1)\rho l}\,\dd l<\infty$, the argument
		proving \eqref{eq:deficit} bounds the $L^2(m)$ norm of the transformed solution
		by $CD e^{-\rho l}$. For $l\ge1$ we apply the Gaussian kernel bound on $[l-1,l]$
		and return to the variables $t,x$ to get
		\[
			\|Z_t\|_\infty\le CD(t+\eta)^{-1/(\alpha-1)}e^{-\rho l}
			= CD H^\rho(t+\eta)^{-\Lambda-1/2}.
		\]
		For $0\le l\le1$ the maximum principle gives the same bound after increasing the constant.
	\end{proof}

	\subsection{Small densities and nearby heat averages}
	Fix $0<\tau<T<\infty$. Let $X$ be a solution with initial measure $\mu$ and predictable
	density $u$. For $\tau\le s\le T$ write $M_h(y)=P_hX_s(y)$ for $h>0$ and $M_0(y)=u_s(y)$.
	By Lebesgue differentiation and Fubini's theorem, $M_\eta(y)\to M_0(y)$ almost surely as
	$\eta\downarrow0$ for almost every $(s,y)$. The next two estimates hold for every $1<\alpha<2$.
	Their constants may depend on $\alpha,\mu,\tau,T$.

	\begin{lemma}\label{lem:small-density}
		For almost every $(s,y)\in[\tau,T]\times\R$, we have
		\begin{equation}\label{u:point}
			\Prob\{0<u_s(y)\le b\}\le C b^q,\qquad 0<b\le1 .
		\end{equation}
	\end{lemma}
	\begin{proof}
		By dominated convergence and Proposition~\ref{prop:marginal},
		\begin{equation}\label{u:laplace}
			\begin{aligned}
				\E e^{-\lambda u_s(y)}
				=\lim_{\eta\downarrow0}\E e^{-\lambda M_\eta(y)}=\lim_{\eta\downarrow0}
				\exp\bigl\{-\mu\bigl(V_s(\lambda p_\eta(y-\cdot))\bigr)\bigr\}
				=\exp\bigl\{-\mu\bigl(V_s^\lambda(y-\cdot)\bigr)\bigr\}.
			\end{aligned}
		\end{equation}
		Letting $\lambda\uparrow\infty$ in \eqref{eq:scal} gives
		\[
			V_s^\infty(z):=\lim_{\lambda\uparrow\infty}V_s^\lambda(z)
			=s^{-1/(\alpha-1)}F(z/\sqrt{s}).
		\]
		Dominated convergence, \eqref{u:laplace} and monotone convergence give
		\[
			\Prob\{u_s(y)=0\}
			=\lim_{\lambda\uparrow\infty}\E e^{-\lambda u_s(y)}
			=\exp\bigl\{-\mu\bigl(V_s^\infty(y-\cdot)\bigr)\bigr\}.
		\]
		Taking $\lambda=b^{-1}$, and using $e^{-u_s(y)/b}\ge e^{-1}$ on $\{0<u_s(y)\le b\}$
		and \eqref{u:laplace} again, we obtain
		\[
			\begin{aligned}
				e^{-1}\Prob\{0<u_s(y)\le b\}
				&\le \E\bigl[e^{-u_s(y)/b}\1_{\{u_s(y)>0\}}\bigr]
				=\E e^{-u_s(y)/b}-\Prob\{u_s(y)=0\}\\
				&=e^{-\mu(V_s^{1/b}(y-\cdot))}
				-e^{-\mu(V_s^\infty(y-\cdot))}
				\le \mu(1)\,\|V_s^\infty-V_s^{1/b}\|_\infty.
			\end{aligned}
		\]
		Finally, \eqref{eq:scal} and \eqref{eq:deficit} yield
		\[
			\|V_s^\infty-V_s^{1/b}\|_\infty
			\le C s^{-1/(\alpha-1)}
			\bigl(b^{-1}s^{1/(\alpha-1)-1/2}\bigr)^{-q}
			\le C_{\tau,T} b^q,\qquad \tau\le s\le T,
		\]
		which proves \eqref{u:point}.
	\end{proof}

	The next lemma compares a small value at $y$ with a heat average at a nearby point $x$.
	It also covers averages smaller than the natural density scale.

	\begin{lemma}\label{u:small}
		Let $0<h\le1$ and $b_0=h^{1/(\alpha-1)-1/2}$.
		\begin{enumerate}
			\item[\rm (i)] Fix $c>0$ and $J<\infty$. For $b_0\le b\le1$, $|x-y|\le J\sqrt h$
			and $0<\eta\le h$, we have
			\begin{equation}\label{u:joint}
				\E\big[e^{-M_\eta(y)/b}M_{ch}(x)\big]\le C_{c,J} b^{1+q},
				\qquad \tau\le s\le T.
			\end{equation}
			For $\eta=0$, \eqref{u:joint} holds for almost every $(s,y)\in[\tau,T]\times\R$.
			\item[\rm (ii)] For $0<b\le b_0$, we have
			\begin{equation}\label{u:very-small}
				\Prob\{b/2<M_h(x)\le b\}\le C h^\rho\big(1+\log(b_0/b)\big)^{\Lambda+1/2},
				\qquad \tau\le s\le T.
			\end{equation}
		\end{enumerate}
	\end{lemma}

	\begin{proof}
		(i) We first prove \eqref{u:joint} for $0<\eta\le h$. Put $f:=b^{-1}p_\eta(y-\cdot)$,
		$g:=p_{ch}(x-\cdot)$ and set
		\begin{equation}\label{u:Z-def}
			Z_t:=\frac{V_t(f+\epsilon g)-V_t(f)}{\epsilon},
			\qquad \epsilon>0 .
		\end{equation}
		Then
		\begin{equation}\label{u:test-values}
			X_s(f)=\frac{M_\eta(y)}{b},\qquad X_s(g)=M_{ch}(x).
		\end{equation}
		Applying Lemma~\ref{lem:comparison} to $f$ and $\epsilon g$ gives
		\[
			0\le Z_t\le \epsilon^{-1}V_t(\epsilon g)\le P_tg=p_{t+ch}(x-\cdot).
		\]
		By the convexity of $r\mapsto r^\alpha$ on $[0,\infty)$,
		\[
			\begin{aligned}
				V_t(f+\epsilon g)^\alpha-V_t(f)^\alpha
				\ge \alpha V_t(f)^{\alpha-1}\big(V_t(f+\epsilon g)-V_t(f)\big)=\epsilon\alpha V_t(f)^{\alpha-1}Z_t .
			\end{aligned}
		\]
		Subtracting the differential equations for $V_t(f+\epsilon g)$
		and $V_t(f)$ gives, for $t>0$,
		\begin{equation}\label{u:quotient-bound}
			\partial_t Z_t-\tfrac12\Delta Z_t
			=-\frac{V_t(f+\epsilon g)^\alpha-V_t(f)^\alpha}{\epsilon}
			\le -\alpha V_t(f)^{\alpha-1}Z_t .
		\end{equation}
		For the initial measure $b^{-1}\delta_0$, the mild equation gives
		\begin{equation}\label{u:point-heat}
			V_\eta^{1/b}
			=b^{-1}p_\eta-\int_0^\eta
			P_{\eta-r}\big((V_r^{1/b})^\alpha\big)\,\dd r
			\le b^{-1}p_\eta .
		\end{equation}
		For $\phi\in B_b^+(\R)$, symmetry and translation invariance give
		$P_t\big(\phi(y-\cdot)\big)=P_t(\phi)(y-\cdot)$. Uniqueness for \eqref{eq:absorption}
		therefore gives $V_t\big(\phi(y-\cdot)\big)=V_t(\phi)(y-\cdot)$. By \eqref{u:point-heat},
		$V_\eta^{1/b}(y-\cdot)\le f$. By Lemma~\ref{lem:comparison}, we obtain
		\[
			\begin{aligned}
				V_t(f)&\ge V_t\big(V_\eta^{1/b}(y-\cdot)\big)=V_t\big(V_\eta^{1/b}\big)(y-\cdot)\\
				&=V_t\big(V_\eta(b^{-1}\delta_0)\big)(y-\cdot)=V_{t+\eta}(b^{-1}\delta_0)(y-\cdot)=V_{t+\eta}^{1/b}(y-\cdot).
			\end{aligned}
		\]
		Since $Z_t\ge0$, it follows from \eqref{u:quotient-bound}
		and the preceding inequality that
		\[
			\partial_t Z_t\le \tfrac12\Delta Z_t
			-\alpha\big(V_{t+\eta}^{1/b}(y-\cdot)\big)^{\alpha-1} Z_t .
		\]
		The difference quotient $Z$ is classical at positive times and bounded on every
		finite strip separated from time zero. Take $t_0=C_c b^{2(\alpha-1)/(3-\alpha)}$ with
		$C_c\ge4(c+1)$ and put $H=t_0+\eta$. Since $b\ge b_0$, we have $t_0\ge C_ch\ge4(c+1)h$.
		Thus $0<\eta\le h$ implies $t_0\le H\le5t_0/4$ and $4H/5\le t_0+ch\le5H/4$.
		Using $|z-x|^2\ge\tfrac34|z-y|^2-3|x-y|^2$ and $|x-y|\le J\sqrt h$, we obtain
		\[
			\begin{aligned}
				Z_{t_0}(z)
				&\le p_{t_0+ch}(x-z)\\
				&\le \frac{1}{\sqrt{2\pi(t_0+ch)}}
				\exp\left\{-\frac{3|z-y|^2}{8(t_0+ch)}
				+\frac{3J^2h}{2(t_0+ch)}\right\}\\
				&\le C_{c,J}H^{-1/2}\exp\left\{-\frac{3|z-y|^2}{10H}\right\}.
			\end{aligned}
		\]
		Since $b\le t_0^{1/(\alpha-1)-1/2}\le H^{1/(\alpha-1)-1/2}\asymp_c b$,
		we have $b^{-1}H^{1/(\alpha-1)-1/2}\ge1$ and $H^{-1/2}\asymp_c bH^{-1/(\alpha-1)}$. Hence
		\[
			Z_{t_0}(z)\le C_{c,J}bH^{-1/(\alpha-1)}
			\exp\left\{-\frac{|z-y|^2}{c'H}\right\},\qquad c'=\frac{10}{3}<4.
		\]
		If $t_0<\tau$, then Lemma~\ref{lem:linear} gives
		$\|Z_s\|_\infty\le C_{c,J} bH^\rho\le C_{c,J} b^{1+q}$.
		By Proposition~\ref{prop:marginal} and \eqref{u:Z-def},
		\begin{equation}\label{u:laplace-quotient}
			\begin{aligned}
				\E\left[e^{-X_s(f)}\frac{1-e^{-\epsilon X_s(g)}}{\epsilon}\right]
				=\frac{e^{-\mu(V_s(f))}-e^{-\mu(V_s(f+\epsilon g))}}{\epsilon}
				=e^{-\mu(V_s(f))}\frac{1-e^{-\epsilon\mu(Z_s)}}{\epsilon}
				\le \mu(Z_s),
			\end{aligned}
		\end{equation}
		where the inequality follows from $1-e^{-x}\le x$ for $x\ge0$. For $x\ge0$,
		$(1-e^{-\epsilon x})/\epsilon=\int_0^x e^{-\epsilon r}\,\dd r \uparrow x$ as
		$\epsilon\downarrow0$. Since $\mu(Z_s)\le\mu(1)\|Z_s\|_\infty\le C_{c,J}b^{1+q}$,
		we apply monotone convergence to the left-hand side of \eqref{u:laplace-quotient}
		and use \eqref{u:test-values} to obtain \eqref{u:joint} in the case $t_0<\tau$.
		If $t_0\ge\tau$, then $b\ge(\tau/C_c)^{(3-\alpha)/(2(\alpha-1))}>0$.
		By the second identity in \eqref{eq:conditional} and $s\ge\tau$,
		\begin{equation}\label{u:heat-first-moment}
			\E\big[e^{-M_\eta(y)/b}M_{ch}(x)\big]
			\le \E[M_{ch}(x)]
			=\mu\big(p_{s+ch}(x-\cdot)\big)
			\le \frac{\mu(1)}{\sqrt{2\pi\tau}}
			\le C_{c,J}b^{1+q}.
		\end{equation}
		Observe that for almost every $(s,y)\in[\tau,T]\times\R$ we have
		$M_\eta(y)\to M_0(y)=u_s(y)$ almost surely as $\eta\downarrow0$.
		Since $\E[M_{ch}(x)]<\infty$ by \eqref{u:heat-first-moment}, dominated convergence gives
		\eqref{u:joint} for $\eta=0$.

		(ii) For \eqref{u:very-small}, set $A_b:=\{b/2<M_h(x)\le b\}$ and $\lambda:=(2b_0)^{-1}$.
		Since $\lambda b\le1/2$,
		\[
			e^{-\lambda r}-e^{-r/b}
			=e^{-\lambda r}\big(1-e^{-(b^{-1}-\lambda)r}\big)
			\ge e^{-1/2}(1-e^{-1/4})\1_{(b/2,b]}(r),\qquad r\ge0.
		\]
		Set $Z_t:=V_t(b^{-1}p_h)-V_t(\lambda p_h)$. Taking $r=M_h(x)$ and using
		\eqref{eq:conditional}, we obtain
		\begin{equation}\label{u:Ab-bound}
			\begin{aligned}
				\Prob(A_b)
				&\le C\E\big[e^{-\lambda M_h(x)}-e^{-M_h(x)/b}\big]\\
				&= C\Big(e^{-\mu(V_s(\lambda p_h)(x-\cdot))}
				-e^{-\mu(V_s(b^{-1}p_h)(x-\cdot))}\Big)\\
				&= C e^{-\mu(V_s(\lambda p_h)(x-\cdot))}
				\big(1-e^{-\mu(Z_s(x-\cdot))}\big)\\
				&\le C\mu\big(Z_s(x-\cdot)\big)
				\le C\mu(1)\|Z_s\|_\infty,
			\end{aligned}
		\end{equation}
		where we used $Z_s\ge0$ and $1-e^{-u}\le u$ for $u\ge0$. As in~{\rm(i)},
		\[
			0\le Z_t\le b^{-1}p_{t+h},\qquad
			\partial_t Z_t\le\tfrac12\Delta Z_t
			-\alpha(V_{t+h}^\lambda)^{\alpha-1}Z_t .
		\]
		Put $a=1/(\alpha-1)$ and $L_0=1+\log(b_0/b)$. Since $\min\{1,u\}\le u^{1/L_0}$ for $u\ge0$
		and $(b_0/b)^{1/L_0}\le e$,
		\begin{equation}\label{u:Zh-gaussian}
			\begin{aligned}
				Z_h(z)\le ((\alpha-1)h)^{-a}\wedge b^{-1}p_{2h}(z)
				\le Ch^{-a}\min\{1,(b_0/b)e^{-z^2/(4h)}\}
				\le Ch^{-a}e^{-z^2/(4hL_0)} .
			\end{aligned}
		\end{equation}
		Set
		\[
			t_0=8hL_0,\qquad H=t_0+h,\qquad
			\sigma^2=t_0-h+2hL_0\le\tfrac54 H .
		\]
		By Lemma~\ref{lem:comparison}, \eqref{u:Zh-gaussian} and the fact
		$P_{t_0-h}p_{2hL_0}=p_{\sigma^2}$,
		\[
			\begin{aligned}
				Z_{t_0}(z)&\le P_{t_0-h}Z_h(z)
				\le Ch^{-a}\sqrt{4\pi hL_0}\,P_{t_0-h}p_{2hL_0}(z)
				=Ch^{-a}\sqrt{4\pi hL_0}\,p_{\sigma^2}(z)\\
				&=Ch^{-a}\left(\frac{2hL_0}{\sigma^2}\right)^{1/2}
				e^{-z^2/(2\sigma^2)}
				\le C L_0^a H^{-a}e^{-2z^2/(5H)} .
			\end{aligned}
		\]
		Since $\lambda H^{a-1/2}=\tfrac12(H/h)^{a-1/2}\ge\tfrac12$, we combine \eqref{u:Ab-bound}
		with Lemma~\ref{lem:linear} ($\eta=h$, $c'=5/2$) to obtain, for $s>t_0$,
		\[
			\Prob(A_b)\le C\|Z_s\|_\infty
			\le C L_0^a H^\rho(s+h)^{-\Lambda-1/2}
			\le C h^\rho L_0^{a+\rho}
			= C h^\rho L_0^{\Lambda+1/2}.
		\]
		For $\tau\le s\le t_0=8hL_0$,
		\[
			\Prob(A_b)\le1\le(8/\tau)^\rho(hL_0)^\rho
			\le C h^\rho L_0^{\Lambda+1/2},
		\]
		which gives \eqref{u:very-small} and completes the proof.
	\end{proof}

	\subsection{Two solutions driven by the same noise}\label{sec:unique}

	\begin{proposition}\label{prop:unique}
		Suppose that $\Lambda\ge1$ and fix $\mu\in\MF$. Let $X$ and $Y$ solve \eqref{eq:spde}
		on the same filtered probability space, driven by the same Poisson random measure $N$,
		with $X_0=Y_0=\mu$. Then $\Prob\{X_t=Y_t\text{ for all }t\ge0\}=1$.
	\end{proposition}

	Let $u,v$ be the predictable densities of $X,Y$ in Proposition~\ref{prop:unique}.
	Fix $0<\tau<T<\infty$ and write
	\[
		\psi(x):=e^{-\sqrt{1+x^2}},\qquad
		\langle Z\rangle:=\E\int_\tau^T\int_\R\psi(x)Z(s,x)\,\dd x\,\dd s,
	\]
	and, for $s\in[\tau,T]$, $x\in\R$ and $h>0$,
	\[
		(f(z),g(z)):=h^{1/2-1/(\alpha-1)}
		\big(u_s(x+\sqrt h\,z),v_s(x+\sqrt h\,z)\big).
	\]
	Set $G(z):=e^{-z^2/2}\varphi(z)$ and, for $k\in\{f,g\}$, write
	\[
		\mathsf F_k:=\int_\R F(z)k(z)\,\dd z,\qquad
		\mathsf G_k:=\int_\R G(z)k(z)\,\dd z .
	\]
	If $\mathsf G_f\mathsf G_g>0$, define
	\[
		J_k(z,l):=e^{-F(z)k(z)^{1/\alpha}l}
		\left(1+\frac{G(z)k(z)^{1/\alpha}l}{\mathsf G_k}\right),
		\qquad k\in\{f,g\},
	\]
	and
	\begin{equation}\label{u:H-def}
		\mathcal H(f,g):=e^{-(\mathsf F_f+\mathsf F_g)/2}
		\sqrt{\mathsf G_f\mathsf G_g}
		\int_\R\int_0^\infty
		\big(\sqrt{J_f(z,l)}-\sqrt{J_g(z,l)}\big)^2
		\nu(\dd l)\,\dd z .
	\end{equation}
	Otherwise set $\mathcal H(f,g):=0$.

	\begin{lemma}\label{u:geometric}
		The function $\mathcal I(h):=h^{-\rho}\langle\mathcal H(f,g)\rangle$ satisfies
		\begin{equation}\label{u:log-integral}
			\int_0^1\mathcal I(h)\,\frac{\dd h}{h}<\infty .
		\end{equation}
	\end{lemma}

	\begin{proof}
		We first show that
		\begin{equation}\label{u:kernels}
			c p_1\le F,G\le C p_2 .
		\end{equation}
		By \eqref{eq:profile} with $d=3/8$, we have
		\[
			c p_1(z)\le F(z)\le C_{3/8}e^{-3z^2/8}\le C p_2(z),\qquad z\in\R .
		\]
		The potential $W_\alpha=\alpha F^{\alpha-1}$ is nonnegative, continuous and vanishes
		at infinity. Hence \cite[Theorem~2.3(d), (2.5)]{MMP} with $\delta=1/8$ gives
		\[
			\varphi(z)\le Ce^{z^2/8}.
		\]
		Consequently,
		\[
			G(z)=e^{-z^2/2}\varphi(z)\le Ce^{-3z^2/8}\le Cp_2(z).
		\]
		Since $\varphi\in H^1(m)$ and $K_\alpha\varphi=\Lambda\varphi$,
		\[
			B(z):=e^{-z^2/2}\varphi'(z)\in L^1(\R),\qquad
			B'=2(\alpha F^{\alpha-1}-\Lambda)G\in L^1(\R).
		\]
		Thus $B(\infty)=0$. By \eqref{eq:profile} and $\Lambda>0$, choose $z_0>0$ such that
		\[
			0\le\alpha F(y)^{\alpha-1}\le C e^{-3(\alpha-1)y^2/8}
			\le\tfrac12\Lambda,\qquad y\ge z_0.
		\]
		Since $G(y)=e^{-y^2/2}\varphi(y)>0$, for $z\ge z_0$ we have
		\[
			\begin{aligned}
				B(z)=2\int_z^\infty\big(\Lambda-\alpha F(y)^{\alpha-1}\big)G(y)\,\dd
				y\ge\Lambda\int_z^\infty G(y)\,\dd y>0 .
			\end{aligned}
		\]
		Hence $\varphi'(z)=e^{z^2/2}B(z)>0$ for $z\ge z_0$. By evenness and continuity,
		\[
			\inf_{z\in\R}\varphi(z)=\min_{|z|\le z_0}\varphi(z)>0,
			\qquad G(z)\ge c p_1(z).
		\]
		Since $F$ is bounded and $B$ is odd, we have
		\[
			|B'(z)|\le CG(z),\qquad
			|B(z)|\le C\int_{|z|}^\infty G(y)\,\dd y\le Ce^{-3z^2/8}.
		\]
		Combining these bounds with $G'=B-zG$ and $G''=B'-G-zG'$, we obtain
		\[
			|G'(z)|+|G''(z)|\le C(1+z^2)e^{-3z^2/8}\le Cp_2(z).
		\]

		Fix $T'>0$, $x\in\R$ and put $h:=T'-s>0$. Define
		\[
			V_h^{\infty,x}(y):=h^{-1/(\alpha-1)}F((y-x)/\sqrt h),\qquad
			W_h(y):=h^{-\Lambda-1/2}G((y-x)/\sqrt h).
		\]
		Writing $V:=V_h^{\infty,x}$ and $W:=W_h$, we have by \eqref{eq:profile}
		and $K_\alpha\varphi=\Lambda\varphi$
		\[
			(\partial_s+\tfrac12\Delta)V=V^\alpha,\qquad
			(\partial_s+\tfrac12\Delta)W=\alpha V^{\alpha-1}W .
		\]
		For $Q\in\{X,Y\}$ set $M_s^Q:=e^{-Q_s(V)}Q_s(W)$. For $0<\varepsilon<T'$ let
		\[
			\tau_n:=\inf\{s\ge0:X_s(1)+Y_s(1)>n\},\qquad
			\sigma_n:=(T'-\varepsilon)\wedge\tau_n.
		\]
		Then
		\[
			Q_{s-}(1)\le n\quad(0<s\le\sigma_n),\qquad
			\E\int_0^{\sigma_n} Q_s(1)\,\dd s\le n\E[\sigma_n]\le nT'.
		\]
		For $\phi=V,W$, the functions $\phi,\partial_s\phi,\partial_y\phi,\partial_{yy}\phi$
		are bounded on $[0,T'-\varepsilon]\times\R$. Thus \eqref{eq:spde} holds
		up to $\sigma_n$ with the additional drift $Q_s(\partial_s\phi)\,\dd s$.
		To see this, we first cut off $\phi$ in space and then use its value at the left
		endpoint of each time interval of a partition. The drift terms converge by the mass
		bound above and dominated convergence, and the stochastic integrals by \eqref{eq:weakLp}.
		On $0<s\le\sigma_n$, \eqref{eq:spde}, \eqref{eq:levy} and It\^o's formula yield
		\[
			\begin{aligned}
				\dd M_s^Q
				=\dd L_s^Q+e^{-Q_{s-}(V)}Q_{s-}\!\left(
				W\left[\alpha V^{\alpha-1}
				-\int_0^\infty z(1-e^{-zV})\,\nu(\dd z)\right]\right)\dd s=\dd L_s^Q ,
			\end{aligned}
		\]
		where $L^Q$ is a local martingale with $L_0^Q=0$. The Gaussian bounds
		and $\int_0^\infty(z^2\wedge z)\,\nu(\dd z)<\infty$ justify the calculation.
		Since $\tau_n\uparrow\infty$ a.s., for $0\le t\le T'-\varepsilon$,
		\[
			M_{t\wedge\sigma_n}^Q=M_0^Q+L_{t\wedge\sigma_n}^Q
			\quad\Longrightarrow\quad M_t^Q=M_0^Q+L_t^Q\quad\text{a.s.}
		\]

		For $a:=(a_1,a_2)$ and $\Delta:=(\Delta_1,\Delta_2)$ with $a_i>0$ and $a_i+\Delta_i\ge0$,
		$i=1,2$, let $\Psi(a):=\sqrt{a_1a_2}$. Then
		\[
			\Psi(a+\Delta)-\Psi(a)-\nabla\Psi(a)\cdot\Delta
			=-\tfrac12\Psi(a)
			\left(\sqrt{1+\Delta_1/a_1}-\sqrt{1+\Delta_2/a_2}\right)^2 .
		\]
		For $\epsilon>0$, apply It\^o's formula
		to $\Psi_t^\epsilon:=\Psi(M_t^X+\epsilon,M_t^Y+\epsilon)$. At each jump time $s$, we take
		\[
			a:=(M_{s-}^X+\epsilon,M_{s-}^Y+\epsilon),\qquad
			\Delta:=(M_s^X-M_{s-}^X,M_s^Y-M_{s-}^Y),
		\]
		and set
		\[
			D_s^\epsilon:=\tfrac12\Psi_{s-}^\epsilon
			\left(\sqrt{\frac{M_s^X+\epsilon}{M_{s-}^X+\epsilon}}
			-\sqrt{\frac{M_s^Y+\epsilon}{M_{s-}^Y+\epsilon}}\right)^2\ge0.
		\]
		Since $M^X$ and $M^Y$ have no continuous martingale part,
		$Z_t^\epsilon:=\Psi_t^\epsilon+\sum_{0<s\le t}D_s^\epsilon$ is a local martingale
		on $[0,T')$. We can therefore choose stopping times $\theta_n\uparrow T'$ a.s.\ such
		that $Z^\epsilon_{\cdot\wedge\theta_n}$ is a martingale. For $t<T'$,
		\[
			\E\!\sum_{0<s\le t\wedge\theta_n}D_s^\epsilon
			=\E Z_{t\wedge\theta_n}^\epsilon-\E\Psi_{t\wedge\theta_n}^\epsilon
			=\Psi_0^\epsilon-\E\Psi_{t\wedge\theta_n}^\epsilon
			\le\Psi_0^\epsilon.
		\]
		Applying monotone convergence, first as $n\to\infty$ and then as $t\uparrow T'$, we have
		\[
			\E\!\sum_{0<s<T'}D_s^\epsilon\le\Psi_0^\epsilon.
		\]
		Restricting the sum to $M_{s-}^XM_{s-}^Y>0$ and applying Fatou's lemma as
		$\epsilon\downarrow0$ gives
		\[
			\begin{aligned}
				&\frac12\E\!\sum_{\substack{0<s<T'\\ M^X_{s-}M^Y_{s-}>0}}
				\sqrt{M^X_{s-}M^Y_{s-}}
				\left(\sqrt{\frac{M_s^X}{M^X_{s-}}}
				-\sqrt{\frac{M_s^Y}{M^Y_{s-}}}\right)^2\\
				&\qquad\le\liminf_{\epsilon\downarrow0}\E\!\sum_{0<s<T'}D_s^\epsilon
				\le\lim_{\epsilon\downarrow0}\Psi_0^\epsilon
				=\sqrt{M_0^X M_0^Y}.
			\end{aligned}
		\]

		Let $\Delta_{y,\ell}$ denote the jump at the common mark $(s,y,\ell)$.
		In the compensator, set
		\[
			y:=x+\sqrt h\,z,\qquad \ell:=h^{3/(2\alpha)}l,\qquad
			\dd y\,\nu(\dd\ell)=h^{-1}\dd z\,\nu(\dd l).
		\]
		For $(Q,w,k)=(X,u,f)$ or $(Y,v,g)$, almost everywhere,
		\[
			\begin{aligned}
				w_s(y)^{1/\alpha}\ell&=h^{1/(\alpha-1)}k(z)^{1/\alpha}l,\\
				Q_{s-}(V)&=\mathsf F_k,\qquad Q_{s-}(W)=h^{-\rho}\mathsf G_k,\qquad
				M^Q_{s-}=h^{-\rho}e^{-\mathsf F_k}\mathsf G_k,\\
				1+\frac{\Delta_{y,\ell}M_s^Q}{M_{s-}^Q}
				&=e^{-V(y)w_s(y)^{1/\alpha}\ell}
				\left(1+\frac{W(y)w_s(y)^{1/\alpha}\ell}{Q_{s-}(W)}\right)
				=J_k(z,l)\qquad(\mathsf G_k>0).
			\end{aligned}
		\]
		Compensation therefore gives
		\[
			\frac12\E\int_0^{T'}h^{-1-\rho}\mathcal H(f,g)\,\dd s
			\le\sqrt{M_0^X M_0^Y}
			\le C\,(T')^{-\Lambda-1/2}\mu(1),
		\]
		where the last bound follows from \eqref{u:kernels}. Setting $T'=s+h$ and applying
		Tonelli's theorem, we obtain
		\[
			\begin{aligned}
				\int_0^1\mathcal I(h)\,\frac{\dd h}{h}
				&=\E\int_\R\psi(x)\int_\tau^T\int_0^1
				h^{-1-\rho}\mathcal H(f,g)\,\dd h\,\dd s\,\dd x\\
				&\le 2\int_\tau^{T+1}\int_\R\psi(x)\sqrt{M_0^X M_0^Y}\,\dd x\,\dd T'\\
				&\le C\|\psi\|_1\mu(1)\int_\tau^{T+1}(T')^{-\Lambda-1/2}\,\dd T'<\infty .
			\end{aligned}
		\]
		This proves \eqref{u:log-integral}.
	\end{proof}

	In the preceding proof we use the same definitions of $f$ and $g$ for $0<s<T'$ with $h=T'-s$.
	In the final weighted integral we restrict $s$ to $[\tau,T]$.

	Next, we relate \eqref{u:log-integral} to jumps of the difference of the two
	solutions. For $0<h\le1$ write
	\[
		w_s=u_s+v_s,\qquad d_s=u_s-v_s,\qquad
		A_Q=P_hQ_s(x)\quad(Q\in\{X,Y\}),
	\]
	\[
		A=A_X+A_Y=P_h(X_s+Y_s)(x),\qquad
		D=A_X-A_Y=P_h(X_s-Y_s)(x).
	\]
	For $\Prob(\dd\omega)\,\dd s$-almost every $(\omega,s)$ we have $X_s(\dd y)=u_s(y)\,\dd y$
	and $Y_s(\dd y)=v_s(y)\,\dd y$. For each path we call a time $s$ at which both
	equalities hold a \emph{density time}. At such times $A=P_hw_s(x)$ and $D=P_hd_s(x)$.
	We may use these identities in compensator integrals since the paths have at most
	countably many discontinuities.

	When considering a jump, we use the values of $A$ and $D$ just before the jump.
	For $|D|\ge A/2$, a jump with $D\Delta D>0$ increases $|D|$. We shall use this fact
	in \eqref{u:low-sign}. For the other jumps, including those with $|D|<A/2$,
	we shall use \eqref{u:log-integral} on $\{A\le Kb_0\}$ for fixed $K$.
	With $b_0$ as in Lemma~\ref{u:small}, write
	\[
		\gamma=\frac1{\alpha-1}-\frac12,\qquad b_0=h^\gamma,\qquad
		b_0^q=h^\rho,\qquad b_0^{1+q}=h^\Lambda,
	\]
	where the last two equalities follow from $\gamma q=\rho$ and $\gamma+\rho=\Lambda$.

	To estimate the heat averages, first note that the weight $\psi$ satisfies
	\[
		\left|\psi''(x)\right|
		=\left|\frac{x^2}{1+x^2}-\frac{1}{(1+x^2)^{3/2}}\right|\psi(x)
		\le\psi(x),\qquad P_h\psi\le e^{h/2}\psi.
	\]
	Indeed, $\partial_h(e^{-h/2}P_h\psi)= \tfrac12e^{-h/2}P_h(\psi''-\psi)\le0$.

	For $b_0\le b\le1$ and $R\in\{A_X,A_Y,A\}$, \eqref{u:joint} with $c=1$, $\eta=h$ and $y=x$ gives
	\[
		\Prob\{b/2<R\le b\}
		\le\frac{2e}{b}\E[Re^{-R/b}]
		\le\frac{2e}{b}\sum_{Q\in\{X,Y\}}\E[A_Qe^{-A_Q/b}]
		\le Cb^q.
	\]
	For $0<b\le b_0$, by \eqref{u:very-small},
	\[
		\begin{aligned}
			\Prob\{b/2<A\le b\}
			&\le\sum_{Q\in\{X,Y\}}\Prob\{b/4<A_Q\le b\}
			=\sum_{Q\in\{X,Y\}}\sum_{j=0}^1\Prob\{2^{-j-1}b<A_Q\le2^{-j}b\}\\
			&\le Ch^\rho\sum_{j=0}^1\big(1+\log(2^jb_0/b)\big)^{\Lambda+1/2}
			\le Ch^\rho\big(1+\log(b_0/b)\big)^{\Lambda+1/2}.
		\end{aligned}
	\]

	For $a>0$ and $b_0\le b\le1$, we obtain
	\begin{equation}\label{u:bands}
		\E[A^a\1_{\{A\le b\}}]\le C_a b^{a+q},\qquad
		\E[A^{1-\alpha}\1_{\{A>b\}}]\le C b^{1+q-\alpha}.
	\end{equation}
	To prove \eqref{u:bands}, set $p(r):=\Prob\{r/2<A\le r\}$ for $r>0$. Applying \eqref{u:joint}
	and \eqref{u:very-small} to $X$ and $Y$ as above, and using $b_0^q=h^\rho$ together with
	\[
		p(r)\le1\le r^q\quad(r>1),\qquad
		(1+\log z)^{\Lambda+1/2}\le C_a z^{a/2}\quad(z\ge1),
	\]
	we obtain
	\begin{equation}\label{u:dyadic-prob}
		p(r)\le
		\begin{cases}
			Cr^q, & r\ge b_0,\\
			C_a b_0^q(b_0/r)^{a/2}, & 0<r<b_0.
		\end{cases}
	\end{equation}
	Summing \eqref{u:dyadic-prob} over the bands below $b$ gives
	\[
		\begin{aligned}
			\E[A^a\1_{\{A\le b\}}]
			&\le\sum_{j\ge0}(2^{-j}b)^a p(2^{-j}b)\\
			&\le C_a\sum_{j\ge0}\left[(2^{-j}b)^{a+q}
			+b_0^{q+a/2}(2^{-j}b)^{a/2}\right]\\
			&\le C_a\left(b^{a+q}+b_0^{q+a/2}b^{a/2}\right).
		\end{aligned}
	\]
	Since $b_0\le b$, the last expression is at most $C_a b^{a+q}$, as required for the first
	bound in \eqref{u:bands}. For the second bound in \eqref{u:bands}, \eqref{u:dyadic-prob}
	and $q<\alpha-1$ from \eqref{eq:exponents} give
	\[
		\begin{aligned}
			\E[A^{1-\alpha}\1_{\{A>b\}}]
			\le\sum_{j\ge0}(2^jb)^{1-\alpha}p(2^{j+1}b)
			\le Cb^{1+q-\alpha}\sum_{j\ge0}2^{j(1+q-\alpha)}
			\le Cb^{1+q-\alpha}.
		\end{aligned}
	\]

	We shall also use
	\begin{equation}\label{u:neighbor}
		\E\big[\1_{\{A\le K b_0\}}P_{ch}(X_s+Y_s)(x)\big]
		\le C_{K,c}h^\Lambda,\qquad K\ge1,\quad Kb_0\le1 .
	\end{equation}
	Indeed, since $A=A_X+A_Y$ and $A_X,A_Y\ge0$, for each $Q\in\{X,Y\}$ we have
	\[
		\1_{\{A\le Kb_0\}}
		\le \1_{\{A_Q\le Kb_0\}}
		\le e\,e^{-A_Q/(Kb_0)}.
	\]
	Applying \eqref{u:joint} to each solution with $\eta=h$, $y=x$ and $b=Kb_0$, we obtain
	\[
		\E\big[\1_{\{A\le Kb_0\}}P_{ch}(X_s+Y_s)(x)\big]
		\le e\sum_{Q\in\{X,Y\}}\E\big[e^{-A_Q/(Kb_0)}P_{ch}Q_s(x)\big]
		\le C_c(Kb_0)^{1+q} \le C_{K,c}h^\Lambda,
	\]
	where the last inequality follows from $b_0^{1+q}=h^\Lambda$. Here $c>0$ is arbitrary.

	We now use the rescaled densities from Lemma~\ref{u:geometric}. At density times, put
	\[
		\bar f:=\int_\R f\,\dd m=h^{-\gamma}A_X,\qquad
		\bar g:=\int_\R g\,\dd m=h^{-\gamma}A_Y,\qquad
		A_*:=\bar f+\bar g=h^{-\gamma}A.
	\]
	At a mark $(s,y,\ell)$ of the Poisson random measure $N$, with $y=x+\sqrt h\,z$,
	the increment of $D$ is
	\[
		\Delta D=p_h(x-y)\ell
		\big(u_s(y)^{1/\alpha}-v_s(y)^{1/\alpha}\big)
		=h^{\gamma/\alpha-1/2}p_1(z)\ell
		\big(f(z)^{1/\alpha}-g(z)^{1/\alpha}\big).
	\]
	Hence $\Delta D$ has the same sign as $f(z)-g(z)$. When $|D|\ge A/2$, we treat
	separately the jumps satisfying $D\Delta D>0$, for which a sharper estimate is available
	in \eqref{u:low-sign}. Let
	\[
		J:=\{z\in\R: |D|<A/2\ \text{or}\ D(f(z)-g(z))\le0\}.
	\]

	\begin{lemma}\label{u:both}
		Let
		\[
			W:=A_*^{1-\alpha}\int_J p_1(z)^\alpha
			|f(z)^{1/\alpha}-g(z)^{1/\alpha}|^\alpha\,\dd z,
		\]
		with $W=0$ if $A_*=0$. Then, for each $K\ge1$ and $\xi>0$, we have
		\begin{equation}\label{u:both-bound}
			h^{-\rho}\big\langle\1_{\{A_*\le K\}}W\big\rangle
			\le\xi+C_{\xi,K}\mathcal I(h)
		\end{equation}
		for all sufficiently small $h$.
	\end{lemma}

	\begin{proof}
		Write $m_*=\min(\bar f,\bar g)$. We first show that $W\le C m_*^{2-\alpha}$. Since
		$p_1^\alpha\le C p_1$ and $|f^{1/\alpha}-g^{1/\alpha}|^\alpha\le |f-g|\le f+g$, we have
		\[
			\int_J p_1(z)^\alpha
			|f(z)^{1/\alpha}-g(z)^{1/\alpha}|^\alpha\,\dd z
			\le C\int_\R p_1(z)(f(z)+g(z))\,\dd z
			=C(\bar f+\bar g)=CA_*.
		\]
		If $|D|<A/2$, then $m_*\ge A_*/4$. If $D\ge A/2>0$, we have $f\le g$ on $J$,
		so the integral is at most $C\bar g=Cm_*$. The case $D\le-A/2<0$ follows by symmetry.
		This proves $W\le C m_*^{2-\alpha}$ since $m_*\le A_*$.

		Fix $K\ge1$ and take $h$ small enough that $Kb_0\le1$. For every $a>0$, we have
		\begin{equation}\label{u:scaled-moment}
			\big\langle\1_{\{A_*\le K\}}
			(A_*^a+\mathsf F_f+\mathsf F_g)\big\rangle\le C_{a,K}h^\rho .
		\end{equation}
		Indeed, since $A_*=h^{-\gamma}A$ and $b_0=h^\gamma$, we have $\{A_*\le K\}=\{A\le Kb_0\}$.
		Applying \eqref{u:bands} with $b=Kb_0$ gives
		\begin{equation}\label{u:scaled-power}
			\E[\1_{\{A_*\le K\}}A_*^a]=h^{-a\gamma}\E[\1_{\{A\le Kb_0\}}A^a]
			\le C_a h^{-a\gamma}(Kb_0)^{a+q}=C_{a,K}b_0^q=C_{a,K}h^\rho.
		\end{equation}
		For the other terms, at density times we use $F\le Cp_2$ from \eqref{u:kernels}
		and the change of variables $y=x+\sqrt h\,z$ to obtain
		\[
			\begin{aligned}
				\mathsf F_f+\mathsf F_g &\le C\int_\R p_2(z)(f(z)+g(z))\,\dd z
				=Ch^{-\gamma}\int_\R p_2(z)w_s(x+\sqrt h\,z)\,\dd z\\
				&=Ch^{-\gamma}\int_\R p_{2h}(x-y)w_s(y)\,\dd y =Ch^{-\gamma}P_{2h}(X_s+Y_s)(x).
			\end{aligned}
		\]
		Thus \eqref{u:neighbor} with $c=2$ gives
		\begin{equation}\label{u:scaled-pairing}
			\E\big[\1_{\{A_*\le K\}}(\mathsf F_f+\mathsf F_g)\big]
			\le Ch^{-\gamma}\E\big[\1_{\{A\le Kb_0\}}P_{2h}(X_s+Y_s)(x)\big]
			\le C_K h^{\Lambda-\gamma}=C_K h^\rho.
		\end{equation}
		By \eqref{u:scaled-power} and \eqref{u:scaled-pairing}, we obtain
		\[
			\begin{aligned}
				\big\langle\1_{\{A_*\le K\}}(A_*^a+\mathsf F_f+\mathsf F_g)\big\rangle
				&=\int_\tau^T\int_\R\psi(x)\E\big[\1_{\{A_*\le K\}}(A_*^a+\mathsf F_f+\mathsf F_g)\big]\,\dd x\,\dd s\\
				&\le C_{a,K}h^\rho\int_\tau^T\int_\R\psi(x)\,\dd x\,\dd s
				=C_{a,K}(T-\tau)\|\psi\|_1 h^\rho\le C_{a,K}h^\rho.
			\end{aligned}
		\]
		The last inequality uses $\psi\in L^1(\R)$. This proves \eqref{u:scaled-moment}.

		For $0<b<1$, define
		\[
			a:=\frac{2-\alpha}{2}>0,\qquad
			E_b:=\{m_*<b\}\cup\{\mathsf F_f+\mathsf F_g>b^{-1}\}.
		\]
		On $\{A_*\le K\}$, $W\le C m_*^{2a}$ and $m_*\le A_*\le K$. Hence on the two
		sets defining $E_b$ we have
		\begin{equation}\label{u:two-regions}
			\begin{aligned}
				m_*<b
				&\quad\Longrightarrow\quad W\le C m_*^a m_*^a\le C b^a A_*^a,\\
				\mathsf F_f+\mathsf F_g>b^{-1}
				&\quad\Longrightarrow\quad W\le C K^{2a}\le C K^{2a}b(\mathsf F_f+\mathsf F_g).
			\end{aligned}
		\end{equation}
		Combining \eqref{u:two-regions} with \eqref{u:scaled-moment} for $a=(2-\alpha)/2$, we get
		\begin{equation}\label{u:exceptional-bound}
			\begin{aligned}
				&h^{-\rho}\big\langle\1_{\{A_*\le K\}}\1_{E_b}W\big\rangle\\
				&\quad\le C h^{-\rho}\big\langle\1_{\{A_*\le K\}}
				\big[b^a A_*^a+K^{2a}b(\mathsf F_f+\mathsf F_g)\big]\big\rangle\\
				&\quad\le C_K h^{-\rho}(b^a+b)
				\big\langle\1_{\{A_*\le K\}}(A_*^a+\mathsf F_f+\mathsf F_g)\big\rangle\\
				&\quad\le C_K h^{-\rho}(b^a+b)h^\rho
				=C_K\big(b^{(2-\alpha)/2}+b\big).
			\end{aligned}
		\end{equation}

		Set $R_b:=\{A_*\le K\}\cap E_b^c$. On $R_b$ we have
		\[
			\min(\bar f,\bar g)\ge b,\qquad 2b\le A_*\le K,\qquad
			\mathsf F_f+\mathsf F_g\le b^{-1}.
		\]
		Fix $0<\eta<1$ and set
		\[
			J_1:=\{z\in J: |f(z)-g(z)|\le\eta(f(z)+g(z))\},\qquad
			J_2:=J\setminus J_1.
		\]
		Write $W=W_1+W_2$, where, for $i=1,2$,
		\[
			W_i:=A_*^{1-\alpha}\int_{J_i}p_1(z)^\alpha
			|f(z)^{1/\alpha}-g(z)^{1/\alpha}|^\alpha\,\dd z
		\]
		with $W_i=0$ if $A_*=0$. On $R_b$,
		\[
			\begin{aligned}
				W_1&\le C A_*^{1-\alpha}\int_{J_1}p_1(z)|f(z)-g(z)|\,\dd z\\
				&\le C\eta A_*^{1-\alpha}\int_\R p_1(z)(f(z)+g(z))\,\dd z
				=C\eta A_*^{2-\alpha}.
			\end{aligned}
		\]
		Applying \eqref{u:scaled-moment} with $a=2-\alpha$ gives
		\begin{equation}\label{u:close-bound}
			h^{-\rho}\big\langle\1_{R_b}W_1\big\rangle
			\le C\eta h^{-\rho}\big\langle\1_{\{A_*\le K\}}A_*^{2-\alpha}\big\rangle
			\le C_K\eta.
		\end{equation}

		We next estimate $W_2$. On $R_b$ we have by \eqref{u:kernels}
		\[
			\mathsf G_k\ge c\int_\R p_1(z)k(z)\,\dd z\ge cb
			\quad(k\in\{f,g\}),\qquad
			e^{-(\mathsf F_f+\mathsf F_g)/2}\sqrt{\mathsf G_f\mathsf G_g}
			\ge cb\,e^{-1/(2b)}.
		\]
		Fix $z\in J_2$ and suppress the argument $z$ in $f(z)$ and $g(z)$.
		Since $|f-g|>\eta(f+g)$, we have $f+g>0$. In the integral in \eqref{u:H-def} defining
		$\mathcal H(f,g)$ we rescale $l$ by putting
		\[
			r:=F(z)(f+g)^{1/\alpha}l,\qquad
			\nu(\dd l)=F(z)^\alpha(f+g)\nu(\dd r).
		\]
		For $k\in\{f,g\}$, write
		\[
			t_k:=\frac{k}{f+g},\qquad
			U_k:=\frac{G(z)t_k^{1/\alpha}}{F(z)\mathsf G_k},\qquad
			J_k(z,l)=e^{-r t_k^{1/\alpha}}(1+U_k r).
		\]
		Then $t_f+t_g=1$ and $|t_f-t_g|>\eta$. We claim that uniformly in these
		$t_f,t_g$ and in $U_f,U_g\ge0$,
		\[
			\int_1^2\left(
			e^{-r t_f^{1/\alpha}/2}\sqrt{1+U_f r}
			-e^{-r t_g^{1/\alpha}/2}\sqrt{1+U_g r}
			\right)^2\nu(\dd r)\ge c_\eta>0.
		\]
		Indeed, set
		\[
			S:=1+U_f+U_g,\qquad
			a_0:=\frac{1}{S},\qquad a_f:=\frac{U_f}{S},\qquad a_g:=\frac{U_g}{S}.
		\]
		Then $a_0,a_f,a_g\ge0$, $a_0+a_f+a_g=1$ and, for $k\in\{f,g\}$,
		\[
			\frac{1+U_k r}{S}=a_0+a_k r,\qquad
			\frac{\sqrt{1+U_k r}}{\sqrt S}=\sqrt{a_0+a_k r}.
		\]
		Since $S$ is independent of $r$, we obtain
		\begin{equation}\label{u:normalized-integral}
			\begin{aligned}
				&\frac{1}{S}\int_1^2\left(
				e^{-r t_f^{1/\alpha}/2}\sqrt{1+U_f r}
				-e^{-r t_g^{1/\alpha}/2}\sqrt{1+U_g r}
				\right)^2\nu(\dd r)\\
				&\quad=\int_1^2\underbrace{\left(
				e^{-r t_f^{1/\alpha}/2}\sqrt{a_0+a_f r}
				-e^{-r t_g^{1/\alpha}/2}\sqrt{a_0+a_g r}
				\right)^2}_{=:\,\mathcal D(\theta,r)}\,\nu(\dd r).
			\end{aligned}
		\end{equation}
		Let $\Psi(\theta):=\int_1^2\mathcal D(\theta,r)\,\nu(\dd r)$,
		where $\theta:=(a_0,a_f,a_g,t_f,t_g)$. We allow $\theta$ to range over the compact set
		\[
			\mathcal K_\eta:=\big\{\theta\in[0,1]^5:
			a_0+a_f+a_g=1,\quad t_f+t_g=1,\quad |t_f-t_g|\ge\eta\big\}.
		\]
		This includes the limiting case $a_0=0$ as $U_f+U_g\to\infty$.
		Then $\mathcal D$ is jointly continuous on $\mathcal K_\eta\times[1,2]$.
		Since $\nu([1,2])<\infty$, it follows that $\Psi$ is continuous on $\mathcal K_\eta$.
		Suppose that $\Psi(\theta)=0$ for some $\theta\in\mathcal K_\eta$.
		Since $\mathcal D(\theta,\cdot)$ is continuous and nonnegative and $\nu$ has a strictly
		positive density on $[1,2]$, we have $\mathcal D(\theta,r)=0$ for every $r\in[1,2]$.
		By symmetry we may assume that $t_f-t_g\ge\eta$. Set $d:=t_f^{1/\alpha}-t_g^{1/\alpha}>0$.
		The definition of $\mathcal D$ in \eqref{u:normalized-integral} gives
		\[
			a_0+a_g r=e^{-dr}(a_0+a_f r),\qquad 1\le r\le2.
		\]
		By real analyticity this holds for all $r>0$. Letting $r\to\infty$ gives $a_0=a_g=0$,
		so $a_f=1$. Taking $r=1$ now gives $0=e^{-d}$, a contradiction.
		Hence $c_\eta:=\min_{\mathcal K_\eta}\Psi>0$. By \eqref{u:normalized-integral}
		the integral over $[1,2]$ before division by $S$ is $S\Psi(\theta)\ge S c_\eta\ge c_\eta$.

		Restricting the integral in $\mathcal H(f,g)$ to $z\in J_2$ and $1\le r\le2$ and using
		$F\ge cp_1$ from \eqref{u:kernels}, we obtain on $R_b$
		\[
			\mathcal H(f,g) \ge cb\,e^{-1/(2b)}c_\eta\int_{J_2}F(z)^\alpha(f(z)+g(z))\,\dd z
			\ge c_{b,\eta}\int_{J_2}p_1(z)^\alpha(f(z)+g(z))\,\dd z.
		\]
		Since $A_*\ge2b$ on $R_b$ and $1-\alpha<0$,
		\[
			W_2\le (2b)^{1-\alpha}\int_{J_2}p_1(z)^\alpha(f(z)+g(z))\,\dd z
			\le C_{b,\eta}\mathcal H(f,g).
		\]
		The definition of $\mathcal I(h)$ now gives
		\begin{equation}\label{u:separated-bound}
			h^{-\rho}\big\langle\1_{R_b}W_2\big\rangle
			\le C_{b,\eta}h^{-\rho}\langle\mathcal H(f,g)\rangle
			=C_{b,\eta}\mathcal I(h).
		\end{equation}

		Combining \eqref{u:exceptional-bound}, \eqref{u:close-bound}
		and \eqref{u:separated-bound}, we obtain
		\[
			\begin{aligned}
				h^{-\rho}\big\langle\1_{\{A_*\le K\}}W\big\rangle
				\le C_K\big(b^{(2-\alpha)/2}+b\big)+C_K\eta+C_{b,\eta}\mathcal I(h).
			\end{aligned}
		\]
		Since $2-\alpha>0$, we can choose $b\in(0,1)$ and then $\eta\in(0,1)$ so that
		\[
			C_K\big(b^{(2-\alpha)/2}+b\big)\le\frac{\xi}{2},
			\qquad C_K\eta\le\frac{\xi}{2}.
		\]
		With $C_{\xi,K}:=C_{b,\eta}$ for these choices, we obtain
		\[
			h^{-\rho}\big\langle\1_{\{A_*\le K\}}W\big\rangle
			\le \frac{\xi}{2}+\frac{\xi}{2}+C_{\xi,K}\mathcal I(h)
			=\xi+C_{\xi,K}\mathcal I(h),
		\]
		which proves \eqref{u:both-bound}.
	\end{proof}

	\subsection{A convex approximation and its jump compensator}

	For $L\ge1$ and $\delta>0$, set $B_\delta:=L\delta$ and define
	\[
		\sigma_\delta(A):=\frac{\delta A}{B_\delta+A},\qquad
		f_b(D):=\sqrt{D^2+b^2}-b,\qquad
		\Phi(D,A):=f_{\sigma_\delta(A)}(D).
	\]
	As a function of $(D,b)$, $f_b(D)$ is the Euclidean norm minus $b$ and hence is convex.
	Since it is nonincreasing in $b$ and $\sigma_\delta$ is concave, $\Phi$ is convex on
	$\R\times[0,\infty)$. For the Lipschitz bound, we note that for $A>0$ and $b=\sigma_\delta(A)$,
	\[
		|\partial_D\Phi(D,A)|=\frac{|D|}{\sqrt{D^2+b^2}}\le1,\qquad
		|\partial_A\Phi(D,A)|=\left(1-\frac{b}{\sqrt{D^2+b^2}}\right)
		\frac{\delta B_\delta}{(B_\delta+A)^2}\le\frac{\delta}{B_\delta}=\frac1L.
	\]
	Applying the mean value theorem in each variable gives
	\[
		|\Phi(D,A)-\Phi(D',A')|
		\le |D-D'|+\frac1L|A-A'|,\qquad D,D'\in\R,\quad A,A'>0.
	\]
	By continuity this bound extends to $A,A'\ge0$.
	Since $0\le\sigma_\delta(A)\le\delta$, we also have
	\[
		|D|-\delta\le\Phi(D,A)\le|D|.
	\]
	For $A>0$ let
	\[
		\mathcal B(z,w;D,A):=
		\Phi(z,w)-\Phi(D,A)-\nabla\Phi(D,A)\cdot(z-D,w-A).
	\]
	With $n:=(n_1,n_2):=(D,\sigma_\delta(A))/\sqrt{D^2+\sigma_\delta(A)^2}$ we have
	\begin{equation}\label{u:bregman}
		\mathcal B(z,w;D,A)
		\ge\sqrt{z^2+\sigma_\delta(w)^2}-n_1 z-n_2\sigma_\delta(w).
	\end{equation}
	Subtracting the right-hand side of \eqref{u:bregman} from its left-hand side gives
	\[
		\begin{aligned}
			&\mathcal B(z,w;D,A)
			-\bigl(\sqrt{z^2+\sigma_\delta(w)^2}-n_1z-n_2\sigma_\delta(w)\bigr)\\
			&\quad=(1-n_2)\bigl[\sigma_\delta(A)+\sigma_\delta'(A)(w-A)-\sigma_\delta(w)\bigr]\ge0,
		\end{aligned}
	\]
	since $n_2\le1$ and $\sigma_\delta$ is concave.

	If $A=0$, then $X_s=Y_s=0$ since $p_h$ is strictly positive. Thus $u_s(y)=v_s(y)=0$
	for a.e.\ $y$ at such density times, and we take all the jump remainders below
	to be zero in the compensator.

	Fix $b>0$. For a jump in direction $\iota\in\{-1,1\}$, define $k:=b+(\iota D)_+$.
	If $\iota D\ge0$, then $k=b+|D|$, and the curvature of $f_b$ is small along
	the entire ray when $|D|\gg b$. For $t\ge0$, we have
	\begin{equation}\label{u:one-sided}
		0\le f_b(D+\iota t)-f_b(D)-\iota t f_b'(D)
		\le C\left(\frac b k\right)^2\min\{t^2/k,t\}.
	\end{equation}
	Indeed $f_b''(u)=b^2/(u^2+b^2)^{3/2}$. On the ray $u=D+\iota t$ this is bounded by $Cb^2/k^3$,
	since either $\iota D\ge0$ and $|u|\ge |D|$, or $k=b$. Taylor's formula gives the quadratic
	bound. The derivative along the ray increases to one, so its total increase is
	\[
		1-\iota f_b'(D)=1-\frac{\iota D}{\sqrt{D^2+b^2}}\asymp \frac{b^2}{k^2}.
	\]
	For $\iota D\le0$ the total increase lies between one and two. For $\iota D>0$,
	rationalizing the numerator gives
	\[
		1-\iota f_b'(D)
		=\frac{b^2}{\sqrt{D^2+b^2}\big(\sqrt{D^2+b^2}+|D|\big)} .
	\]
	Integrating the derivative bound over a segment of length $t$ gives the linear
	bound in \eqref{u:one-sided}.

	At a mark $(s,y,\ell)$, define
	\[
		a_\pm:=u_s(y)^{1/\alpha}\pm v_s(y)^{1/\alpha},\qquad P:=p_h(x-y).
	\]
	The jump of $(D,A)$ is $(Pa_-\ell,Pa_+\ell)$. In computing the compensator we may
	replace the left limits of $D$ and $A$ by $P_hd_s(x)$ and $P_hw_s(x)$, respectively,
	since they agree for $\Prob(\dd\omega)\,\dd s$-almost every $(\omega,s)$. Thus the sum
	of the jump remainders $\mathcal B$ has compensator $\mathcal J_h(s,x)\,\dd s$, where
	\[
		\mathcal J_h(s,x)=\int_\R\int_0^\infty
		\mathcal B(D+Pa_-\ell,A+Pa_+\ell;D,A)\,\nu(\dd \ell)\,\dd y.
	\]
	In the jump estimates take $b=\sigma_\delta(A)$, $\iota=\operatorname{sgn}a_-$
	and $k=b+(\iota D)_+$, choosing $\iota=1$ if $a_-=0$. Thus $k$ can depend on $y$. For $A>0$
	and $a_-\ne0$, set $t=P|a_-|\ell$ in \eqref{u:one-sided} and split the integral at $t=k$.
	The integral of the scalar remainder with respect to $\nu(\dd\ell)$ is bounded by
	\[
		C(P|a_-|)^\alpha\frac{b^2}{k^2}
		\left(\frac1k\int_0^k t^{1-\alpha}\,\dd t+\int_k^\infty t^{-\alpha}\,\dd t\right)
		\le C_\alpha(P|a_-|)^\alpha\frac{b^2}{k^{1+\alpha}} .
	\]
	Both integrals are finite since $1<\alpha<2$. For $a_-=0$ the scalar remainder vanishes.

	\begin{lemma}\label{u:jump}
		For $A>0$, we have
		\begin{equation}\label{u:compensator}
			\begin{aligned}
				\mathcal J_h&\le C\mathcal S_h+Ch^{(1-\alpha)/2}A
				\big[\sigma_\delta'(A)^\alpha\sigma_\delta(A)^{1-\alpha}+\sigma_\delta'(A)(B_\delta+A)^{1-\alpha}\big],\\
				\mathcal S_h&=\int_\R p_h(x-y)^\alpha |a_-|^\alpha\frac{b^2}{k^{1+\alpha}}\,\dd y.
			\end{aligned}
		\end{equation}
		On $\{A=0\}$ set $\mathcal S_h=0$. If $h^\gamma\le\delta$ and $B_\delta\le1$, then
		\begin{equation}\label{u:comp-average}
			\langle\mathcal J_h\rangle\le C\langle\mathcal
			S_h\rangle+Ch^{(1-\alpha)/2}\delta^{2+q-\alpha}L^{1+q-\alpha}.
		\end{equation}
	\end{lemma}
	\begin{proof}
		Put $j:=Pa_+\ell$. Replacing $\sigma_\delta(A+j)$ by its tangent
		$\sigma_\delta(A)+\sigma_\delta'(A)j$ in the first term of the remainder costs at most
		\[
			\sigma_\delta(A)+\sigma_\delta'(A)j-\sigma_\delta(A+j)
			=\frac{\sigma_\delta'(A)j^2}{B_\delta+A+j},
		\]
		since $f_b$ is $1$-Lipschitz in $b$. For fixed $(D,b)$ the remainder is a convex
		function of the two increments, by joint convexity of $(D,b)\mapsto f_b(D)$.
		At $(Pa_-\ell,\sigma_\delta'(A)j)$ it is therefore at most the average of the remainders
		at $(2Pa_-\ell,0)$ and $(0,2\sigma_\delta'(A)j)$. The first gives at most $C\mathcal S_h$
		on integrating in $\ell,y$, since doubling $Pa_-$ leaves $k$ unchanged
		and multiplies the scalar integral by $2^\alpha$. Before integration,
		the remainder corresponding to the second increment is bounded by
		\[
			C\min\{\sigma_\delta'(A)j,(\sigma_\delta'(A)j)^2/\sigma_\delta(A)\},
		\]
		since $|\partial_b f_b|\le1$ and $\partial_b^2 f_b=D^2(D^2+b^2)^{-3/2}\le1/b$. For $a_+=0$
		both terms vanish. For $a_+>0$ we substitute $r=\sigma_\delta'(A)j/\sigma_\delta(A)$
		in the last bound and $r=j/(B_\delta+A)$ in the error from replacing $\sigma_\delta$ by its
		tangent. Since $\int_0^\infty(r^2\wedge r)\,\nu(\dd r)<\infty$, integration in $\ell$ gives
		the two terms in brackets in \eqref{u:compensator}, each multiplied by $C(Pa_+)^\alpha$.
		Since $a_+^\alpha\le Cw_s(y)$ and $p_h^\alpha\le Ch^{(1-\alpha)/2}p_h$,
		we obtain \eqref{u:compensator}.

		For $0<A\le B_\delta$, $A/(2L)\le\sigma_\delta(A)\le A/L$ and $\sigma_\delta'(A)\le1/L$.
		Thus $A$ times the square bracket in \eqref{u:compensator} is at most
		$CL^{-1}A^{2-\alpha}$. For $A>B_\delta$, we have $\sigma_\delta(A)\ge\delta/2$
		and $\sigma_\delta'(A)\le L^{-1}(B_\delta/A)^2$, giving the bound
		$CL^{-1}B_\delta A^{1-\alpha}$ instead. Applying \eqref{u:bands} with $b=B_\delta$
		in both cases, we bound the total error by $Ch^{(1-\alpha)/2}L^{-1}B_\delta^{2+q-\alpha}$,
		proving \eqref{u:comp-average}.
	\end{proof}

	For $A\ge B_\delta$ we bound the integrand of $\mathcal S_h$ in terms of $\mathcal B$
	by \eqref{u:bregman}. At density times $P_hd_s(x)=D$ and $P_hw_s(x)=A$,
	so the linear term in $\mathcal B$ vanishes on integration against $p_h(x-y)\,\dd y$.
	For $z=d_s(y)$ and $w=w_s(y)$ we have
	\[
		|a_-|^\alpha\le\min\{|z|,w^{1-\alpha}|z|^\alpha\}.
	\]
	The first inequality follows from the H\"older continuity of $r^{1/\alpha}$.
	To prove the second inequality, take $w>0$ and put $t:=|z|/w$.
	Then $|a_-|/w^{1/\alpha}=((1+t)/2)^{1/\alpha}-((1-t)/2)^{1/\alpha}$.
	This is a convex function of $t$ on $[0,1]$ with values $0$ and $1$ at the endpoints,
	so it is at most $t$. We take the right hand side to be zero when $w=0$.
	Set $e_\delta(w)=\min\{w,\delta^\alpha w^{1-\alpha}\}$ for $w>0$ and $e_\delta(0)=0$.

	\begin{lemma}\label{u:high}
		For $A\ge B_\delta$, we have
		\begin{equation}\label{u:high-point}
			|a_-|^\alpha\frac{b^2}{k^{1+\alpha}}
			\le C\delta^{1-\alpha}\big(\mathcal B(z,w;D,A)+e_\delta(w)\big)
		\end{equation}
		with $C$ independent of $L$. If $h^\gamma\le\delta$ and $B_\delta\le1$,
		\begin{equation}\label{u:source}
			\left\langle\1_{\{A\ge B_\delta\}}P_h[e_\delta(w_s)](x)\right\rangle
			\le C\delta^{1+q} L^{1+q-\alpha}.
		\end{equation}
	\end{lemma}
	\begin{proof}
		We prove \eqref{u:high-point} separately for $|z|\le8k$ and $|z|>8k$.
		If $z=0$ then $a_-=0$. Otherwise $\iota=\operatorname{sgn}z$ and $\delta/2\le b\le\delta$.
		Since $b^2/k^{1+\alpha}=b^{1-\alpha}(b/k)^{1+\alpha}$, it suffices to bound
		$|a_-|^\alpha(b/k)^{1+\alpha}$.

		For $|z|\le8k$, we use $|z|\le w$, $b\le k$ and the two coefficient bounds to obtain
		\[
			|a_-|^\alpha(b/k)^{1+\alpha}
			\le \min\{w,w^{1-\alpha}(|z|b/k)^\alpha\}
			\le C e_\delta(w).
		\]
		If $|z|>8k$, the vector $n$ in \eqref{u:bregman} satisfies
		\[
			\frac{n_2\sigma_\delta(w)}{1-\iota n_1}
			=\frac{\sigma_\delta(w)}b\big(\sqrt{D^2+b^2}+\iota D\big)
			\le2\big(b+2(\iota D)_+\big)\le4k<|z|/2 .
		\]
		Thus \eqref{u:bregman} and the slope estimate following \eqref{u:one-sided} give
		\[
			\mathcal B(z,w;D,A)\ge\tfrac12|z|(1-\iota n_1)
			\ge c_1|z|(b/k)^2 .
		\]
		This proves \eqref{u:high-point} since $|a_-|^\alpha\le |z|$ and $1+\alpha>2$.

		To prove \eqref{u:source}, we first show that for $\xi\ge\delta$,
		\[
			\mathcal U(\xi):=\langle\1_{\{A\ge B_\delta\}}P_h[\1_{\{0<w_s\le \xi\}}](x)\rangle
			\le C\begin{cases}
				\xi^{1+q}/B_\delta,&\delta\le \xi\le B_\delta,\\
				\xi^q,&\xi\ge B_\delta.
			\end{cases}
		\]
		For the first bound, use $\1_{\{A\ge B_\delta\}}\le A/B_\delta$
		and complete the square to obtain
		\[
			p_h(x-y)p_h(x-z)\le \sqrt6\,p_{2h}(x-y)p_{3h}(y-z).
		\]
		Expanding $A=P_hw_s(x)$ and integrating first in $z$ gives
		\[
			\mathcal U(\xi)\le\frac{\sqrt6}{B_\delta}
			\big\langle P_{2h}[\1_{\{0<w_s\le \xi\}}P_{3h}w_s](x)\big\rangle
			\le C \xi^{1+q}/B_\delta.
		\]
		Indeed, on $\{w_s(y)\le \xi\}$ bound the indicator by $e\,e^{-u_s(y)/\xi}$ for the first
		component and similarly for the second. Apply \eqref{u:joint} at $y$ with $c=3,\eta=0$.
		For the other bound, $0<w_s\le\xi$ implies that at least one of $u_s,v_s$ belongs
		to $(0,\xi]$. Apply Lemma~\ref{lem:small-density} when $\xi\le1$ and use the trivial
		probability bound when $\xi>1$. For $w>0$, the following upper bound equals $\delta$ when
		$w\le\delta$ and $\delta^\alpha w^{1-\alpha}$ otherwise,
		\[
			e_\delta(w)\le (\alpha-1)\delta^\alpha
			\int_\delta^\infty \xi^{-\alpha}\1_{\{0<w\le \xi\}}\,\dd \xi .
		\]
		Tonelli's theorem bounds the left side of \eqref{u:source} by
		\[
			C\delta^\alpha\left(B_\delta^{-1}\int_\delta^{B_\delta} \xi^{1+q-\alpha}\,\dd \xi+
			\int_{B_\delta}^\infty \xi^{q-\alpha}\,\dd \xi\right)
			\le C\delta^\alpha B_\delta^{1+q-\alpha},
		\]
		as $1+q-\alpha<0<2+q-\alpha$.
	\end{proof}

	We next consider $A\le B_\delta$. Fix $L\ge1$ and take $0<H<1$ so small that
	\[
		\delta=H^\gamma,\qquad B_\delta=L\delta\le1.
	\]
	Then $h^\gamma\le\delta$ throughout $0<h\le H$. On $0<A\le B_\delta$,
	we have $b=\sigma_\delta(A)\ge A/(2L)$ and $b^2/k^{1+\alpha}\le b^{1-\alpha}$.
	Using $|a_-|^\alpha\le w_s(y)$ and $p_h^\alpha\le Ch^{(1-\alpha)/2}p_h$ gives
	\begin{equation}\label{u:low-crude}
		\begin{aligned}
			\langle\1_{\{A\le B_\delta\}}\mathcal S_h\rangle
			&\le Ch^{(1-\alpha)/2}L^{\alpha-1}\langle A^{2-\alpha}\1_{\{A\le B_\delta\}}\rangle\\
			&\le CL^{1+q}h^{(1-\alpha)/2}\delta^{2+q-\alpha}.
		\end{aligned}
	\end{equation}
	We used \eqref{u:bands} in the last inequality. When $|D|\ge A/2$,
	the jumps with $a_- D>0$ admit a stronger estimate. Here $k=b+|D|\ge A/2$ and $b\le A/L$,
	so $b^2/k^{1+\alpha}\le CL^{-2}A^{1-\alpha}$. Their contribution to the left side
	of \eqref{u:low-crude} is thus at most
	\begin{equation}\label{u:low-sign}
		Ch^{(1-\alpha)/2}L^{-2}\langle A^{2-\alpha}\1_{\{A\le B_\delta\}}\rangle
		\le Ch^{(1-\alpha)/2}\delta^{2+q-\alpha}L^{q-\alpha}.
	\end{equation}
	The estimate \eqref{u:low-sign} covers the jumps for which $|D|\ge A/2$ and $Da_->0$.
	For the remaining jumps put
	\[
		\mathcal R_h(s,x)=
		\int_\R \1_{\{|D|<A/2\ \text{or}\ Da_-\le0\}}\,
		p_h(x-y)^\alpha |a_-|^\alpha
		\frac{b^2}{k^{1+\alpha}}\,\dd y
		\quad\text{if }0<A\le B_\delta ,
	\]
	and put $\mathcal R_h=0$ otherwise. Since $\delta=H^\gamma$, integrating
	\eqref{u:low-crude} over $(0,H)$ gives
	\[
		\frac1H\int_0^H\langle\mathcal R_h\rangle\,\dd h
		\le C_L H^{(1-\alpha)/2}\delta^{2+q-\alpha}
		= C_L H^{\Lambda-1}.
	\]

	\begin{lemma}\label{u:low}
		Suppose $\Lambda\ge1$. For each fixed $L\ge1$, we have
		\[
			\lim_{H\downarrow0}\frac1H\int_0^H
			\langle\mathcal R_h\rangle\,\dd h=0 .
		\]
	\end{lemma}

	\begin{proof}
		By the preceding estimate it suffices to consider $\Lambda=1$. In this case
		\[
			\frac{1-\alpha}{2}+\gamma(2+q-\alpha)=0 .
		\]
		We first estimate the integrand $\langle\mathcal R_h\rangle$ in terms of the truncated
		average of $W$ in Lemma~\ref{u:both}. For fixed $0<\theta<1$ we can apply
		that lemma on $[\theta H,H]$ and use \eqref{u:low-crude} on $(0,\theta H)$.
		On $\{0<A\le L H^\gamma\}$ we have $k\ge b\ge A/(2L)$, so
		\[
			\frac{b^2}{k^{1+\alpha}}\le b^{1-\alpha}
			\le (2L)^{\alpha-1}A^{1-\alpha}.
		\]
		Put $y=x+\sqrt h\,z$. Since $a_-$ and $f(z)-g(z)$ have the same sign, the indicator
		in $\mathcal R_h$ becomes $\1_J(z)$. Also
		\[
			p_h(x-y)^\alpha\,\dd y=h^{(1-\alpha)/2}p_1(z)^\alpha\,\dd z,\qquad
			|a_-|^\alpha=h^\gamma|f(z)^{1/\alpha}-g(z)^{1/\alpha}|^\alpha .
		\]
		Substitution in the integral gives
		\[
			\begin{aligned}
				\mathcal R_h
				&\le (2L)^{\alpha-1} A^{1-\alpha}h^{(1-\alpha)/2+\gamma}
				\int_J p_1(z)^\alpha |f(z)^{1/\alpha}-g(z)^{1/\alpha}|^\alpha\,\dd z\\
				&=(2L)^{\alpha-1}h^{-\rho}W,
			\end{aligned}
		\]
		where we used $A=h^\gamma A_*$ and $(1-\alpha)/2+\gamma(2-\alpha)=-\gamma q=-\rho$.
		The condition $A\le L H^\gamma$ is equivalent to $A_*\le L(H/h)^\gamma$.
		Recalling that $W=0$ if $A_*=0$, we obtain
		\[
			\langle\mathcal R_h\rangle
			\le (2L)^{\alpha-1}h^{-\rho}\big\langle\1_{\{A_*\le L(H/h)^\gamma\}}W\big\rangle .
		\]

		In applying \eqref{u:both-bound} we need to fix $K$ before letting $H\downarrow0$,
		since both $C_{\xi,K}$ and the range of $h$ may depend on $K$. For $\theta H\le h\le H$,
		we have $L(H/h)^\gamma\le L\theta^{-\gamma}$, so we take $K:=L\theta^{-\gamma}$.
		By nonnegativity of $W$ and Lemma~\ref{u:both}, for any $\xi>0$ we have
		\[
			\begin{aligned}
				h^{-\rho}\big\langle\1_{\{A_*\le L(H/h)^\gamma\}}W\big\rangle
				&\le h^{-\rho}\big\langle\1_{\{A_*\le K\}}W\big\rangle\\
				&\le \frac{\xi}{(2L)^{\alpha-1}}+C_{\xi,L,\theta}\mathcal I(h)
			\end{aligned}
		\]
		for all sufficiently small $H$. Hence, increasing $C_{\xi,L,\theta}$ if necessary,
		\[
			\langle\mathcal R_h\rangle
			\le \xi+C_{\xi,L,\theta}\mathcal I(h),
			\qquad \theta H\le h\le H .
		\]
		Integrating over this interval and using $1/H\le1/h$, we get
		\[
			\frac1H\int_{\theta H}^H\langle\mathcal R_h\rangle\,\dd h
			\le (1-\theta)\xi+
			C_{\xi,L,\theta}\int_0^H\mathcal I(h)\,\frac{\dd h}{h}.
		\]
		By \eqref{u:log-integral} the last integral tends to zero as $H\downarrow0$.
		We need no pointwise convergence of $\mathcal I(h)$.

		For $0<h<\theta H$ there is no such uniform bound on $L(H/h)^\gamma$.
		We use \eqref{u:low-crude} instead. Since $\delta^{2+q-\alpha}=H^{(\alpha-1)/2}$, we obtain
		\[
			\begin{aligned}
				\frac1H\int_0^{\theta H}\langle\mathcal R_h\rangle\,\dd h
				&\le \frac{C_L}{H}\int_0^{\theta H}
				(h/H)^{(1-\alpha)/2}\,\dd h\\
				&=C_L\int_0^\theta r^{(1-\alpha)/2}\,\dd r
				\le C'_L\theta^{(3-\alpha)/2}.
			\end{aligned}
		\]
		Combining the two estimates and letting $H\downarrow0$ with $L,\theta,\xi$ fixed, we obtain
		\[
			\limsup_{H\downarrow0}\frac1H\int_0^H\langle\mathcal R_h\rangle\,\dd h
			\le \xi+C'_L\theta^{(3-\alpha)/2}.
		\]
		We may now let $\xi\downarrow0$ and then $\theta\downarrow0$.
	\end{proof}

	\subsection{Heat averages and the proof of uniqueness}

	We have retained $\mathcal B$ in \eqref{u:high-point} because its $p_h$-average
	is the difference between the two sides of Jensen's inequality for $\Phi$. After integration
	in space and time with the weight below, the negative derivative of this difference
	with respect to $h$ gives precisely the heat term in \eqref{u:heat-identity}.

	Define $Z_h(s,x):=(D,A)$ and, at density times, $Z_0(s,x):=(d_s(x),w_s(x))$.
	Then $Z_h=P_h Z_0$ at these times. For $\tau\le s\le T$ and $0\le h\le H<1$
	let $\omega_{s,h}=P_{T+1-s-h}\psi$ and put
	\[
		F_s(h)=\E\int_\R\omega_{s,h}(x)\Phi(Z_h(s,x))\,\dd x,\qquad
		\mathfrak D(h)=\int_\tau^T\big(F_s(0)-F_s(h)\big)\,\dd s .
	\]
	We use $F_s(0)$ only for a.e.\ $s$. The choice of weight gives
	\[
		P_h\omega_{s,h}=\omega_{s,0},\qquad
		\partial_s\omega_{s,h}=\partial_h\omega_{s,h}.
	\]
	In taking $h$-derivatives below we keep $L$ and $\delta=H^\gamma$ fixed,
	so that $\Phi$ does not change with $h$.

	\begin{lemma}\label{u:physical}
		We have $\mathfrak D(0+)=0$ and $\mathfrak D(h)\ge0$. For $0<h\le H$,
		\begin{equation}\label{u:heat-identity}
			F_T(h)-F_\tau(h)=-\mathfrak D'(h)+
			\E\int_\tau^T\int_\R\omega_{s,h}(x)\mathcal J_h(s,x)\,\dd x\,\dd s .
		\end{equation}
	\end{lemma}

	\begin{proof}
		By symmetry of $p_h$ and $P_h\omega_{s,h}=\omega_{s,0}$,
		\begin{equation}\label{u:jensen}
			\begin{aligned}
				\mathfrak D(h)
				&=\E\int_\tau^T\int_\R\omega_{s,h}(x)
				\big(P_h[\Phi(Z_0)](x)-\Phi(Z_h(s,x))\big)\,\dd x\,\dd s\\
				&=\E\int_\tau^T\int_\R\omega_{s,h}(x)
				\int_\R p_h(x-y)\mathcal B(d_s(y),w_s(y);D,A)\,\dd y\,\dd x\,\dd s
				\ge0 .
			\end{aligned}
		\end{equation}
		In the second equality the linear term in $\mathcal B$ integrates to zero
		since $P_hZ_0=Z_h$. As $h\downarrow0$, both terms in parentheses in the first line
		converge to $\Phi(Z_0)$ in $L^1(\R)$ for a.e.\
		$(\omega,s)$, by strong continuity of $P_h$ and the Lipschitz property of $\Phi$.
		As $0\le\Phi(Z_0)\le w_s$ and $\omega_{s,h}\le1$, the spatial integral is bounded
		by $X_s(1)+Y_s(1)$. Hence $\mathfrak D(0+)=0$ by \eqref{eq:conditional}
		and dominated convergence.

		Fix $0<h\le H$ and $x\in\R$. Taking $p_h(x-\cdot)$ as a test function in \eqref{eq:spde}
		and using $\frac12\Delta p_h=\partial_h p_h$, we obtain
		\[
			\dd Z_h(s,x)=\partial_h Z_h(s,x)\,\dd s+
			\int_\R\int_0^\infty \Delta Z\,\widetilde N(\dd s,\dd y,\dd\ell),
			\qquad \Delta Z=p_h(x-y)\ell(a_-,a_+).
		\]
		Write $Z=Z_h(s,x)$ and $Z_-=Z_h(s-,x)$, which agree for a.e.\ $s$.
		To compute $F_T(h)-F_\tau(h)$ in \eqref{u:heat-identity} we would like to apply
		It\^o's formula to $\omega_{s,h}(x)\Phi(Z)$ and take expectations. Since $\Phi$ is not
		differentiable at $(0,0)$, put $\Phi_\epsilon(D,A)=\Phi(D,A+\epsilon)$ for $\epsilon>0$
		and write $F_s^\epsilon$ and $\mathcal J_h^\epsilon$ for the corresponding quantities.
		Applying It\^o's formula, we obtain
		\[
			\begin{aligned}
				\dd[\omega_{s,h}\Phi_\epsilon(Z)]
				&=\underbrace{\big[(\partial_s\omega_{s,h})\Phi_\epsilon(Z)
				+\omega_{s,h}\nabla\Phi_\epsilon(Z)\cdot\partial_h Z\big]}
				_{\displaystyle \partial_h[\omega_{s,h}\Phi_\epsilon(Z)]}\,\dd s\\[4pt]
				&+\underbrace{\omega_{s,h}\int_\R\int_0^\infty
				\big[\Phi_\epsilon(Z+\Delta Z)-\Phi_\epsilon(Z)
				-\nabla\Phi_\epsilon(Z)\cdot\Delta Z\big]\,\nu(\dd\ell)\,\dd y}
				_{\displaystyle \omega_{s,h}\mathcal J_h^\epsilon(s,x)}\,\dd s\\[4pt]
				&+\underbrace{\omega_{s,h}\int_\R\int_0^\infty
				\big[\Phi_\epsilon(Z_-+\Delta Z)-\Phi_\epsilon(Z_-)\big]\,
				\widetilde N(\dd s,\dd y,\dd\ell)}
				_{\displaystyle \dd M_s}.
			\end{aligned}
		\]
		Integrate from $\tau$ to $T$, take expectations and then integrate in $x$.
		Since $\Phi_\epsilon(Z)\le A$, the left hand side tends to $F_T(h)-F_\tau(h)$ as
		$\epsilon\downarrow0$ by \eqref{eq:conditional}.

		In the first term we used $\partial_s\omega_{s,h}=\partial_h\omega_{s,h}$.
		For $0<h_0\le h\le H$, the Gaussian bounds on $p_h$ and $\partial_h p_h$
		along with $|\partial_h\omega_{s,h}|\le\omega_{s,h}/2$
		and the uniform Lipschitz bound on $\Phi_\epsilon$ give
		$|\partial_h[\omega_{s,h}\Phi_\epsilon(Z)]|\le C_{h_0,H}P_{2H}(X_s+Y_s)(x)$.
		This bound is integrable by \eqref{eq:conditional} and holds also at $\epsilon=0$,
		since $A=0$ implies that both measures vanish. Thus $\mathfrak D$ is continuously
		differentiable on $(0,H]$. Applying dominated convergence to the first term, we obtain
		\[
			\E\int_\tau^T\int_\R\partial_h[\omega_{s,h}\Phi_\epsilon(Z)]\,\dd x\,\dd s
			=\frac{\dd}{\dd h}\int_\tau^T F_s^\epsilon(h)\,\dd s
			\ \longrightarrow\ \frac{\dd}{\dd h}\int_\tau^T F_s(h)\,\dd s
			=-\mathfrak D'(h).
		\]

		The integrand of $M$ is bounded in absolute value by $C\ell p_h(x-y)a_+$,
		with $a_+^\alpha\le Cw_s(y)$. It follows from \eqref{eq:conditional} and the observation
		after \eqref{eq:weakLp} that the third term has mean zero.

		It remains to let $\epsilon\downarrow0$ in the second term. Here the Lipschitz bound
		alone does not suffice since $\int_0^1\ell\,\nu(\dd\ell)=\infty$. Write $\Delta Z=(d,j)$
		and put $a:=A+\epsilon$. The expression in brackets is $\mathcal B(D+d,a+j;D,a)$.
		For $A>0$ the quadratic estimates in the proof of Lemma~\ref{u:jump}, applied at $(D,a)$,
		together with the Lipschitz bound give, uniformly in $\epsilon$,
		\[
			0\le\mathcal B(D+d,a+j;D,a)
			\le C\left(\frac{j^2}{\sigma_\delta(a)}\wedge j\right)
			\le C_{\delta,L}(1+A^{-1})(j^2\wedge j),
		\]
		since $|d|\le j$ and $1/\sigma_\delta(a)=1/\delta+L/a\le1/\delta+L/A$.
		As $j=p_h(x-y)a_+\ell$, scaling in $\ell$ gives
		\[
			\int_\R\int_0^\infty(j^2\wedge j)\,\nu(\dd\ell)\,\dd y
			=C_\alpha\int_\R p_h(x-y)^\alpha a_+^\alpha\,\dd y
			\le C_h P_hw_s(x)=C_h A .
		\]
		The factor $A$ cancels the $A^{-1}$ in the previous bound, so the integral of the majorant
		is at most $C_{h,\delta,L}(1+A)$. On $\{A=0\}$ we take the majorant to be zero,
		since at density times $j=0$ for a.e.\ $y$. Since $\omega_{s,h}\le C_T\psi$,
		\eqref{eq:conditional} gives $\E\int_\tau^T\int_\R\omega_{s,h}(1+A)\,\dd x\,\dd s<\infty$.
		Dominated convergence in the second term now proves \eqref{u:heat-identity}.
	\end{proof}

	For fixed $\delta,L$ the same estimate gives integrability of the weighted jump term
	in \eqref{u:heat-identity} down to $h=0$. Indeed $p_h^\alpha\le Ch^{(1-\alpha)/2}p_h$ gives the
	upper bound $C_{\delta,L}h^{(1-\alpha)/2}(1+A)$ after integration in $\ell,y$. The assertion
	follows from $(1-\alpha)/2>-1$, $\omega_{s,h}\le C_T\psi$ and \eqref{eq:conditional}.

	\begin{proof}[Proof of Proposition~\ref{prop:unique}]
		Fix $0<\tau<T$ and $0<h_*<1$, and put $\zeta_s=X_s-Y_s$. We shall bound
		$\E\int\omega_{T,h_*}|P_{h_*}\zeta_T|\,\dd x$ by a quantity tending to zero with $\tau$.
		To this end, we fix $h_*$ and average \eqref{u:heat-identity} over $0<h\le H<h_*$.
		Take $L\ge1$, $\delta=H^\gamma$ and $B_\delta=L\delta\le1$.

		\emph{Step 1. An upper bound on the jump term.}
		We apply \eqref{u:compensator} of Lemma~\ref{u:jump} to the jump term
		in \eqref{u:heat-identity}. On $\{A>B_\delta\}$ use \eqref{u:high-point}
		of Lemma~\ref{u:high} to estimate $\mathcal S_h$. For the term containing $\mathcal B$,
		keep the weight $\omega_{s,h}$ and drop the indicator of $\{A>B_\delta\}$ by nonnegativity.
		Since $p_h^\alpha\le Ch^{(1-\alpha)/2}p_h$, \eqref{u:jensen} bounds this term
		by $k(h)\mathfrak D(h)$, where $k(h)=C\delta^{1-\alpha}h^{(1-\alpha)/2}$.
		In all other terms we may use $\omega_{s,h}\le C_T\psi$. On $\{A\le B_\delta\}$
		the part of $\mathcal S_h$ left after \eqref{u:low-sign} is precisely $\mathcal R_h$.
		Combining these estimates with \eqref{u:comp-average} and \eqref{u:source}, we obtain
		\begin{equation}\label{u:absorption}
			\begin{aligned}
				F_T(h)-F_\tau(h)&\le -\mathfrak D'(h)+k(h)\mathfrak D(h)+e(h),\\
				e(h)&=C h^{(1-\alpha)/2}\delta^{2+q-\alpha}L^{1+q-\alpha}
				+C\langle\mathcal R_h\rangle.
			\end{aligned}
		\end{equation}
		Here we used $L^{q-\alpha}\le L^{1+q-\alpha}$, and $C$ may depend
		on $\tau,T$ but is independent of $H,L$. To average the first term in $e(h)$,
		recall that $\delta=H^\gamma$. Thus
		\[
			\frac{\delta^{2+q-\alpha}}{H}\int_0^H h^{(1-\alpha)/2}\,\dd h
			=\frac{2}{3-\alpha}H^{(1-\alpha)/2+\gamma(2+q-\alpha)}
			=\frac{2}{3-\alpha}H^{\Lambda-1}.
		\]
		For fixed $L$ the average of the second term tends to zero by Lemma~\ref{u:low}. Hence
		\begin{equation}\label{u:powers}
			\frac1H\int_0^H e(h)\,\dd h\le CH^{\Lambda-1}L^{1+q-\alpha}+o_H(1)
			\qquad\text{for fixed }L.
		\end{equation}
		\emph{Step 2. Integration with respect to $h$.} Put $a(h)=\exp(-\int_0^h k(v)\,\dd v)$.
		Since $\gamma(\alpha-1)=(3-\alpha)/2$,
		\[
			\int_0^H k(v)\,\dd v=\frac{2C}{3-\alpha}\delta^{1-\alpha}H^{(3-\alpha)/2}=\frac{2C}{3-\alpha}.
		\]
		Hence $c\le a\le1$ uniformly in $H,L$. As $a'=-ka$, we have
		$a(-\mathfrak D'+k\mathfrak D)=-(a\mathfrak D)'$. Multiply \eqref{u:absorption} by $a$,
		integrate over $[\varepsilon,H]$ and let $\varepsilon\downarrow0$.
		Since $\mathfrak D(0+)=0$ by Lemma~\ref{u:physical}, this gives
		\begin{equation}\label{u:averaged}
			\int_0^H a(h)[F_T(h)-F_\tau(h)]\,\dd h
			\le -a(H)\mathfrak D(H)+\int_0^H a(h)e(h)\,\dd h.
		\end{equation}

		\emph{Step 3. Compare the endpoints.} At time $T$ keep $h_*$ fixed
		and put $\omega_{T,h_*}=P_{1-h_*}\psi$. Since $P_{h_*-h}\omega_{T,h_*}=\omega_{T,h}$,
		positivity, symmetry and $|D|\le\Phi(D,A)+\delta$ give
		\[
			\E\int \omega_{T,h_*}|P_{h_*}\zeta_T|\,\dd x
			\le \E\int\omega_{T,h}|P_h\zeta_T|\,\dd x
			\le F_T(h)+\delta\|\psi\|_1 .
		\]
		At time $\tau$ we test both equations against $p_{h+\tau-s}(x-\cdot)$
		for $0\le s\le\tau$. The initial terms cancel. By \eqref{eq:weakLp}
		and $|u^{1/\alpha}-v^{1/\alpha}|^\alpha\le u+v$,
		\[
			\E|P_h\zeta_\tau(x)|\le C\left(\E\int_0^\tau\!\int p_{h+\tau-s}(x-y)^\alpha
			(u_s(y)+v_s(y))\,\dd y\,\dd s\right)^{1/\alpha}.
		\]
		Apply H\"older's inequality in $\psi(x)\,\dd x$. Since $\omega_{\tau,h}\le C_T\psi$,
		\eqref{eq:conditional} and $\int p_v^\alpha=Cv^{(1-\alpha)/2}$ give
		\[
			F_\tau(h)\le C_T \E\int \psi|P_h\zeta_\tau|\,\dd x
			\le C_T\left(\mu(1)\int_0^\tau(h+\tau-s)^{(1-\alpha)/2}\,\dd s\right)^{1/\alpha}
			\le C_T\mu(1)^{1/\alpha}\tau^{(3-\alpha)/(2\alpha)} .
		\]
		This bound is uniform in $\tau$ and $h$ for fixed $T$.

		\emph{Step 4. Take the limits in order.} Discard $-a(H)\mathfrak D(H)\le0$
		in \eqref{u:averaged} and divide by $\int_0^H a(h)\,\dd h\ge cH$. This normalized average
		preserves the constant $C_T$ in the bound for $F_\tau(h)$, even though $c$ may depend
		on $\tau$. Combining the bounds at $T$ and $\tau$ with \eqref{u:powers}, we obtain
		\[
			\E\int\omega_{T,h_*}|P_{h_*}\zeta_T|\,\dd x
			\le C_T\mu(1)^{1/\alpha}\tau^{(3-\alpha)/(2\alpha)}
			+H^\gamma\|\psi\|_1+CH^{\Lambda-1}L^{1+q-\alpha}+o_H(1).
		\]
		Let $H\downarrow0$ with $L$ fixed. If $\Lambda>1$, all but the first term
		on the right tend to zero. If $\Lambda=1$, Lemma~\ref{u:low} still gives a vanishing
		average for $\langle\mathcal R_h\rangle$, but the term $CL^{1+q-\alpha}$ remains.
		Since $q<\alpha-1$, we can let $L\uparrow\infty$ to obtain in both cases
		\[
			\E\int\omega_{T,h_*}|P_{h_*}\zeta_T|\,\dd x\le C_T\mu(1)^{1/\alpha}\tau^{(3-\alpha)/(2\alpha)} .
		\]
		Let $\tau\downarrow0$. Strict positivity of $\omega_{T,h_*}$ and continuity of
		$P_{h_*}\zeta_T$ imply $P_{h_*}\zeta_T=0$ everywhere almost surely. Take $h_*=1/n$, $n\ge2$,
		on a common event of probability one. Weak convergence as $n\to\infty$ gives $\zeta_T=0$.
		Intersect over rational $T>0$ and use right continuity to obtain indistinguishability.
	\end{proof}

	\subsection{A rational enclosure of the critical index}\label{sec:cert}

	It remains to locate the value of $\alpha$ for which $\Lambda_\alpha=1$.
By Proposition~\ref{prop:spectral}, it suffices to show
	that $\Lambda_\alpha-1$ has opposite signs at the two endpoints in \eqref{eq:enclosure}.
	We reduce the comparison on the line to two initial value problems on $[0,10]$.
	In the proof we treat each terminating decimal as an exact rational number.

	\begin{proposition}\label{prop:certificate}
		For the endpoints $\alpha_-<\alpha_+$ in \eqref{eq:enclosure}, we have
		$\Lambda_{\alpha_-}>1>\Lambda_{\alpha_+}$.
	\end{proposition}
	\begin{proof}
		\emph{Step 1.} We compare trial profiles with the point-source profile.
		Define $U:=x+F'/F$. By \eqref{eq:profile},
		\[
			(F'+xF)'=2F\left(F^{\alpha-1}-\frac{1}{\alpha-1}+\frac12\right).
		\]
		The right side changes sign at most once, from positive to negative, and $F'+xF$
		vanishes at zero and at infinity. Hence $0\le U(x)\le x$ for $x\ge0$. Also $U(10)<5$
		for the powers under consideration. In fact $U'=1-2/(\alpha-1)+2F^{\alpha-1}+(x-U)U$,
		whose value at $U=x/2$ for $x\ge10$ is strictly larger than $1/2$ when $\alpha>1.9$.
		If $U(10)\ge5$, then $U(x)\ge x/2$ for $x\ge10$, giving $F(x)\ge c e^{-x^2/4}$,
		contrary to \eqref{eq:profile}.

		For each $\alpha\in\{\alpha_-,\alpha_+\}$, we take $w_0$ from Table~\ref{tab:shots} and solve
		\begin{equation}\label{eq:shoot}
			\begin{aligned}
				w'&=(\alpha-1)(u-x)w, &u'&=1-\frac{2}{\alpha-1}+2w+(x-u)u,\\
				g'&=v, &v'&=xv+2(\alpha w-1)g,\\[-2pt]
				(w,u,g,v)(0)&=(w_0,0,1,0).
			\end{aligned}
		\end{equation}
		The true pair is $(F^{\alpha-1},U)$. Solutions of the first two equations are strictly
		ordered for $x>0$ by their initial values of $w$. Indeed for two such pairs,
		\[
			(\log(w_1/w_2))'=(\alpha-1)(u_1-u_2),\qquad
			(u_1-u_2)'=2(w_1-w_2)+(x-u_1-u_2)(u_1-u_2).
		\]
		Variation of constants prevents a first loss of strict order.

		\begin{table}[ht]
			\centering\small
			\caption{Initial values and outward enclosures at $x=10$.}
			\label{tab:shots}
			\begin{tabular}{@{}ccc@{}}\toprule
				$\alpha$ & $w_0$ & $u(10)$\\\midrule
				$1.91668358684080516$ & $0.7974490053875741658705$ & $[-0.135979,-0.135978]$\\
				$1.91668358684080517$ & $0.79744900538757415204$ & $[6.144829,6.144830]$\\
				\bottomrule
			\end{tabular}\par\smallskip
			\begin{tabular}{@{}ccc@{}}\toprule
				Index & $g(10)$ & $v(10)$\\\midrule
				$\alpha_-$ & $[605.868568,605.868569]$ & $[4790.308003,4790.308004]$\\
				$\alpha_+$ & $[-110.234903,-110.234902]$ & $[-2146.416345,-2146.416344]$\\
				\bottomrule
			\end{tabular}
		\end{table}

		\emph{Step 2.} For $\alpha_-$ the trial potential $\alpha_- w$ is strictly below
		$W_{\alpha_-}$ on $[0,10]$ because $u(10)<0$. We verify below that $g>0.99988$
		throughout this interval and $99v(10)>20g(10)$. Extend $g$ by evenness to $[-10,10]$
		and put $g(x)=g(10)(x^2-1)/99$ for $|x|>10$. Then $-\mathcal A g=g$ for $|x|>10$
		and $g'(10+)=20g(10)/99<v(10)=g'(10-)$. By symmetry $g'$ jumps down at $-10$ as well.
		Thus $(K_{\alpha_-}-1)g$ is a nonnegative distribution, strictly positive on $(-10,10)$.
		Integration by parts on the three intervals against the positive ground state gives
		$(\Lambda-1)\langle g,\varphi\rangle_m>0$. Both jumps contribute positive boundary terms,
		and the polynomial growth of $g$ permits cutoffs at infinity.

		For $\alpha_+$ we have $u(10)>5$, so the trial potential is strictly above $W_{\alpha_+}$.
		Since $g(10)<0$, there is a first zero $x_0\in(0,10)$. We extend $g$ from $[0,x_0]$
		to $[-x_0,x_0]$ by symmetry and set it equal to zero elsewhere.
		The resulting function belongs to $H^1(m)$. Integration by parts
		shows that the Rayleigh quotient of $g$ is one for the trial potential.
		It is therefore strictly less than one for $W_{\alpha_+}$.

		\emph{Step 3.} We verify the signs by a Taylor method with interval arithmetic.
		For a general account of such methods, see Nedialkov, Jackson and Corliss \cite{NJC}.
		Write the right side of \eqref{eq:shoot} as $f(x,y)$ for $y=(w,u,g,v)$. We take $500$
		steps of length $h:=1/50$. Given the left endpoint $x$ and an enclosure $Y$ of $y(x)$,
		set $X=[x,x+h]$. Choose a box $D$ satisfying
		\begin{equation}\label{eq:box}
			Y+[0,h]f(X,D)\subset\operatorname{int}D.
		\end{equation}
		If the solution first reached the boundary of $D$ at $x+t$,
		$0\le t\le h$, integration of the equation up to that point would give
		$y(x+t)\in Y+[0,h]f(X,D)\subset\operatorname{int}D$, a contradiction.
		Boundedness in $D$ also ensures continuation through the whole step.
		For a point or interval pair $(x,Y)$ compute
		\[
			c_0=Y,\qquad
			c_{i+1}=\frac{h}{i+1}[\theta^i]\,
			f\left(x+h\theta,\sum_{j=0}^i c_j\theta^j\right).
		\]
		Here $[\theta^i]$ takes the coefficient by polynomial convolution.
		Taylor's theorem applied separately to each component encloses the next endpoint by
		\[
			Y_{\rm next}=\sum_{i=0}^{33} c_i(x,Y)+c_{34}(X,D).
		\]
		Indeed, $c_i$ encloses $h^i y^{(i)}/i!$ at the starting point. The four components need
		not have the same intermediate point in Taylor's formula. Since the solution stays in $D$
		on $X$, each remainder is enclosed by the corresponding component of $c_{34}(X,D)$.

		We represent each interval as $[l/S,r/S]$, where $l,r$ are integers and $S:=10^{76}$.
		For products, divide the extreme endpoint products by $S$ and round outwards.
		In convolutions sum the integer lower and upper numerators before rounding. In the first
		two equations use $x-u$ and the constant $1-2/(\alpha-1)$ with outward rounding.
		To enlarge an interval add $\lfloor(r-l)/8\rfloor+10^{40}$ integer units at each end.
		For the first choice of $D$ enlarge each component of $Y$ as above. The left hand side
		of \eqref{eq:box} is computed by adding to $Y$ the interval hull of zero and $c_1(X,D)$.
		If strict inclusion fails in a component, replace that component of $D$ by the enlargement
		of the hull of its present value and its image. Repeat until \eqref{eq:box} holds.
		The computation verifies Table~\ref{tab:shots} and the signs in Step~2. Each
		step takes at most four box tests. In the first row all accepted boxes have $g>0.99988$.
	\end{proof}

	\section{Regularization and selection of Poisson marks}\label{sec:construction}

	We shall compare two paths which agree before a given mark of $N$ but receive different
	masses at that mark. For this purpose we first construct the solution of a regularized
	equation as a measurable function of $N$. We can then change the size of one mark and use
	the same noise thereafter.

	\subsection{Regularization and convergence}\label{sec:regularization}

	Mytnik~\cite[Theorems~1.5 and~1.6]{Mytnik} proved weak existence for \eqref{spde}
	for every $1<\alpha<2$ and $\mu\in\MF$. The compensated Poisson representation \eqref{L}
	of the stable martingale measure yields the formulation in Definition~\ref{def:solution},
	after enlarging the probability space if necessary (see Hughes~\cite{Hughes25}).

	For $d>0$, we replace the jump mass $zu^{1/\alpha}$ in the compensated
	integral of \eqref{eq:spde} by
	\[
		J_d(u,z):=(zu^{1/\alpha}-d)_+,\qquad u\ge0 .
	\]
	We call $(s,y,z)$ \emph{effective} if $J_d(u_s(y),z)>0$, i.e., if $zu_s(y)^{1/\alpha}>d$.
	Since $u_s(y)$ enters this inequality, the same point of $N$ may cause a jump in only
	one of two solutions. For $x\ge y_0\ge0$, put $g:=x^{1/\alpha}-y_0^{1/\alpha}$.
	We then have $0\le J_d(x,z)-J_d(y_0,z)\le zg$ and
	\begin{equation}\label{m:coeff}
		g^\alpha\le x-y_0,\qquad
		\alpha y_0^{1-1/\alpha}g\le x-y_0,\qquad
		x^{1-1/\alpha}g\le x-y_0 .
	\end{equation}
	The first two bounds follow from H\"older continuity of the root and convexity of the power
	function, respectively. The last follows from $x^{1-1/\alpha}y_0^{1/\alpha}\ge y_0$.

	Let $f$ be a nonnegative Borel function with $f(0)=0$. For $u>0$, making the change
	of variables $r=zu^{1/\alpha}-d$ on $\{zu^{1/\alpha}>d\}$, we obtain
	\[
		\int_0^\infty f(J_d(u,z))\,\nu(\dd z)
		=c_\alpha u\int_0^\infty f(r)(r+d)^{-1-\alpha}\,\dd r .
	\]
	At $u=0$ the left side vanishes. In particular, the jump rate and the compensating drift
	are both linear in the density,
	\begin{equation}\label{eq:effective}
		\int_0^\infty\!\1_{\{J_d(u,z)>0\}}\,\nu(\dd z)
		=\frac{c_\alpha}{\alpha}d^{-\alpha}u,\qquad
		\int_0^\infty\! J_d(u,z)\,\nu(\dd z)=b_du,\qquad
		b_d=\frac{c_\alpha d^{1-\alpha}}{\alpha(\alpha-1)} .
	\end{equation}

	The same change of variables gives the branching mechanism for the regularized process.
	In Section~\ref{sec:marks} we use it to compare Laplace transforms,
	and in Section~\ref{sec:transfer} to identify the additional drift. For $\xi\ge0$, define
	\[
		\psi_d(\xi):=c_\alpha\int_0^\infty
		(e^{-\xi r}-1+\xi r)(r+d)^{-1-\alpha}\,\dd r .
	\]
	Then
	\begin{equation}\label{eq:branch-cutoff}
		\int_0^\infty \big(e^{-\xi J_d(u,z)}-1+\xi J_d(u,z)\big)\,\nu(\dd z)
		=u\psi_d(\xi),\qquad
		0\le \xi^\alpha-\psi_d(\xi)\le C\xi^2d^{2-\alpha}.
	\end{equation}
	Indeed, by \eqref{eq:levy} and $0\le e^{-\xi r}-1+\xi r\le \xi^2r^2/2$,
	\[
		0\le \xi^\alpha-\psi_d(\xi)
		\le \frac{c_\alpha \xi^2}{2}\int_0^\infty r^2
		\big[r^{-1-\alpha}-(r+d)^{-1-\alpha}\big]\,\dd r .
	\]
	Putting $r=dv$, we obtain the factor $d^{2-\alpha}$. The remaining integral is finite
	since its integrand is $O(v^{1-\alpha})$ at zero and $O(v^{-\alpha})$ at infinity.

	Wang, Yan and Zhou \cite{WYZ} proved a comparison principle on a bounded interval for monotone
	Lipschitz coefficients and one-sided stable noise. Here \eqref{eq:effective} allows a direct
	construction on the whole line from a finite initial measure.

	\begin{proposition}\label{prop:existence}
		Fix $1<\alpha<2$. For each $d>0$ the regularized equation admits a solution depending
		measurably on $(\mu,N)$. Under the same noise, ordered initial measures yield ordered
		solutions. For every $\mu\in\MF$ and $T>0$, as $d\downarrow0$ the densities converge
		in law in $L^1([0,T]\times\R)$ to the density of a weak solution of \eqref{eq:spde}
		with initial state $\mu$.
	\end{proposition}

	\begin{proof}
		\emph{Step 1. Construction and comparison.}
		Let $\lambda$ be the initial measure. By the second equality in \eqref{eq:effective},
		the compensating drift is $-b_d X_{s-}\,\dd s$. Thus until the first effective mark
		we have $X_{s-}=e^{-b_ds}\lambda P_s$ and $u_s(y)=e^{-b_ds}P_s\lambda(y)$ for $s>0$.
		By the first equality in \eqref{eq:effective} the rate of effective marks at time $s$ is
		\[
			\frac{c_\alpha}{\alpha}d^{-\alpha}e^{-b_ds}\lambda(1).
		\]
		It is locally integrable, so the first effective time is well defined, possibly infinite.
		At the first effective mark $(s,y,z)$, if there is one, put
		\[
			X_s=X_{s-}+J_d(u_s(y),z)\delta_y
		\]
		and start afresh from $X_s$ with the noise after $s$. Using the killed heat flow
		on intervals open on the left and closed on the right gives a predictable $u$ and ensures
		that the density in $J_d$ is evaluated just before the jump.

		To see that the first effective mark is measurable in $(\lambda,N)$,
		note that $ze^{-b_ds/\alpha}(P_s\lambda(y))^{1/\alpha}>d$ is a Borel condition
		on $(\lambda,s,y,z)$. Counting the points satisfying this inequality up
		to each rational time gives the first jump time. Restricting the counts to rectangles
		in $(y,z)$ with rational endpoints gives the location and size of the mark.
		At each restart we apply the same argument to the shifted point measure.

		Let $\tau_n^d$ be the $n$th effective jump time, with value infinity
		if fewer than $n$ effective marks occur. By first stopping at fixed
		mass levels and applying the compensation formula, we see that the total mass
		stopped at $\tau_n^d$ is a nonnegative local martingale. In particular
		$\E X_{s\wedge \tau_n^d}(1)\le\lambda(1)$. Since $\1_{\{s\le \tau_n^d\}}$ is predictable,
		we can apply the compensation formula to the number of effective marks up
		to $T\wedge\tau_n^d$. By \eqref{eq:effective} we obtain
		\[
			\begin{aligned}
				n\Prob(\tau_n^d\le T)
				&\le \frac{c_\alpha}{\alpha}d^{-\alpha}
				\E\int_0^T\1_{\{s\le \tau_n^d\}}X_{s-}(1)\,\dd s\\
				&\le \frac{c_\alpha}{\alpha}d^{-\alpha}T\lambda(1).
			\end{aligned}
		\]
		For the last inequality we used $X_{s-}(1)=X_s(1)$ for a.e.\ $s$ and the preceding bound
		on $\E X_{s\wedge\tau_n^d}(1)$. Applying monotone convergence to the middle expression
		as $n\uparrow\infty$, we see that the number of jumps on $[0,T]$ has finite expectation.
		This completes the construction of a weakly c\`adl\`ag solution.

		To prove comparison, we start the two processes from ordered initial measures and list
		in increasing order the times in $[0,T]$ at which either process jumps. The heat
		flow with killing preserves order between these times. At a mark the larger density
		receives at least as much mass as the smaller one by monotonicity of $J_d(\cdot,z)$.
		Induction gives comparison at all times.

		In Section~\ref{sec:marks} we shall also consider the successive points of $N$
		in a fixed set of finite intensity. At each such time $s$, we may start afresh from $X_s$
		with the independent noise after $s$, even if the mark at $s$ is ineffective.

		\emph{Step 2. Uniform estimates and tightness.}
		For the regularized process with all marks and initial state $\mu$, Fatou's lemma gives
		$\E X_t(1)\le\mu(1)$ and hence $\E\int_0^T\int_\R u_s(y)\,\dd y\,\dd s\le T\mu(1)$.
		As $J_d(u,z)\le zu^{1/\alpha}$, the extension of \eqref{eq:weakLp} to integrands
		depending on the mark size gives
		\[
			\Prob\left\{\sup_{t\le T}X_t(1)>v\right\}
			\le CT\mu(1)v^{-\alpha},\qquad v>2\mu(1),
		\]
		uniformly in $d$. Thus $\E\sup_{t\le T}X_t(1)<\infty$ and the mass process is a true
		martingale. Using the backward heat equation with test function $P_{t-r}f$ at time $r$
		and then applying a monotone class argument, we obtain for every bounded Borel $f$
		\begin{equation}\label{m:heat}
			\E[X_t(f)\mid\mathcal F_s]=X_s(P_{t-s}f),\qquad s\le t .
		\end{equation}

		Define $K_T(t,x):=\1_{\{0<t\le T\}}p_t(x)$, extended by zero.
		Then $\|K_T\|_\alpha^\alpha=C\int_0^T t^{(1-\alpha)/2}\,\dd t<\infty$.
		Variation of constants for the finite jump sum and the linear compensator gives,
		for almost every $(t,x)$ with $0<t\le T$,
		\[
			u_t(x)=P_t\mu(x)+
			\int_{(0,t)\times\R\times(0,\infty)}
			p_{t-s}(x-y)J_d(u_s(y),z)\,\widetilde N(\dd s,\dd y,\dd z).
		\]
		Let $D$ be a bounded space--time rectangle and $e$ a translation.
		On the part of $D$ where both times belong to $[0,T]$, the expected $L^1$ norm
		of the difference of the stochastic convolution and its translate is at most
		\[
			C|D|^{1-1/\alpha}
			\left(\E\int_0^T\!\int_\R u_s(y)\,\dd y\,\dd s\right)^{1/\alpha}
			\|K_T(\cdot+e)-K_T\|_\alpha .
		\]
		Indeed, apply \eqref{eq:weakLp} with the absolute kernel difference times
		$u_s(y)^{1/\alpha}$ as the dominating coefficient, then use H\"older's inequality
		on the rectangle and Fubini's theorem. The bound tends to zero uniformly in $d$
		by continuity of translations in $L^\alpha$. For $P_t\mu$ use continuity in $L^1$.
		For the extension by zero, the expected contribution from times with just one argument
		in $[0,T]$ is at most $2|e|\mu(1)$. By \eqref{m:heat} the expected integral over
		$[0,T]\times[-R,R]^c$ is $\int_0^T(\mu P_s)([-R,R]^c)\,\dd s\to0$ as $R\to\infty$.

		Write $u^d$ for the density at cutoff $d$. Approximate $u^d$ by its averages over
		a rectangular grid on $[0,T]\times[-R,R]$ and put the approximation equal to zero outside.
		First take $R$ large to make the expected error outside the rectangle small.
		On the rectangle, averaging the translation estimate over displacements within a cell
		shows that the expected $L^1$ error there tends to zero with the mesh, uniformly in $d$.
		Given $\eta>0$, choose $R$ by the first moment bound and then finite-rank averaging
		operators $\mathcal P_k$ so that
		\[
			\sup_d\Prob(\|u^d\|_1>R)\le\eta/2,\qquad
			\sup_d\Prob(\|u^d-\mathcal P_k u^d\|_1>2^{-k})
			\le\eta\,2^{-k-1}\quad(k\ge1).
		\]
		The set of $f$ with $\|f\|_1\le R$ and $\|f-\mathcal P_k f\|_1\le2^{-k}$ for every
		$k$ is closed. Its image under $\mathcal P_k$ is bounded in a finite-dimensional space
		and admits a finite $2^{-k}$-net. The same net covers the original set at radius $2^{1-k}$.
		Thus the set is compact, and the union bound gives it probability at least $1-\eta$
		for every $d$. Since $\|u^d\|_1\le T\sup_{t\le T}X_t(1)$, the tail bound on the supremum
		also gives uniform integrability of the $L^1$ norms.

		\emph{Step 3. Identification of joint limits.}
		In Section~\ref{sec:growth} we shall need joint convergence along a subsequence
		for finitely many regularized fields driven by the same Poisson random measure.
		The fields may have different fixed initial measures, and their cutoffs may tend to zero
		along different sequences. By Step~2 and a diagonal argument over integer time horizons,
		we may take a joint subsequential limit of the fields in the preceding $L^1$ spaces
		and of the common noise in the vague topology on $[0,\infty)\times\R\times(0,\infty)$.

		We first check that $N$ is still a Poisson random measure relative to the joint filtration.
		Fix $s$ and let $B$ be a bounded continuous function of the fields and the point measure
		restricted to $[0,s]$. For $0\le g\in C_c((s,\infty)\times\R\times(0,\infty))$ we have,
		at each stage of the approximation,
		\[
			\E[B e^{-N(g)}]=\E[B]\,\E[e^{-N(g)}].
		\]
		The restriction of a field to $[0,s]$ is continuous in $L^1$, and the limiting point
		measure a.s.\ has no atom at time $s$. We may therefore pass to the limit in this equality.
		A monotone class argument gives independence of the future noise from the joint past.
		For the usual augmentation, we apply the same argument at $s+\eta$, with $g$ supported
		after $s+\eta$, and let $\eta\downarrow0$.

		We next consider one of the fields, with initial measure $\mu$ and cutoffs
		$d_i\downarrow0$. Write $(u_i,N_i)$ for this field and the common noise at level $i$,
		and $(u,N)$ for their limit in law. For any $\phi\in C_c^\infty(\R)$ we pass to the limit
		in the weak equation in $L^1(0,T)$. The field pairings with $\phi$ and the time
		integrals of the pairings with $\phi''$ are continuous in the space--time $L^1$ norm.
		In the stochastic integral we make two successive replacements,
		\[
			J_{d_i}(u_i,z)\ \longrightarrow\ z u_i^{1/\alpha}
			\ \longrightarrow\ z(A_lu_i)^{1/\alpha}.
		\]
		Here $A_l v$ on a time cell of mesh $2^{-l}$ is the average of $v$ over the preceding
		time cell and the current spatial cell of the same mesh. Use zero on the first time cell
		and outside $[-l,l]$, truncate values at $l$ and take time cells open on the left and
		closed on the right. These predictable approximations are $L^1$ contractions and converge
		to the identity uniformly on compact subsets. By tightness and uniform integrability,
		\[
			\lim_{l\to\infty}\sup_i\E\|A_lu_i-u_i\|_1=0,\qquad
			\lim_{l\to\infty}\E\|A_lu-u\|_1=0 .
		\]
		Along a deterministic subsequence $A_lu$ thus converges to $u$ almost everywhere,
		giving a predictable version of $u$.

		For the first replacement we use the fact that, for $w\ge0$,
		\[
			\int_0^\infty |zw^{1/\alpha}-J_d(w,z)|^2\,\nu(\dd z)
			=w\int_0^\infty(r\wedge d)^2\,\nu(\dd r)
			= C_\alpha w d^{2-\alpha}.
		\]
		Splitting the integral at $r=d$ gives $C_\alpha=c_\alpha((2-\alpha)^{-1}+\alpha^{-1})$.
		We apply the isometry and Doob's inequality only to the difference of the stochastic
		integrals. For the test $\phi$ the expected square of the supremum of this difference
		in absolute value is at most $4C_\alpha\|\phi\|_\infty^2 T\mu(1)d_i^{2-\alpha}$. For the
		second replacement, \eqref{eq:weakLp} and $|v^{1/\alpha}-w^{1/\alpha}|^\alpha\le|v-w|$ bound
		the expected supremum of the error by $C\|\phi\|_\infty(\E\|u_i-A_lu_i\|_1)^{1/\alpha}$.
		The second bound also holds for the limiting pair in the joint filtration.

		For fixed $l$, only finitely many cells $C$ enter the averaged integral.
		For each such cell $C$, define the $L^1(0,T)$-valued random variable
		\[
			I_C(N)(t):=\int_{(0,t]\times\R\times(0,\infty)}
			\1_C(s,y)\phi(y)z\,\widetilde N(\dd s,\dd y,\dd z).
		\]
		To see that these paths are measurable functions of the noise,
		first restrict the mark sizes to compact subintervals of $(0,\infty)$ and then
		pass to an almost surely convergent subsequence.
		Since the joint law of $N_i$ and the finitely many paths $(I_C(N_i))_C$ is the same
		for all $i$, the enlarged family $(u_i,N_i,(I_C(N_i))_C)$ is tight.
		Hence in any subsequential limit the added paths equal $(I_C(N))_C$ a.s.
		This proves joint convergence, also with the other fields driven by $N_i$. The finite sum
		\[
			\sum_C (A_lu_i|_C)^{1/\alpha} I_C(N_i)
		\]
		is continuous in the enlarged coordinates. With this substitution the $L^1(0,T)$ distance
		between the two sides of the weak equation, truncated at one, is bounded and continuous
		in these coordinates. Its expectation converges for fixed $l$ as $i\to\infty$,
		and the two error bounds show that the limiting expectation tends to zero as $l\to\infty$.
		The second bound for $(u,N)$ now gives the weak equation in $L^1(0,T)$ a.s.
		The paths $I_C(N)$ enter only in the proof of convergence in law. The filtration is still
		the one generated by the limiting fields and the noise, with the usual augmentation.

		\emph{Step 4. Recovery of the measure path.}
		So far the weak equation holds for almost every time. To obtain a measure at every time,
		we take a countable determining family of smooth functions of compact support, including
		cutoffs $\phi_j\uparrow1$ equal to one on $[-j,j]$ with $\|\phi_j''\|_\infty\to0$.
		The right sides of \eqref{eq:spde} for these cutoffs converge uniformly
		in probability on bounded time intervals to the right side for the constant one.
		Indeed, $\E\int_0^T\int_\R u_s(y)\,\dd y\,\dd s<\infty$, so the heat drift vanishes
		and \eqref{eq:weakLp} controls the stochastic error. We can therefore choose a subsequence
		along which the convergence is almost surely uniform on compact time intervals. Write
		$R_t(\phi)$ for the c\`adl\`ag right-hand side of \eqref{eq:spde}. On a common set of times
		of full Lebesgue measure we have $R_t(\phi)=\int_\R\phi(y)u_t(y)\,\dd y$ for every $\phi$
		in the determining family. At these times $\int_\R u_t(y)\,\dd y=\lim_jR_t(\phi_j)=R_t(1)$.
		Along the chosen subsequence,
		\[
			\int_{(\supp\phi_j)^c}u_t(y)\,\dd y
			\le R_t(1)-R_t(\phi_j)\longrightarrow0
		\]
		uniformly on bounded time intervals. Thus the masses are bounded
		and the measures uniformly tight there.

		Taking right and left limits along this set gives finite measures uniquely determined
		by the countable pairings. The right limits form an adapted weakly c\`adl\`ag process
		with the prescribed initial state, since the right sides of the weak equations are adapted
		and c\`adl\`ag. For each additional test function, the identity holds for almost every
		time and hence, by right continuity, for all times.

		Thus every joint limit yields solutions of \eqref{eq:spde} driven by the same
		$N$ in the joint filtration. For fixed $\mu$, Proposition~\ref{prop:marginal}
		determines the law of the measure path and hence that of the density.
		Indeed, for a.e.\ $s$ we have $P_h X_s\to u_s$ in $L^1(\R)$ as $h\downarrow0$.
		Since $\|P_h X_s-u_s\|_1\le2X_s(1)$ at these times and $s\mapsto X_s(1)$ is bounded
		on $[0,T]$, dominated convergence gives
		$\int_0^T\|P_h X_s-u_s\|_1\,\dd s\to0$ a.s.\ as $h\downarrow0$.
		This proves convergence in law of the densities.
	\end{proof}

	\subsection{The law near a small positive density}\label{sec:mix}

	In the remainder of the paper we write $p=1/(\alpha-1)$ and $\gamma=p-1/2$.
	For $z=\varepsilon^{3/(2\alpha)}$ and $u=\varepsilon^\gamma$ we have
	$J_d(u,z)=(\varepsilon^p-d)_+$, since $(3/2+\gamma)/\alpha=p$. We shall choose marks
	of size comparable to $\varepsilon^{3/(2\alpha)}$ at points $(T,x)$ where $u_T(x)$
	is of order $\varepsilon^\gamma$. To study the effect of changing such a mark we also
	need bounds on the mass already present near $x$ at several distances $\sqrt h$,
	$\varepsilon\le h\le1$. The covariance estimate below will allow us to impose these bounds
	simultaneously in \eqref{eq:screen}.

	Here $X$ solves the original equation \eqref{eq:spde} with $\mu\ne0$. We will transfer the
	resulting integrated estimate to the regularized processes by Proposition~\ref{prop:existence}.
	By translation we may assume $\mu([-1/4,1/4])>0$. By Lebesgue differentiation and Fubini's
	theorem, for almost every $(T,x)\in\mathcal B=[1,2]\times[-1/4,1/4]$, $P_\eta X_T(x)$ converges
	almost surely to $U=u_T(x)$ as $\eta\downarrow0$, as in Lemma~\ref{lem:small-density}.
	Thus \eqref{eq:conditional} determines the joint law of $(X_T,U)$. Fix such a point $(T,x)$.
	For $0<\varepsilon\le1$, define
	\[
		L:=\varepsilon^{1/2-1/(\alpha-1)},\qquad A:=LUe^{-LU},\qquad
		\E_*D:=\frac{\E[AD]}{\E A}.
	\]
	The weight $A$ is zero at $U=0$ and attains its maximum at $U=1/L=\varepsilon^\gamma$.
	Since $\mu\ne0$ and $V_T^L$ is strictly positive, \eqref{u:laplace} gives $\Prob(U>0)>0$,
	so that $\E A>0$. For quadratic branching, Hughes \cite{Hughes} used an exponential
	weight of this type to construct boundary local time. Since $A\le1$, we have
	$\Prob(E)\ge(\E A)\E_*[\1_E]$ for every event $E$.

	For a nonnegative continuous function $f$ with a Gaussian upper bound, define
	\[
		f_h(y):=h^{-1/(\alpha-1)}f(y/\sqrt h),\qquad
		Z_{h,f}:=\exp\{-X_T(f_h(\cdot-x))\}.
	\]
	Let $\Delta_*$ be the gap above the lowest eigenvalue of $K_\alpha$
	and put $\omega_*=\frac16\min(1,(\alpha-1)\rho,\Delta_*)$.

	\begin{proposition}\label{prop:mix}
		Uniformly for almost every $(T,x)\in\mathcal B$, the weight $A=LUe^{-LU}$ satisfies
		$\E A\asymp\varepsilon^\rho$. Let $b>0$, $0<\lambda\le1$ and let $f,f_1,f_2$ be continuous
		with $0\le f(y)\le\lambda e^{-by^2}$ and $0\le f_i(y)\le e^{-by^2}$. Then
		\begin{align}
			\E_*(1-Z_{h,f})&\le C\lambda^{\alpha-1},
			&&\varepsilon\le h\le1,\label{eq:entrance}\\
			|\Cov_*(Z_{h_1,f_1},Z_{h_2,f_2})|
			&\le C(h_1/h_2)^{\omega_*},
			&&\varepsilon\le h_1\le h_2\le1 . \label{eq:mixing}
		\end{align}
		Here $C$ may depend on $\mu,\alpha,b$.
	\end{proposition}

	\begin{proof}
		\emph{Step 1. Differentiating the Laplace functional.}
		In coordinates centered at $x$, write $\mu_x(g)=\int g(y-x)\,\mu(\dd y)$.
		For a bounded nonnegative continuous function $g$, put
		\[
			Y_s^g:=V_s(L\delta_0+g),\qquad B_s^g:=\partial_LY_s^g .
		\]
		Thus $Y_s^0=V_s^L$. The derivative starts from $\delta_0$ and satisfies
		\[
			\partial_s B^g=\tfrac12\Delta B^g-\alpha(Y_s^g)^{\alpha-1} B^g,
			\qquad 0\le B_s^g\le p_s.
		\]
		To justify differentiation with respect to $L$, note that for source strengths
		close to $L$ the killing rates in the equations for the difference quotients
		are bounded by $C(L^{\alpha-1} s^{(1-\alpha)/2}+\|g\|_\infty^{\alpha-1})$.
		This bound is integrable at zero. Iterating the mild equation for the difference quotient
		gives an absolutely convergent series. Indeed, by the heat semigroup property its $n$th
		term is bounded in absolute value by $p_s/n!$ times the $n$th power of the integral
		of the preceding bound over $(0,s)$. This justifies passage to the limit term by term.

		We apply \eqref{eq:conditional} with $s=0$, $t=T$ and test function
		$Lp_\eta(\cdot-x)+g(\cdot-x)$. Letting $\eta\downarrow0$ and using the approximation
		in Section~\ref{sec:point-source} with $\lambda=L$, we get
		\[
			\E\big[e^{-LU-X_T(g(\cdot-x))}\big]=e^{-\mu_x(Y_T^g)}.
		\]
		Differentiating with respect to $L$ with $g$ held fixed and multiplying by $-L$ introduces
		the factor $A$ on the left. This is justified by boundedness of $ve^{-v}$ for $v\ge0$
		and by $B_T^g\le p_T$. Taking first $g=0$ and then general $g$ gives
		\begin{equation}\label{eq:tiltformula}
			\begin{aligned}
				\E A&=e^{-\mu_x(Y_T^0)}L\mu_x(B_T^0),\\
				\E_*e^{-X_T(g(\cdot-x))}
				&=e^{-\mu_x(Y_T^g-Y_T^0)}
				\frac{\mu_x(B_T^g)}{\mu_x(B_T^0)} .
			\end{aligned}
		\end{equation}

		\emph{Step 2. Normalization and the endpoint bounds.}
		We normalize the linear evolution so that its principal mode remains of order one. Set
		\[
			w_s^g(z)=s^{1/(\alpha-1)} e^{z^2/2}L B_s^g(\sqrt s\,z),\qquad
			W_s^g(z)=\alpha s (Y_s^g(\sqrt s\,z))^{\alpha-1} .
		\]
		The generator in logarithmic time for $w^g$ is $\mathcal A+1/(\alpha-1)-1/2-W_s^g$.
		By \eqref{eq:deficit},
		\begin{equation}\label{eq:potbound}
			0\le W_\alpha-W_s^0\le C(\varepsilon/s)^{(\alpha-1)\rho},
			\qquad s\ge\varepsilon.
		\end{equation}
		For $v\ge u>0$ let $\mathcal U_g(v,u)f$ be the value at $\log v$ of the solution
		of $\partial_l w=(\mathcal A+\Lambda-W_{e^l}^g)w$ with initial value $f$ at $\log u$.
		Then $w_v^g=(u/v)^\rho\mathcal U_g(v,u)w_u^g$. The largest eigenvalue of $\Lambda-K_\alpha$
		is zero. For $v\ge u\ge\varepsilon$, integrating \eqref{eq:potbound} with respect
		to $\dd s/s$ and using $W_s^g\ge W_s^0$, we obtain
		\begin{equation}\label{eq:normprop}
			\|\mathcal U_g(v,u)\|_{2\to2}\le C,\qquad
			\|(u/\varepsilon)^\rho w_u^g\|_{L^2(m)}\le C .
		\end{equation}
		Here $\|\cdot\|_{2\to2}$ denotes the operator norm on $L^2(m)$.
		The bound at $u=\varepsilon$ follows from $B_\varepsilon^g\le p_\varepsilon$.
		For $g=0$, $\int_0^\varepsilon\|\alpha(V_s^L)^{\alpha-1}\|_\infty\,\dd s\le C$,
		whence $B_\varepsilon^0\ge e^{-C}p_\varepsilon$ and $w_\varepsilon^0\ge c$.
		Write $r=\log(T/\varepsilon)$. Since $W_s^0\le W_\alpha$, comparison gives
		$(T/\varepsilon)^\rho w_T^0\ge c e^{r(\Lambda-K_\alpha)}\1$. For bounded $r$
		the right-hand side is bounded away from zero since $W_\alpha$ is bounded. As $r\to\infty$,
		$e^{r(\Lambda-K_\alpha)}\1$ converges in $L^2(m)$ to $\langle\1,\varphi\rangle_m\varphi$.
		Applying the semigroup for one further unit of time gives uniform convergence on $[-1,1]$
		by the Mehler kernel estimate below. The limit is strictly positive there. In particular
		\begin{equation}\label{eq:endnorm}
			c\le(T/\varepsilon)^\rho w_T^0(z)\le C,\qquad |z|\le1.
		\end{equation}
		For $r<1$ the upper bound follows from $w_\varepsilon^0\le C$
		and $\mathcal U_0(T,\varepsilon)\1\le e^{\Lambda r}$. For $r\ge1$ use \eqref{eq:normprop}
		up to time $T/e$. On nonnegative functions $\mathcal U_0(T,T/e)$ is bounded above
		by $e^\Lambda e^{\mathcal A}$. Mehler's formula and Cauchy--Schwarz give, for all $z\in\R$,
		\[
			e^{-z^2/2}|(e^{\mathcal A}v)(z)|
			\le C e^{-z^2/[2(1+e^{-1})]}\|v\|_{L^2(m)} .
		\]
		Indeed the squared $L^2(m)$ norm of the time-one kernel at $z$ is the time-two kernel
		on the diagonal, $(1-e^{-2})^{-1/2}\exp(z^2/(1+e))$.

		For continuous $v$ with $e^{-z^2/2}v(z)$ bounded, define
		\[
			\ell_{T,x}(v)=\int e^{-z^2/2}v(z)\,\mu(\dd y),
			\qquad z=(y-x)/\sqrt T.
		\]
		Since $\mu$ may have atoms, an $L^2(m)$ bound on $v$ alone need not give a bound
		on $\ell_{T,x}(v)$. For $\varepsilon\le s\le T/e$, use \eqref{eq:normprop}
		on $[s,T/e]$ and the pointwise estimate just proved on $[T/e,T]$. As $\mu$ is finite,
		this gives $|\ell_{T,x}(\mathcal U_g(T,s)v)|\le C\|v\|_{L^2(m)}$. Next, define
		\[
			\mathcal N(g):=\ell_{T,x}\big((T/\varepsilon)^\rho w_T^g\big)
			=LT^{1/(\alpha-1)}(T/\varepsilon)^\rho\mu_x(B_T^g).
		\]
		The same estimates, including the short-interval bound, give $\mathcal N(0)\le C$.
		For the lower bound restrict the integral to $y\in[-1/4,1/4]$, where $|z|\le1$.
		By \eqref{eq:endnorm} and $\mu([-1/4,1/4])>0$, we obtain $\mathcal N(0)\ge c$.
		Since $Y_T^0\le(\alpha-1)^{-1/(\alpha-1)}$ for $T\ge1$, \eqref{eq:tiltformula}
		gives $\E A\asymp\varepsilon^\rho$. The derivative ratio in that formula
		is $\mathcal N(g)/\mathcal N(0)$.

		\emph{Step 3. Localization of a test.}
		We show that the change in the killing rate due to $f_h$ decays exponentially
		in $|\log(s/h)|$. For any bounded nonnegative continuous background $g$
		and $\varepsilon\le h\le1$, comparison of divided differences gives
		\begin{align}
			0\le Y_s^{g+f_h}-Y_s^g&\le Y_s^{f_h}-Y_s^0,\notag\\
			\|Y_s^{f_h}-Y_s^0\|_\infty
			&\le C h^{-1/(\alpha-1)}\min\{1,(s/h)^{-\Lambda-1/2}\},\label{eq:resp}\\
			0\le W_s^{g+f_h}-W_s^g
			&\le C b_*(s/h),\qquad b_*(v)=\min(v,v^{-(\alpha-1)\rho}).
			\label{eq:locpot}
		\end{align}
		To see the first inequality, note that the two differences have the same initial
		function $f_h$. The killing rate for each is the divided difference of the convex
		function $v\mapsto v^\alpha$ at the two corresponding values of $Y$. Both values increase
		when we add $g$, so the killing rate increases. Also $Y_s^{f_h}-Y_s^0\le P_s f_h$.
		At $s_0=C_bh$ with $C_b>\max(1,1/(2b))$ the Gaussian upper bound for $P_{s_0}f_h$
		has variance $s_0+h/(2b)<2s_0$. For $s\ge s_0$ the killing rate for $Y_s^{f_h}-Y_s^0$
		is at least $\alpha(V_s^L)^{\alpha-1}$. Since $Ls_0^{1/(\alpha-1)-1/2}\ge1$,
		we may apply \eqref{eq:linear} to obtain \eqref{eq:resp}. The $(\alpha-1)$-H\"older
		continuity of the power $x\mapsto x^{\alpha-1}$ on $[0,\infty)$ gives \eqref{eq:locpot}.
		Suppose that on a set of times $D$ we replace $W_s^{g+f_h}$ by $W_s^g$.
		By comparison, for nonnegative initial data this increases the solution
		of the linear equation by a factor of at most $\exp\{C\int_D b_*(s/h)\,\dd s/s\}$.
		For $B^{g+f_h}$ this comparison holds down to time zero, since both initial measures
		are $\delta_0$ and the integral is finite at zero.

		For $f\le\lambda e^{-by^2}$ the bound in \eqref{eq:resp} gains a factor $\lambda$ by linear
		comparison, and that in \eqref{eq:locpot} gains $\lambda^{\alpha-1}$. Consequently
		\[
			\mu_x(Y_T^{f_h}-Y_T^0)\le C\lambda(h/T)^\rho,\qquad
			\mu_x(B_T^{f_h})\ge e^{-C\lambda^{\alpha-1}}\mu_x(B_T^0).
		\]
		For the derivative bound, the integrated change in the killing rate is at most
		$C\lambda^{\alpha-1}\int_0^\infty b_*(v)\,\dd v/v$. The integral is finite
		at both endpoints. Substituting these bounds in \eqref{eq:tiltformula},
		we obtain \eqref{eq:entrance}.

		\emph{Step 4. Two tests at separated scales.}
		To estimate the effect of the two tests in \eqref{eq:tiltformula}, we first consider
		the middle third of $[\log h_1,\log h_2]$. By Step~3 the effect of either test on the
		killing rate is small there when $h_1/h_2$ is small. We shall see that on this interval
		the normalized evolution is close to the projection $\Pi=\varphi\otimes\varphi$ onto
		the ground state. Let $\mathcal U$ be the evolution on a logarithmic time interval
		of length $r$ with generator $\Lambda-K_\alpha-R_l$, where $R_l$ acts by multiplication.
		Put $I=\int\|R_l\|_\infty\,\dd l$ on this interval. Then
		\begin{equation}\label{eq:rankone}
			\|\mathcal U-\Pi\|_{2\to2}
			\le e^{-\Delta_*r}+I e^I .
		\end{equation}
		The spectral gap bounds $\|e^{r(\Lambda-K_\alpha)}-\Pi\|_{2\to2}$ by the first term.
		The unperturbed semigroup is contractive, so Gronwall's inequality bounds the evolution
		on any subinterval by $e^I$. Duhamel's formula gives the second term.

		By \eqref{eq:locpot}, adding a test function $f_h$ to $g$ increases the potential
		by at most $Ce^{-6\omega_*|\log(s/h)|}$. The integral of this bound against $\dd s/s$ over
		$|\log(s/h)|>r$ is $O(e^{-6\omega_*r})$. Since $0\le\mathcal N(g)\le\mathcal N(0)\le C$,
		the comparison in Step~3 shows that ignoring this increase for $s<he^{-r}$ or for $s>he^r$
		changes $\mathcal N(g+f_h)$ by $O(e^{-6\omega_*r})$.

		To apply \eqref{eq:rankone}, put $r=\tfrac13\log(h_2/h_1)$, $u=h_1e^r$,
		$v=h_2e^{-r}$ and $g_i=(f_i)_{h_i}$. For $r<1$ the covariance bound follows
		from $0\le Z_{h_i,f_i}\le1$. Hence we may assume $r\ge1$. For $i,j\in\{0,1\}$ write
		$\mathcal N_{ij}=\mathcal N(ig_1+jg_2)$. Since $u/h_2=h_1/v=e^{-2r}$, we may use
		$W_s^{ig_1}$ up to time $u$ and $W_s^{jg_2}$ after time $v$ in place of $W_s^{ig_1+jg_2}$,
		with the error just estimated. Composing the normalized evolutions gives
		\[
			\mathcal N_{ij}=\ell_{T,x}\!\left(
			\mathcal U_{jg_2}(T,v)\mathcal U_{ig_1+jg_2}(v,u)
			\big[(u/\varepsilon)^\rho w_u^{ig_1}\big]\right)
			+O(e^{-6\omega_* r}).
		\]
		The middle interval has logarithmic length $r$. By \eqref{eq:potbound}
		and \eqref{eq:locpot}, the integrated perturbation of $\Lambda-K_\alpha$ there satisfies
		\[
			I\le C\int_u^v\!\left[(\varepsilon/s)^{(\alpha-1)\rho}
			+(h_1/s)^{(\alpha-1)\rho}+s/h_2\right]\frac{\dd s}{s}
			\le C e^{-6\omega_* r}.
		\]
		Indeed $\varepsilon\le h_1$, $h_1/u=v/h_2=e^{-r}$
		and $6\omega_*\le\min\{1,(\alpha-1)\rho,\Delta_*\}$. Hence \eqref{eq:rankone}
		allows us to replace $\mathcal U_{ig_1+jg_2}(v,u)$ by $\Pi$ with an error
		of $O(e^{-6\omega_*r})$ in operator norm. By \eqref{eq:normprop},
		$(u/\varepsilon)^\rho w_u^{ig_1}$ has bounded $L^2(m)$ norm. Since $v\le T/e$,
		Step~2 bounds the norm of $\ell_{T,x}\mathcal U_{jg_2}(T,v)$ on $L^2(m)$. Hence
		\[
			\mathcal N_{ij}=
			\langle\varphi,(u/\varepsilon)^\rho w_u^{ig_1}\rangle_m
			\ell_{T,x}\big(\mathcal U_{jg_2}(T,v)\varphi\big)
			+O(e^{-6\omega_* r}).
		\]
		The two factors are bounded. The first depends only on $i$
		and the second only on $j$. On multiplying out, the two leading terms
		in $\mathcal N_{11}\mathcal N_{00}-\mathcal N_{10}\mathcal N_{01}$ therefore cancel,
		leaving an error of order $e^{-6\omega_* r}$. For the exponential factors
		$a_{ij}=\exp\{-\mu_x(Y_T^{ig_1+jg_2}-Y_T^0)\}$, \eqref{eq:resp} gives
		$|a_{1j}-a_{0j}|\le C\mu(1)(h_1/T)^\rho$. Since $a_{00}=1$ and $\mathcal N_{00}\ge c$,
		\eqref{eq:tiltformula} yields
		\[
			\begin{aligned}
				\big|\Cov_*(Z_{h_1,f_1},Z_{h_2,f_2})\big|
				&=\frac{|a_{11}\mathcal N_{11}\mathcal N_{00}-a_{10}a_{01}\mathcal N_{10}\mathcal
				N_{01}|}{\mathcal N_{00}^2}\\
				&\le C\big[(h_1/h_2)^{2\omega_*}+(h_1/T)^\rho\big].
			\end{aligned}
		\]
		This proves \eqref{eq:mixing} since $h_2\le T$ and $\rho\ge\omega_*$.
	\end{proof}

	We now use the estimate for $\E A$ in Step~2 to obtain a lower bound on $\Prob(0<u_T(x)\le b)$.
	For any compact rectangle $[t_0,t_1]\times I$ with $t_0>0$ and $\mu\ne0$, the proof of
	$\E A\asymp\varepsilon^\rho$ in Step~2 works for all sufficiently small $\varepsilon$. Indeed,
	one integrates over a fixed compact interval of positive $\mu$-mass, so $(y-x)/\sqrt T$ ranges
	over a compact interval on which the same ground state bound holds. Thus for $U=u_T(x)$ and
	large $L$ we have $\E[LU e^{-LU}]\asymp L^{-q}$ almost everywhere there, since $\gamma q=\rho$.
	Also $\E[e^{-LU/2}\1_{\{U>0\}}]\le C L^{-q}$ by \eqref{u:laplace} and \eqref{eq:deficit}.
	Choose $a>1$ large enough that $C\sup_{v>a}ve^{-v/2}$ is less than half the constant in the
	lower bound for $\E A$. Then $\E[A\1_{\{LU>a\}}]\le C L^{-q}\sup_{v>a}ve^{-v/2}\le\E A/2$.
	Since $A\le\1_{\{U>0\}}$, we obtain $\Prob(0<U\le a/L)\ge \E A/2\ge cL^{-q}$.
	Taking $L=a/b$ and applying \eqref{u:point} gives
	\[
		\Prob(0<U\le b)\asymp b^q
	\]
	for all sufficiently small $b$, uniformly off a null set. One may first use rational
	levels and then use monotonicity.

	We now use \eqref{eq:mixing} to obtain simultaneous bounds on the dyadic grid
	\[
		h_j=2^{-j}\quad(0\le j\le J),\qquad\varepsilon=h_J.
	\]
	The following bound on partial sums will be used here and again under a different probability
	measure in Section~\ref{v:multisec}.

	\begin{lemma}\label{lem:prefix}
		Let $S_n=\sum_{j=1}^n D_j$ and $S_0=0$. Suppose that $\|D_j\|_2\le C$
		and $\|S_j\|_2\le C\sqrt j$ for $1\le j\le J$. For each $\delta,\eta>0$ there is a finite
		$C_0$, depending only on $C,\delta,\eta$, such that with probability at least $1-\eta$,
		\[
			|S_l-S_i|\le\delta l+C_0
			\qquad\text{simultaneously for all }0\le i<l\le J.
		\]
	\end{lemma}
	\begin{proof}
		We estimate the partial sums at the squares and the fluctuations between consecutive
		squares. Set $D_j=0$ for $j>J$. For $k\ge1$ we have, by the triangle inequality in $L^2$,
		\[
			\left\|\max_{k^2\le n\le(k+1)^2}|S_n|\right\|_2
			\le\|S_{k^2}\|_2+\sum_{j=k^2+1}^{(k+1)^2}\|D_j\|_2
			\le C(3k+1).
		\]
		The probability that this maximum exceeds $\delta k^2/2$ is at most $C'/(\delta^2 k^2)$.
		Choose $K$ so that the sum of these bounds over $k\ge K$ is below $\eta/2$. For $n<K^2$,
		Chebyshev's inequality and a finite union bound give $\max_{n<K^2}|S_n|\le C_0/2$ except
		on a set of probability at most $\eta/2$, for $C_0$ large enough independently of $J$.
		Thus $|S_n|\le(\delta n+C_0)/2$ simultaneously for all $n$ with probability at least
		$1-\eta$. The assertion now follows from $|S_l-S_i|\le |S_l|+|S_i|$ and $i\le l$.
	\end{proof}

	\begin{proposition}\label{prop:screen}
		For every $\eta>0$ and all sufficiently small $\lambda>0$ there are positive
		constants $c,c_1,c_2,c_3,C_0$, independent of $J,T,x$, such that for almost every
		$(T,x)\in\mathcal B$ the following event has probability at least $c\varepsilon^\rho$.
		Write $I_j=h_j^{-p}X_T(e^{-(\cdot-x)^2/(64h_j)})$. The event is
		\begin{equation}\label{eq:screen}
			\begin{gathered}
				c_1\le LU\le c_2,\qquad X_T(1)\le c_3,\\
				\sum_{j=1}^k(1-e^{-\lambda I_j})\le\eta k+C_0
				\qquad (1\le k\le J).
			\end{gathered}
		\end{equation}
	\end{proposition}
	\begin{proof}
		Use $f(y)=\lambda e^{-y^2/64}$ in Proposition~\ref{prop:mix}. By \eqref{eq:entrance},
		$\E_*(1-e^{-\lambda I_j})\le\eta/2$ if $\lambda$ is sufficiently small.
		Summing the covariance bounds in \eqref{eq:mixing} over
		$1\le i,j\le k$ shows that, under the tilted law, the variance of the $k$th
		partial sum in \eqref{eq:screen} is at most $Ck$. Apply Lemma~\ref{lem:prefix}
		with $D_j=1-e^{-\lambda I_j}-\E_*(1-e^{-\lambda I_j})$ and $\delta=\eta/2$.
		Thus, for $C_0$ sufficiently large, all the sum bounds in \eqref{eq:screen} hold
		simultaneously with probability arbitrarily close to one under the tilted law.

		The Laplace formula \eqref{u:laplace} and the estimates \eqref{eq:scal}
		and \eqref{eq:deficit} give
		\[
			\E\big[e^{-LU/2}\1_{\{U>0\}}\big]
			\le \mu(1)\,\|V_T^\infty-V_T^{L/2}\|_\infty
			\le C L^{-q}=C\varepsilon^\rho .
		\]
		On $\{0<LU<c_1\}$ we have $A\le c_1e^{-LU}$, while on $\{LU>c_2\}$ we have
		$A\le e^{-LU/2}\sup_{z>c_2}ze^{-z/2}$. Since $\E A\ge c\varepsilon^\rho$,
		we can make both tail probabilities under the tilted law arbitrarily small
		by taking $c_1$ small and $c_2$ large. To bound the total mass we use
		\eqref{eq:tiltformula} with $g=1/c_3$. By comparison, $0\le Y_s^g-Y_s^0\le1/c_3$,
		so $\mu_x(Y_T^g-Y_T^0)\le\mu(1)/c_3$. The increase in the killing rate for $B^g$
		is $\alpha[(Y_s^g)^{\alpha-1}-(Y_s^0)^{\alpha-1}]\le\alpha c_3^{1-\alpha}$.
		As $T\le2$, we have $B_T^g\ge e^{-2\alpha c_3^{1-\alpha}}B_T^0$,
		giving $\E_*e^{-X_T(1)/c_3}\ge\exp(-\mu(1)/c_3-2\alpha c_3^{1-\alpha})$.
		Since $1-e^{-X_T(1)/c_3}\ge1-e^{-1}$ on $\{X_T(1)>c_3\}$, the tilted probability
		of this event tends to zero as $c_3\to\infty$. Choose the constants so that all
		the restrictions hold together with tilted probability at least $1/2$. Since $A\le1$,
		their original probability is at least $\E A/2$.
	\end{proof}

	\subsection{Selection and a change of one mark}\label{sec:marks}

	Suppose $\Lambda<1$ and $\mu\ne0$. We use the translation, the rectangle $\mathcal B$ and the
	times $h_j$ of Section~\ref{sec:mix}. For $0\le j\le J$, put $t_j:=h_j-\varepsilon$. Choose
	\begin{equation}\label{eq:packingparams}
		2p<B<3-2\rho,\qquad p<\beta<B/2 .
	\end{equation}
	This is possible since $3-2\rho-2p=2(1-\Lambda)>0$. We use $B<3-2\rho$ in Lemma~\ref{m:packing}
	to show that, for $K_0$ large enough, the expected number of rejected proposals is at most
	half the expected number of proposals. The inequality $2\beta<B$ will allow us to sum over
	pairs of nearby marks in Section~\ref{sec:separation}.

	We shall transfer the lower bound of Proposition~\ref{prop:screen} to the regularized process.
	Since the indicator of the event in \eqref{eq:screen} need not be continuous, fix $\eta,\lambda$
	as in that proposition and take a continuous function of the observations at $(s,x)$,
	with values in $[0,1]$, equal to one on the closed set in \eqref{eq:screen} and supported where
	\[
		c_1/2\le Lu_s(x)\le2c_2,\qquad X_{s-}(1)\le 2c_3,\qquad
		\sum_{j=1}^k(1-e^{-\lambda I_j})\le\eta k+C_0+1
		\quad(1\le k\le J).
	\]
	Here $I_j=h_j^{-p}X_{s-}(e^{-(\cdot-x)^2/(64h_j)})$ and $X_{s-}(\dd y)=X_s(\dd y)=u_s(y)\,\dd y$
	for a.e.\ $s$. For fixed $J$ the tests are bounded, so space--time $L^1$ convergence gives
	convergence in measure on $\mathcal B$ of $Lu_s(x)$, $X_{s-}(1)$ and each $I_j$. The integral
	of the function above over $\mathcal B$ is therefore bounded and continuous in the density.
	Its expectation is at least $c\varepsilon^\rho$ by Proposition~\ref{prop:screen}
	for the limiting process and, with a smaller $c$, by Proposition~\ref{prop:existence}
	for the regularized process if $d$ is sufficiently small depending on $J$.

	In proving Proposition~\ref{prop:growth} we shall need an estimate which
	holds uniformly over the possible states just before an accepted jump.
	We therefore restrict $X_{s-}$ to a deterministic weakly compact set $\mathcal K_J$.
	To construct the set, choose $R_n\uparrow\infty$ such that
	\[
		\int_{\mathcal B}(\mu P_s)([-R_n,R_n]^c)\,\dd s\,\dd x
		\le (c/2)\varepsilon^\rho 2^{-2n}\qquad(n\ge1).
	\]
	Let $\mathcal K_J$ consist of the measures of mass at most $2c_3$ which assign mass
	at most $2^{-n}$ to $[-R_n,R_n]^c$ for every $n$. Since each of these complements is open,
	$\mathcal K_J$ is weakly closed. The tail bounds give tightness, so the mass bound implies
	weak compactness. Write $S_\varepsilon(s,x)$ for the value of the preceding function multiplied
	by $\1_{\{X_{s-}\in\mathcal K_J\}}$. This is predictable and takes values in $[0,1]$.
	The bound $X_{s-}(1)\le2c_3$ already holds on the support of the function.
	Hence, by \eqref{m:heat} and Markov's inequality, the decrease in the expected integral
	is at most $\sum_{n\ge1}2^n(c/2)\varepsilon^\rho 2^{-2n}=(c/2)\varepsilon^\rho$.
	Thus, with a smaller constant,
	\begin{equation}\label{m:scoremean}
		\E\int_{\mathcal B}S_\varepsilon(s,x)\,\dd s\,\dd x
		\ge c\varepsilon^\rho .
	\end{equation}
	We used convergence in law before imposing the condition $X_{s-}\in\mathcal K_J$,
	since the indicator of this event need not be continuous.

	Let $z_\varepsilon=\varepsilon^{3/(2\alpha)}$ and list the points of $N$ in
	$\mathcal B\times[z_\varepsilon,2z_\varepsilon]$ as $(s_i,x_i,z_i)$ in increasing time order.
	These candidates have intensity $c'\varepsilon^{-3/2}$ per unit space and time. Let
	$(U_i)$ be a sequence of i.i.d.\ uniform random variables on $(0,1)$, independent of $N$.
	We propose candidate $i$ if $U_i<\varepsilon^{1-\Lambda}S_\varepsilon(s_i,x_i)$.
	Write $\dist(i,j)=|s_i-s_j|^{1/2}\vee|x_i-x_j|$ and accept a proposal if
	\[
		\sum_{j<i,\ j\ {\rm accepted}}\varepsilon^p\dist(i,j)^{-B}
		\le K_0 .
	\]
	Reveal $U_i$ at $s_i$. Given the past, $(s_i,x_i)$ and $U_i$, we know whether $i$ is proposed
	and whether it is accepted. Neither decision depends on the precise value of $z_i$
	in $[z_\varepsilon,2z_\varepsilon]$.

	Let $T_\varepsilon$ be the quantile function of $\nu$ restricted to this band and normalized
	to mass one. Write $z_i=T_\varepsilon(w_i)$. The transformation $T_i$ acts on the configuration
	$N$ by changing just $w_i$ to $(w_i+1/2)\bmod 1$, leaving all other points untouched.
	If there are fewer than $i$ candidates, we take $T_i$ to be the identity.
	Conditional on the candidate times and locations and the noise outside the band in the box,
	the quantiles are independent uniforms by the marking theorem \cite[Proposition~6.16]{LP}.
	Translation by $1/2$ modulo one preserves Lebesgue measure and is its own inverse.
	Hence $T_i$ is a measure-preserving involution up to null sets, with all $U_j$ fixed.
	It leaves the decision at $i$ unchanged since neither the past nor $(s_i,x_i,U_i)$ changes.
	Later decisions may change. We make all selections on the original configuration
	and apply the $T_i$ separately.

	On acceptance $u_{s_i}(x_i)\asymp\varepsilon^\gamma$,
	and $zu_{s_i}(x_i)^{1/\alpha}\asymp\varepsilon^p$ throughout the band because
	$(3/2+\gamma)/\alpha=p$. Take $0<d\le\varepsilon^p/J$, decreasing $d$ further whenever
	necessary. For all large $J$ both jumps are effective, so the two subtractions of $d$ cancel.
	The larger post-jump state exceeds the smaller by $m_i\delta_{x_i}$, where,
	writing $v_i=w_i\bmod(1/2)$,
	\begin{equation}\label{m:markmass}
		\begin{gathered}
			m_i=u_{s_i}(x_i)^{1/\alpha}
			[T_\varepsilon(v_i+1/2)-T_\varepsilon(v_i)],\\
			c_-\varepsilon^p\le m_i\le c_+\varepsilon^p .
		\end{gathered}
	\end{equation}
	Indeed, $T_\varepsilon/z_\varepsilon$ is a fixed continuous strictly increasing function
	on $[0,1]$, so its increments over intervals of length $1/2$ are bounded away from zero
	uniformly in $\varepsilon$. Set $m_i=0$ if $i$ is not accepted.

	\begin{lemma}\label{m:packing}
		There exists a finite $K_0$ such that the following bounds hold for every
		sufficiently large $J$ and all sufficiently small $d>0$, where the upper bound
		on $d$ may depend on $J$.
		\begin{equation}\label{eq:packing}
			\E\sum_{i\ {\rm accepted}}m_i\ge c>0,\qquad
			\sum_{\substack{j>i,\ j\ {\rm accepted}\\\dist(i,j)\le R}}
			\varepsilon^{1/(\alpha-1)}\le K_0(2R)^B
			\quad(i\ {\rm accepted},\ R>0).
		\end{equation}
		The second bound holds pathwise for every accepted center.
	\end{lemma}

	\begin{proof}
		We give each proposal weight $w:=\varepsilon^{1/(\alpha-1)}$. Applying the compensation
		formula and using \eqref{m:scoremean}, we obtain
		\[
			\E\sum_{i\ {\rm proposed}} w
			\ge c w\varepsilon^{-3/2}\varepsilon^{1-\Lambda}\varepsilon^\rho
			\ge c',
		\]
		since $1/(\alpha-1)-1/2-\Lambda+\rho=0$. We claim that on a proposal
		at $i$, uniformly in $K_0$,
		\[
			\E\left[\sum_{j>i,\ j\ {\rm proposed}}w\,\dist(i,j)^{-B}
			\,\middle|\,\mathcal F_{s_i}\right]\le C'.
		\]
		To see why this suffices, note that whenever a proposal is rejected,
		the sum over earlier accepted points exceeds $K_0$.
		We include all earlier proposals in this sum, multiply by $w$ and interchange the order
		of summation. Conditioning at the time of the earlier proposal, we obtain
		\[
			K_0\E\sum_{j\ {\rm rejected}} w
			\le \E\sum_{i\ {\rm proposed}}w
			\sum_{j>i,\ j\ {\rm proposed}}w\,\dist(i,j)^{-B}
			\le C'\E\sum_{i\ {\rm proposed}} w .
		\]
		Taking $K_0>2C'$ therefore leaves at least half the expected proposed weight. By
		\eqref{m:markmass} this proves the first bound in \eqref{eq:packing}, subject to the claim.

		To prove the claim, choose $\eta_0>0$ so that $B+2\rho+2\eta_0<3$. Fix $t\in[1,2)$
		and let $\E_{\lambda_0}$ denote expectation under the law of the regularized process
		started from $\lambda_0$ at time $t$. Set $S_\varepsilon=0$ off $\mathcal B$.
		For any finite initial state $\lambda_0$ of uniformly bounded mass and almost every
		$(u,y)\in(0,1]\times[-1/4,1/4]$, we will show that
		\begin{equation}\label{m:twopoints}
			\varepsilon^{-\rho}\E_{\lambda_0} S_\varepsilon(t+u,y)
			\le C u^{-\rho-\eta_0}+o_d(1).
		\end{equation}
		For fixed $\varepsilon$ the error tends to zero as $d\downarrow0$, uniformly
		in $t,\lambda_0,u,y$ as above. For $0<u<\varepsilon$, \eqref{m:twopoints} follows
		from $S_\varepsilon\le1$ and $\varepsilon^{-\rho}\le u^{-\rho}$. If $v$ denotes the density
		at $(t+u,y)$, the support restriction in the definition of $S_\varepsilon$ gives
		\[
			S_\varepsilon(t+u,y)\le\1_{\{c_1/2\le Lv\le2c_2\}}
			\le C(e^{-Lv}-e^{-2Lv}).
		\]

		For $u\ge\varepsilon$, put
		\[
			A=u^{-1/(\alpha-1)}\int e^{-|y-w|^2/(2u)}\,\lambda_0(\dd w).
		\]
		Since $Lu^{1/(\alpha-1)-1/2}\ge1$, we have $\lambda_0(V_u^L(y-\cdot))\ge c A$. Indeed,
		by \eqref{eq:scal} it suffices to check that $V_1^D\ge V_1^1\ge c e^{-|\cdot|^2/2}$
		for $D\ge1$. The first inequality follows by comparison.
		For the second, $(V_s^1)^{\alpha-1}\le\|p_s\|_\infty^{\alpha-1}$, so
		$V_1^1\ge p_1\exp\{-\int_0^1\|p_s\|_\infty^{\alpha-1}\,\dd s\}$. The integral is finite.
		Choose $d_1<1/2$ in \eqref{eq:deficit} so close to $1/2$ that $(1-2d_1)/(\alpha-1)<\eta_0$.
		Scaling, $q(1/(\alpha-1)-1/2)=\rho$ and H\"older's inequality give
		\begin{align*}
			\lambda_0\big((V_u^{2L}-V_u^L)(y-\cdot)\big)
			&\le C(\varepsilon/u)^\rho u^{-1/(\alpha-1)}
			\int e^{-d_1|y-w|^2/u}\,\lambda_0(\dd w)\\
			&\le C(\varepsilon/u)^\rho A^{2d_1}
			(u^{-1/(\alpha-1)}\lambda_0(1))^{1-2d_1}.
		\end{align*}
		Multiplying the last bound by $e^{-cA}$ gives an upper bound on the difference
		of the two Laplace functionals. Since $A^{2d_1}e^{-cA}$ and $\lambda_0(1)$ are bounded,
		this difference is at most $C\varepsilon^\rho u^{-\rho-\eta_0}$.

		For the regularized process we first replace $\delta_y$ by $p_b(y-\cdot)$, $0<b\le1$.
		For $D=L$ or $2L$, we put $W_v:=V_v(Dp_b(y-\cdot))$ and apply It\^o's formula
		to $e^{-X_{t+r}(W_{u-r})}$ for $0\le r\le u$. Write $v=u-r$. By \eqref{eq:branch-cutoff},
		the absolute drift of the backward exponential test at state $X$ is
		\[
			e^{-X(W_v)}X\big(W_v^\alpha-\psi_d(W_v)\big)
			\le C d^{2-\alpha}\|W_v\|_\infty
			\le C_D d^{2-\alpha}v^{-1/2}.
		\]
		Indeed, $X(W_v^2)\le\|W_v\|_\infty X(W_v)$, $re^{-r}\le1$ for $r\ge0$,
		and $W_v\le Dp_{v+b}(y-\cdot)$. The bounded exponential and this integrable drift bound
		justify removing the localization in It\^o's formula. Integrating up to time $t+u$ gives
		$|\E_{\lambda_0}e^{-D P_bX_{t+u}(y)}-e^{-\lambda_0(W_u)}|\le C_D d^{2-\alpha}$ uniformly
		in $b$ and $\lambda_0$, since $u\le1$. By Lebesgue differentiation and Fubini's theorem,
		for almost every $(u,y)$, $P_bX_{t+u}(y)$ converges a.s.\ to the density at $(t+u,y)$ as
		$b\downarrow0$. We may thus pass to the limit in the expectation by bounded convergence.
		The approximation of the point source at positive times gives
		$\lambda_0(W_u)\to\lambda_0(V_u^D(y-\cdot))$. With $J$ fixed the error for $D=L,2L$ divided
		by $\varepsilon^\rho$ tends to zero as $d\downarrow0$. This proves \eqref{m:twopoints}.

		On a proposal at $i$, $S_\varepsilon(s_i,x_i)>0$ gives $X_{s_i-}(1)\le2c_3$
		and $Lu_{s_i}(x_i)\le2c_2$. As $z_i\le2z_\varepsilon$, we have
		$X_{s_i}(1)\le2c_3+C\varepsilon^p$, so \eqref{m:twopoints} applies from $X_{s_i}$. Reveal
		the uniforms as the candidates arrive. Conditional on $\mathcal F_{s_i}$,
		the future noise has independent Poisson increments, and the remaining $U_j$,
		$j>i$, are independent uniform random variables, independent of the future noise.
		Applying the compensation formula to the proposals after $s_i$ and using
		\eqref{m:twopoints} with $t=s_i$ and $\lambda_0=X_{s_i}$, we obtain
		\[
			\E\left[\sum_{j>i,\ j\ {\rm proposed}}w\,\dist(i,j)^{-B}
			\,\middle|\,\mathcal F_{s_i}\right]
			\le C\int_0^1\!\int_{-1}^1
			(\sqrt u\vee|y|)^{-B}u^{-\rho-\eta_0}\,\dd y\,\dd u
			\le C'
		\]
		on the event of a proposal at $i$. Here $y$ now denotes spatial displacement.
		The powers of $\varepsilon$ cancel as in the first moment estimate,
		and for fixed $\varepsilon$ we have made the remainder in \eqref{m:twopoints} at most one.
		The inner integral without the time weight is bounded by $C u^{(1-B)/2}$, by splitting
		at $|y|=\sqrt u$ and using $B>1$. The resulting exponent $(1-B)/2-\rho-\eta_0$ is greater
		than $-1$ by our choice of $\eta_0$. The almost everywhere bound suffices because
		the conditional expectation is integrated over future time and space.

		Suppose the sum in the second bound of \eqref{eq:packing} contains $k>0$ points.
		When the last of these was accepted, the sum in the acceptance rule included $i$
		and the other $k-1$ points. Each was at distance at most $2R$ from that last point
		by the triangle inequality, so $kw(2R)^{-B}\le K_0$.
	\end{proof}

	\subsection{The ordered pair after one accepted mark}\label{sec:ordered}

	Fix $i$. On the event that $i$ is accepted, we condition on the history through $s_i$,
	including $w_i$, and translate $(s_i,x_i)$ to $(0,0)$. By \eqref{m:markmass} the larger
	of the two post-jump states for $N$ and $T_iN$ exceeds the smaller by $m_i\delta_0$.
	By the construction in Section~\ref{sec:regularization},
	we can start the regularized processes $X$ and $Y$ from the larger and smaller states,
	respectively, and drive them with the same future noise without any further changes.
	The ordering $X\ge Y$ is preserved. Write $u^X$ and $u^Y$ for the predictable
	space--time densities of this pair. Under the original law $P$ of the future noise, set
	\[
		Z_s=X_s-Y_s,\qquad M_s=Z_s(1),\qquad Z_0=M_0\delta_0,
	\]
	and put
	\[
		\begin{aligned}
			g_s(y)&=u_s^X(y)^{1/\alpha}-u_s^Y(y)^{1/\alpha},\\
			\Delta J_s(y,z)&=J_d(u_s^X(y),z)-J_d(u_s^Y(y),z).
		\end{aligned}
	\]
	At a noise atom $(s,y,z)$ the jump of $M$ is $\Delta J_s(y,z)$,
	with $0\le \Delta J_s(y,z)\le zg_s(y)$. The initial mass difference $M_0=m_i$ satisfies
	\eqref{m:markmass}. Both initial masses are bounded, and $Y_0$ differs from the pre-jump state
	by an atom of mass at most $C\varepsilon^{1/(\alpha-1)}$ at zero. Both $P$ and the size-biased
	law $Q$ defined below are conditional on the fixed initial information.

	By \eqref{m:heat}, $M$ is a nonnegative true martingale with no negative jumps. We define
	$Q$ on the history up to time one in the shifted coordinates by $\dd Q/\dd P:=M_1/M_0$.
	In the Gaussian case, Li and Sun \cite[p.~25, just before Proposition~4.3]{LS} likewise
	use the mass difference of an ordered pair to change measure. For the relation between size
	biasing by the total mass and spine decompositions of superprocesses, see Ren, Song and Yang
	\cite{RSY}. Between successive jumps of the pair both masses decay exponentially at rate $b_d$.
	As every jump of $M$ is nonnegative, $M_s\ge e^{-b_d s}M_0>0$ on $[0,1]$. Thus $P$ and $Q$
	are equivalent on this interval, and $M_0/M_s$ is the density martingale of $P$ under $Q$.
	For the unregularized pair in Section~\ref{v:gsingle}, only the corresponding supermartingale
	property under $Q$ will be needed.

	Under $Q$, put $\pi_s:=Z_s/M_s$. For any bounded Borel function $f$, applying Bayes' formula
	with density $M_t/M_0$ at time $t$ and using \eqref{m:heat}, we obtain
	\begin{equation}\label{m:piheat}
		\E_Q[\pi_t(f)\mid\mathcal F_s]
		=\pi_s(P_{t-s}f),\qquad 0\le s\le t\le1.
	\end{equation}
	By monotone convergence the identity holds for all nonnegative Borel $f$.
	Since $\pi_0=\delta_0$, we have $\E_Q\pi_t(f)=P_t f(0)$ regardless of the measure present
	just before the accepted jump.

	\section{Growth of the mass difference and pathwise nonuniqueness}\label{sec:growth}

	We assume $\Lambda<1$ and $\mu\ne0$. Propositions~\ref{prop:spectral} and~\ref{prop:certificate}
	imply $\alpha>\alpha_->1.9$, so $1<p<10/9$. In this section we write $c_0:=1/\alpha$. For the
	pair in Section~\ref{sec:ordered} the initial mass difference is of order $\varepsilon^p$.
	We need a lower bound on the probability that it reaches a fixed positive level.
	We start with the equation without a cutoff. Under the law biased by the final mass difference,
	Lemma~\ref{v:gain} bounds from below the expected logarithmic increase in the mass difference,
	truncated from above. We iterate this estimate in Section~\ref{v:multisec} and transfer
	the resulting probability bound to the regularized process. Finally we estimate the second
	moment of the number of accepted marks satisfying \eqref{v:success}.

	\subsection{Growth of the mass difference on one time interval}\label{v:gsingle}

	Let $X,Y$ be solutions of \eqref{eq:spde} with deterministic initial measures,
	driven by the same Poisson random measure. Suppose $X_s\ge Y_s$ for all $0\le s\le1$
	a.s.\ Let $P$ denote their joint law and define
	\[
		Z_s:=X_s-Y_s,\qquad M_s:=Z_s(1),\qquad z:=M_0>0,\qquad \pi_s:=Z_s/M_s .
	\]
	Set $\pi_s=0$ when $M_s=0$. In integrals against space and time we write $X_s(y),Y_s(y),Z_s(y)$
	for the predictable densities. The coefficient of the noise in the equation for $Z$
	is $g_s(y)=X_s(y)^{c_0}-Y_s(y)^{c_0}$. Suppressing $s,y$ for simplicity, we have
	\begin{equation}\label{v:bounds}
		c_0^\alpha Z^\alpha X^{-1/p}\le g^\alpha\le Z,\qquad
		\alpha Y^{1-c_0}g\le Z\le\alpha X^{1-c_0}g ,
	\end{equation}
	with the first term set to zero at $X=0$. The upper bound on $g^\alpha$ follows
	from subadditivity of $x^{c_0}$. Applying the mean value theorem to $Z=(Y^{c_0}+g)^\alpha-Y$
	gives the remaining inequalities.

	By \eqref{eq:conditional}, $M$ is a nonnegative martingale. Define $Q$ by $\dd Q/\dd P=M_1/z$.
	Then the density of $Q$ relative to $P$ on $\mathcal F_t$ is $M_t/z$,
	and $M_t\pi_t(f)=Z_t(f)$ even when $M_t=0$. Hence
	\begin{equation}\label{v:heat}
		\E_Q[\pi_t(f)\mid\mathcal F_s]=\pi_s(P_{t-s}f),
		\qquad 0\le s\le t\le1,
	\end{equation}
	first for bounded nonnegative $f$ by Bayes' formula and then for all nonnegative Borel $f$
	by monotone convergence. Under $Q$ the reciprocal of $M$ is a nonnegative supermartingale
	at deterministic times, since $\E_Q[1/M_t\mid\mathcal F_s]=P(M_t>0\mid\mathcal F_s)/M_s$.
	Applying the maximal inequality on finite grids and using right continuity,
	we obtain $\inf_{s\le1}M_s>0$ $Q$-almost surely and
	\begin{equation}\label{v:down}
		Q\left(\sup_{s\le v\le t}\log\frac{M_s}{M_v}>b
		\,\middle|\,\mathcal F_s\right)\le e^{-b},\qquad b>0 .
	\end{equation}
	The same assertions hold with any fixed terminal time in place of $1$.

	\begin{lemma}[Growth on one time interval]\label{v:gain}
		Let $1<p<10/9$. For every $R,L>0$ there exist $K<\infty$ and $z_*>0$ such that every
		ordered pair as above with $0<z\le z_*$ and
		\[
			Y_0(e^{-y^2/32})\le R,\qquad \pi_0(y^2)\le R
		\]
		satisfies
		\[
			\E_Q\left[\min\left\{K+1,\log\frac{M_1}{z}\right\}\right]\ge L .
		\]
	\end{lemma}

	\begin{proof}
		Suppose the assertion is false for some $R,L$. For each $n\ge1$ we can then choose a pair
		satisfying the two initial bounds with $0<z\le e^{-n}$ for which the asserted inequality
		fails with $K=n$. To bound the maximum of $M$ under $Q$, extend $f_n(u)=u\log u$,
		$0<u\le e^n$, by $f_n(0)=0$ and by its tangent line at $e^n$ for $u>e^n$.
		Then $f_n$ is convex and $-1/e\le f_n(u)\le u\min\{n+1,\log u\}$ for $u>0$. In particular,
		\[
			\E_P f_n(M_1/z)\le \E_Q\min\{n+1,\log(M_1/z)\}<L .
		\]
		For $0<k\le n$ let $\sigma=\inf\{s\in[0,1]:M_s>ze^k\}$, taking $\inf\varnothing=\infty$.
		On $\{\sigma\le1\}$ we have $f_n(M_\sigma/z)\ge kM_\sigma/z$.
		Applying conditional Jensen's inequality at $\sigma\wedge1$ and using
		the density of $Q$ with respect to $P$ at that stopping time, we obtain
		\begin{equation}\label{v:gexit}
			Q(\sigma\le1)\le (L+1/e)/k .
		\end{equation}

		We shall use \eqref{v:gexit} to control the probability of stopping early
		under the changes of measure in Steps~1 and~2. Under the second law,
		Step~3 gives the upper bound \eqref{v:gaverage} on an expected time integral.
		To obtain a contradiction, we consider the times at which $Y$ has little mass
		near the spatial point $x$ chosen in Step~1.
		A small difference in mass can then give rise to large relative jumps.
		In Step~4 we estimate a Laplace transform of the mass of $Y$ near $x$ from below.
		In Step~5 we combine this estimate with a bound on a spatial moment of the normalized
		difference to show that the contribution of these times alone violates \eqref{v:gaverage}.

		\emph{Step 1. A change of measure using the two Laplace martingales.}
		Choose $(t,x)$ in $\mathcal D=[1/2,1]\times[-1,1]$ and $0<h<1/4$. Throughout the proof put
		\[
			\ell=\log(1/h),\qquad n=\lceil\ell^2\rceil,\qquad k=\sqrt\ell,\qquad
			a=8/9 .
		\]
		We shall use $a<1/p$ in Step~4 and $\gamma+1/4<1$ in Step~2 when estimating
		the probability that $\sigma\le t$. For $0\le s\le t$ set
		\[
			r=t+h-s,\qquad \tau=\log((t+h)/r),\qquad
			\xi=(y-x)/\sqrt r,\qquad \ell_t=\log((t+h)/h).
		\]
		Then $\dd s=r\,\dd\tau$ and $\ell_t=\ell+O(1)$. For a test function $f$, define
		$\bar Y_\tau(f):=r^{-p}Y_s(f((\cdot-x)/\sqrt r))$ and similarly for $X$ and $Z$. Define
		\[
			V(s,y)=r^{-p}F(\xi),\quad D=\bar Z_\tau(F),\quad
			\Pi(f)=\bar Z_\tau(Ff)/D,\quad U=\bar Y_\tau(F^\alpha).
		\]
		We use $\Pi$ only when $D>0$ and write $\Pi_\tau$ when we wish to indicate the time.
		By \eqref{eq:profile} the test $V$ solves the backward absorption equation. Thus
		\[
			G_s=z^{-1}\big(e^{-Y_s(V)}-e^{-X_s(V)}\big)
			=z^{-1}e^{-Y_s(V)}(1-e^{-D})
		\]
		is a nonnegative $P$-martingale by \eqref{eq:conditional}. Uniformly in $h,t,x$ we have
		$c\le G_0\le C$. Indeed, $V(0,y)\le Ce^{-y^2/32}$ and $V(0,\cdot)$ has a uniform positive
		lower bound on the fixed compact interval $[-\sqrt{2R},\sqrt{2R}]$, which carries at least
		half of $\pi_0$. Hence $Y_0(V)$ is bounded and $D$ at time zero is comparable to $z$.

		On the product of $\mathcal D$ and the original probability space, we take $(t,x)$ to be
		known at time zero and define
		\begin{equation}\label{v:ggap}
			\dd\mathsf G=C_h^{-1}G_t\,\dd t\,\dd x\,\dd P,\qquad
			C_h=\int_{\mathcal D}G_0\,\dd t\,\dd x\asymp1 .
		\end{equation}
		Conditionally on $(t,x)$ the density of $\mathsf G$ relative to $P$ on $\mathcal F_s$
		is $G_s/G_0$ for $s\le t$. Applying the argument for \eqref{v:down} to the reciprocal
		of this density gives $\inf_{s\le t}G_s>0$ a.s.\ under $\mathsf G$. Since $D\ge zG_s$,
		we may stop when $1/D$ exceeds $m$ and then let $m\uparrow\infty$.

		At an atom $(s,y,\zeta)$ of $N$ put
		\[
			v=Y_s(y)^{c_0}\zeta V(s,y),\quad
			\lambda=g_s(y)\zeta V(s,y)/D,\quad
			w=\frac{1-e^{-D\lambda}}{e^D-1},\qquad
			\dd I=r\,\dd y\,\nu(\dd\zeta).
		\]
		All integrands are evaluated just before the jump. Since the increments of $Y(V)$ and $D$
		are $v$ and $D\lambda$, respectively,
		\[
			\frac{G_s}{G_{s-}}
			=e^{-v}\frac{1-e^{-D(1+\lambda)}}{1-e^{-D}}
			=e^{-v}(1+w),\qquad 0\le w\le\lambda.
		\]
		To find the compensator under $\mathsf G$, we first restrict attention to $|y|\le m$
		and $1/m\le\zeta\le m$. At each of the finitely many jump times $s\le t$,
		conditioning $G_t/G_0$ on $\mathcal F_s$ gives $G_s/G_0$. The factor $G_{s-}/G_0$
		is predictable, so the compensator under $\mathsf G$ is $e^{-v}(1+w)\,\dd I\,\dd\tau$.
		Now let $m\uparrow\infty$ and use monotone convergence. Introduce
		\[
			\mathcal J=\int e^{-v}\frac{w^2}{1+w}\,\dd I,\qquad
			I_* =r\int_{\R}(g_s(y)V(s,y)/D)^\alpha\,\dd y .
		\]
		We will use
		\begin{equation}\label{v:gcost}
			\mathcal J\le CI_*,\qquad I_*\le C\big(\mathcal J+\Pi(F^{1/p})\big)\quad(D\le1).
		\end{equation}
		For the first inequality we use $0\le w\le\lambda$ and
		$\int\lambda^2/(1+\lambda)\,\dd I=CI_*$ by scaling. For the second we restrict attention
		to $g/D\ge 2Y^{c_0}$, $g>0$ and $1\le\lambda\le2$. Then $v\le1$ and $w\ge(1-e^{-1})/(e-1)$
		if $D\le1$, so this part of $\mathcal J$ controls the corresponding spatial integral
		in $I_*$. On the complementary spatial set, $(g/D)^\alpha\le 2^{1/p}Y^{1-c_0}g/D\le C Z/D$.
		Now $r\int V^\alpha Z\,\dd y/D=\Pi(F^{1/p})\le p$, where the last bound follows
		by evaluating \eqref{eq:profile} at the maximum of $F$.

		\emph{Step 2. Reducing the extra jump intensity.}
		For all sufficiently large $\ell$ and all $0\le s\le t$ with $s<\sigma$, we have
		\begin{equation}\label{v:gsmall}
			D+\bar Z_\tau(1)\le (1+\|F\|_\infty)h^{-p}e^{k-n}\le h .
		\end{equation}
		Starting at $\tau_0=\ell/2$, multiply the $\mathsf G$-compensator
		by $B_a(w)=(1+aw)/(1+w)\in[a,1]$. More precisely, let $\mathcal R$ be the stochastic
		exponential, initially one, of the integral of $B_a(w)-1$ against the point
		measure compensated under $\mathsf G$ in this clock, starting at $\tau_0$.
		Stop it at the earliest of $\ell_t$, the time corresponding to $\sigma$ if $\sigma\le t$,
		and the first $\tau\ge\tau_0$ such that
		\begin{equation}\label{v:gstops}
			\int_{\tau_0}^{\tau}(\mathcal J+U)\,\dd u\ge9\tau
			\qquad\text{or}\qquad
			\log\mathcal R_\tau\ge\tau/4 .
		\end{equation}
		Write $\omega$ for this stopping time. If $\omega\le\tau_0$, $\mathcal R$ is identically
		one and integrals from $\tau_0$ to $\omega$ are zero.

		On $(\tau_0,\omega]$ the predictable quadratic variation of the martingale defining
		$\mathcal R$ has derivative $\int(B_a(w)-1)^2e^{-v}(1+w)\,\dd I=(1-a)^2\mathcal J$.
		For fixed $h$, we first localize by stopping when either mass or $1/D$ exceeds a
		constant. Before this time $I_*$ and $U$ are bounded by \eqref{v:bounds}.
		We may therefore take the $L^2$ limit of the integrals over $|y|\le m$,
		$1/m\le\zeta\le m$. Letting the stopping levels increase gives a jointly
		measurable version up to $\omega$.
		The logarithm of $\mathcal R$ has no positive jumps. Thus $\mathcal R_\tau\le e^{\tau/4}$
		and for fixed $h$ the stopped exponential is a bounded positive martingale.
		Define $\dd\mathsf H=\mathcal R_{\ell_t}\dd\mathsf G$.
		Conditioning at the jump times as before, we find that the compensator up
		to $\omega$ is $e^{-v}(1+a_\tau w)\dd I\,\dd\tau$, where $a_\tau=1$ for $\tau\le\tau_0$
		and $a_\tau=a$ thereafter.

		We claim that as $h\downarrow0$,
		\begin{equation}\label{v:gstopprob}
			\mathsf H(\omega<\ell_t)=o(1),\qquad
			\int_{\tau_0}^{\omega}(\mathcal J+U)\,\dd\tau\le9\ell_t .
		\end{equation}
		The second assertion follows from \eqref{v:gstops}. To prove the first, we begin
		by estimating $\mathsf H(\sigma\le t)$. For this we apply optional sampling to the two
		density processes at $\sigma\wedge t$. Since $\mathcal R_\tau\le e^{\tau/4}$, we get
		\[
			\begin{aligned}
				\mathsf H(\sigma\le t)
				&\le C\int_{\mathcal D}
				\E_P[\1_{\{\sigma\le t\}}(t+h-\sigma)^{-1/4}G_\sigma]\,\dd t\,\dd x\\
				&\le C\E_Q\left[\1_{\{\sigma\le1\}}
				\int_\sigma^1(t+h-\sigma)^{-\gamma-1/4}\,\dd t\right]
				=o(1).
			\end{aligned}
		\]
		For the second inequality note that $G_\sigma\le(M_\sigma/z)\pi_\sigma(V)$ and that
		$\sigma$ depends only on the original paths. Integrating first in $x$ and extending
		the integral to $\R$ gives $\int_\R r^{-p}F((y-x)/\sqrt r)\,\dd x=r^{-\gamma}\int F$.
		The time integral is bounded uniformly in $h$ since $\gamma+1/4<1$,
		while $Q(\sigma\le1)\le C/\sqrt\ell$ by \eqref{v:gexit}.

		After $\tau_0$ and up to $\omega$ the $\mathsf H$-drift rate of $\log\mathcal R$ is
		\[
			\int e^{-v}(1+w)\big[B_a(w)\log B_a(w)-B_a(w)+1\big]\,\dd I
			\le \frac{(1-a)^2}{2a}\mathcal J=\mathcal J/144 .
		\]
		By \eqref{v:gstops} the drift accumulated by time $\tau\in[\tau_0,\omega]$ is at most
		$9\tau/144=\tau/16$. Also $|\log B_a(w)|\le(1-B_a(w))/a$, so the expected quadratic
		variation of the martingale part of $\log\mathcal R$ up to $\omega$ is at most
		$C\E_{\mathsf H}\int_{\tau_0}^\omega\mathcal J\,\dd u=O(\ell)$. For $\log\mathcal R_\tau$
		to reach $\tau/4$ the martingale part must therefore reach $3\tau/16\ge3\ell/32$.
		Doob's inequality bounds this probability by $C/\ell$.

		It remains to bound the probability that the integral in \eqref{v:gstops} reaches $9\tau$
		at $\tau=\omega$ with $s(\omega)<\sigma$. To this end we first bound from below the drift
		of $\log G_{s(\tau)}$, where $s(\tau)=(t+h)(1-e^{-\tau})$. Write $\dd N^\tau$ for the point
		measure after this change of time and $\dd I_{\mathsf H}=e^{-v}(1+a_\tau w)\,\dd I$
		for its compensator per unit of $\tau$ under $\mathsf H$ up to $\omega$.
		At a jump, $\Delta\log G=j=\log(1+w)-v$ and $\Delta G/G_-=e^j-1$.
		As $G$ is a purely discontinuous $P$-martingale, the terms in It\^o's formula for $\log G$
		corresponding to $|y|\le m$, $1/m\le\zeta\le m$ are
		\[
			\begin{aligned}
				& (e^j-1)(\dd N^\tau-\dd I\,\dd\tau)
				+(j-e^j+1)\,\dd N^\tau\\
				&\quad=j(\dd N^\tau-\dd I_{\mathsf H}\,\dd\tau)
				+\big\{e^{-v}(1+a_\tau w)j-(e^j-1)\big\}\,\dd I\,\dd\tau .
			\end{aligned}
		\]
		The two drift terms in braces must be combined before integration. At fixed state
		and location, $j$ and $e^{-v}(1+a_\tau w)-1$ are both $O(\zeta)$ near zero, so their
		product and $e^j-1-j$ are $O(\zeta^2)$. We justify passage to the full mark space below.
		The resulting drift rate under $\mathsf H$ is
		\begin{equation}\label{v:glog}
			\begin{aligned}
				&\int\big\{e^{-v}(1+a_\tau w)j-e^{-v}(1+w)+1\big\}\,\dd I\\
				&\quad= U/p-a_\tau\int e^{-v}wv\,\dd I
				+\int e^{-v}\big\{(1+a_\tau w)\log(1+w)-w\big\}\,\dd I\\
				&\quad\ge U/p-1+(a-1/2)\mathcal J
				\ge -1+\tfrac7{18}(U+\mathcal J).
			\end{aligned}
		\end{equation}
		In the equality we used $\int[1-e^{-v}(1+v)]\,\dd I=U/p$ from \eqref{eq:levy}. Also
		\[
			\int e^{-v}wv\,\dd I\le\int e^{-v}\lambda v\,\dd I
			=\frac{\alpha r}{pD}\int_{\R} V^\alpha Y^{1-c_0}g\,\dd y
			\le p^{-1}\Pi(F^{1/p})\le1 .
		\]
		Here $\int_0^\infty e^{-v}v^2\nu(\dd v)=\alpha/p$ and the equality also holds where $Y=0$.
		The lower bound follows from $(1+w/2)\log(1+w)\ge w$ and $w\log(1+w)\ge w^2/(1+w)$.
		The bracket rate of the martingale part is at most $C(U+\mathcal J+1)$.
		Indeed, integrating in $\zeta$ as above gives
		\[
			\begin{aligned}
				\int e^{-v}(1+\lambda)v^2\,\dd I
				&\le C\{U+\Pi(F^{1/p})\},\\
				\int e^{-v}(1+w)\log^2(1+w)\,\dd I
				&\le I_*\int_0^\infty (1+\lambda)\log^2(1+\lambda)\,\nu(\dd\lambda).
			\end{aligned}
		\]
		The last integral is finite since the integrand with respect to $\dd\lambda$
		is $O(\lambda^{1-\alpha})$ at zero and $O(\lambda^{-\alpha}\log^2\lambda)$ at infinity.
		Since $j^2\le2v^2+2\log^2(1+w)$, \eqref{v:gcost} and \eqref{v:gsmall} give
		$\int j^2\,\dd I_{\mathsf H}\le C(U+\mathcal J+1)$. The same bound holds for the last
		integral in the second line of \eqref{v:glog}, since
		\[
			0\le (1+a_\tau w)\log(1+w)-w
			\le w\log(1+w)\le(1+w)\log^2(1+w).
		\]
		The preceding calculations bound the first two terms as well. For fixed $h$,
		after stopping the masses and $1/D$ as above, we can therefore let $m\uparrow\infty$.
		The compensated integrals converge in $L^2$ and the combined drifts in $L^1$.

		It follows from Doob's inequality and the integral bound in \eqref{v:gstopprob} that between
		$\tau_0$ and $\omega$ the martingale part of $\log G$ stays within $\ell/10$ of its value
		at $\tau_0$ except on a set of probability $o(1)$. Also, since $\mathcal R_{\tau_0}=1$,
		\eqref{v:ggap} gives $\mathsf H\{\log G_{s(\tau_0)}<-\ell/10\}\le Ce^{-\ell/10}$.
		Suppose now that the integral in \eqref{v:gstops} reaches $9\tau$ at $\tau=\omega$
		with $s(\tau)<\sigma$. Off these two exceptional sets, integration of \eqref{v:glog} gives
		\[
			\log G_{s(\tau)}\ge -\ell/5-\tau+\tfrac7{18}\,9\tau
			\ge \tfrac{21}{10}\tau .
		\]
		On the other hand, for $s(\tau)<\sigma$ we have $G_{s(\tau)}\le Ce^k r^{-p}$. Since
		$r=(t+h)e^{-\tau}$ and $k=\sqrt\ell$, this implies $\log G_{s(\tau)}\le C+\sqrt\ell+p\tau$,
		a contradiction for $\tau\ge\ell/2$ and $\ell$ large. This proves \eqref{v:gstopprob}.

		\emph{Step 3. Estimates on $\bar Y_\tau$ and $\Pi_\tau$.}
		We need to estimate how much mass $Y$ assigns to a neighborhood of $x$ and how much mass
		$\Pi_\tau$ assigns to large $|\xi|$. We shall do both by integrating with respect to $\tau$,
		as in \eqref{v:gaverage} below. All drifts in this step are computed under $\mathsf H$
		per unit of $\tau$ up to $\omega$. Since $r\partial_s\xi=\xi/2$ for fixed $y$, we have
		\[
			r^{p+1}(\partial_s+\tfrac12\partial_{yy})
			\big[r^{-p}\phi(\xi)\big]=(A+p)\phi(\xi),
			\qquad A\phi=\tfrac12(\phi''+\xi\phi').
		\]
		The drift in $A$ is $+\xi/2$ since $r=t+h-s$ decreases as $s$ increases. The drift
		in the Ornstein--Uhlenbeck generator $\mathcal A$ of Section~\ref{sec:prelim} is $-\xi/2$.
		Let $\phi$ be a smooth nonnegative function such that $\phi$ and its first
		two derivatives have Gaussian decay. Then
		\begin{equation}\label{v:gy}
			\operatorname{drift}\bar Y_\tau(\phi)
			\le\bar Y_\tau((A+p-\alpha F^{1/p})\phi)
			+p^{-1}\Pi(F^{1/p-1}\phi).
		\end{equation}
		Indeed, the heat operator and the change of variables give $\bar Y_\tau((A+p)\phi)$.
		The jump of $\bar Y_\tau(\phi)$ is $v\phi(\xi)/F(\xi)$. Integrating this against
		$(e^{-v}-1)\,\dd I$ gives $-\alpha\bar Y_\tau(F^{1/p}\phi)$ by \eqref{eq:levy}.
		Since $a_\tau w\le\lambda$, the remaining term is at most
		$\int e^{-v}\lambda v\phi(\xi)/F(\xi)\,\dd I$. Integrating in $\zeta$ as in the proof
		of \eqref{v:glog} and using \eqref{v:bounds}, we see that this is at most
		$p^{-1}\Pi(F^{1/p-1}\phi)$. Take $\phi(\xi)=e^{-\xi^2/4}+C_1 F(\xi)$.
		By \eqref{eq:profile}, $F^{1/p-1}\phi$ is bounded. The operator $A+p-\alpha F^{1/p}$ takes
		$e^{-\xi^2/4}$ to $(p-\alpha F^{1/p}-1/4-\xi^2/8)e^{-\xi^2/4}$ and $F$ to $-F^\alpha/p$.
		Outside a sufficiently large compact interval the coefficient of the Gaussian is at most
		$-1$. On that interval $F$ is bounded away from zero, and $F\le Ce^{-\xi^2/4}$
		everywhere by \eqref{eq:profile}. Thus, taking $C_1$ large and then $c_1>0$ small,
		we obtain $(A+p-\alpha F^{1/p})\phi\le-c_1\phi$.

		To bound the mass which $\Pi_\tau$ assigns to large $|\xi|$, put
		\[
			f_0=C_0 e^{-\xi^2/4}/F,\qquad
			A_F f=A f+(F'/F)f' .
		\]
		By \eqref{eq:profile} with Gaussian exponent $3/8$, we can choose $C_0$ such
		that $e^{\xi^2/8}\le f_0\le Ce^{\xi^2/4}$. We have
		\[
			\frac{A_F f_0}{f_0}
			=\frac{(A+p-F^{1/p})(Ff_0)}{Ff_0}
			=p-F^{1/p}-1/4-\xi^2/8 ,
		\]
		so $A_F f_0\le C-c_2 f_0\log f_0$ for some $c_2>0$. We next show
		\begin{equation}\label{v:gpi}
			\operatorname{drift}\Pi(f_0)
			\le\Pi(A_F f_0)+C(1+\mathcal J)\Pi(f_0).
		\end{equation}
		The heat and scaling terms contribute $\Pi(A_F f_0)+\Cov_\Pi(f_0,F^{1/p})$
		to the drift of $\Pi(f_0)$. At a jump the numerator and denominator
		of $\Pi(f_0)$ increase by $D\lambda f_0(\xi)$ and $D\lambda$, respectively. Thus
		$\Delta\Pi(f_0)=\lambda(f_0(\xi)-\Pi(f_0))/(1+\lambda)$. In It\^o's formula we compensate
		this jump under $\mathsf H$ and subtract the linear term in the quotient rule with its
		original compensator. Combining the two terms before integration gives the additional drift
		\[
			\int (f_0(\xi)-\Pi(f_0))\lambda
			\left\{\frac{e^{-v}(1+a_\tau w)}{1+\lambda}-1\right\}\,\dd I .
		\]
		If $a_\tau w$ is replaced by $\lambda$, the integral equals $-\Cov_\Pi(f_0,F^{1/p} r_Y)$,
		where $r_Y=\alpha Y^{1-c_0}g/Z$ on $\{Z>0\}$ and $r_Y=1$ elsewhere.
		This follows by integrating $\lambda(e^{-v}-1)$ in $\zeta$ using \eqref{eq:levy}. The sum
		of the two covariances is $\Cov_\Pi(f_0,F^{1/p}(1-r_Y))\le p\Pi(f_0)$ since $0\le r_Y\le1$
		by \eqref{v:bounds} and $F^{1/p}\le p$. On replacing $\lambda$ by $a_\tau w$ in the braces,
		only the part with $f_0(\xi)<\Pi(f_0)$ can increase. Since $0\le\lambda-a_\tau w\le\lambda$,
		the increase is at most $\Pi(f_0)\int\lambda^2/(1+\lambda)\,\dd I=CI_*\Pi(f_0)$.
		Combining this estimate with \eqref{v:gcost}, we obtain \eqref{v:gpi}.
		Concavity of the logarithm and Jensen's inequality for $x\log x$ give
		\[
			\operatorname{drift}\log\Pi(f_0)
			\le C(1+\mathcal J)-c_2\log\Pi(f_0).
		\]

		Before integrating the two drift inequalities, we estimate the initial terms. At time
		zero $r=t+h\in[1/2,5/4]$ and $|x|\le1$, so $r^{-p}\phi((y-x)/\sqrt r)\le Ce^{-y^2/32}$.
		Hence $\bar Y_0(\phi)\le CR$. At $s=s(\tau_0)$ we have
		$G_s\Pi_{\tau_0}(f_0)\le z^{-1}\bar Z_{\tau_0}(Ff_0)\le Cr^{-p}M_s/z$, since $Ff_0$
		is bounded. Here we take the product on the left to be zero when $D=0$. By $\E_P M_s=z$
		and $\mathcal R_{\tau_0}=1$ this gives $\E_{\mathsf H}\Pi_{\tau_0}(f_0)\le Ce^{p\tau_0}$.
		Jensen's inequality now gives $\E_{\mathsf H}\log\Pi_{\tau_0}(f_0)\le C+p\tau_0$.
		Integrating \eqref{v:gy} from zero and the logarithmic bound from $\tau_0$
		on $\{\omega>\tau_0\}$, dropping the nonnegative terminal terms and using
		\eqref{v:gstopprob}, we obtain
		\begin{equation}\label{v:gaverage}
			\E_{\mathsf H}\int_{\tau_0}^{\omega}
			\big\{1+\bar Y_\tau(\phi)+\log\Pi(f_0)+\mathcal J\big\}\,\dd\tau\le C\ell .
		\end{equation}

		For these integrations we may first localize the masses and $1/D$ at fixed $h$.
		The tests $F,\phi,Ff_0$ and their first two derivatives have Gaussian decay.
		To check square integrability under $\mathsf H$, we integrate the squared jumps against
		the compensator in Step~2 and obtain
		\[
			\begin{aligned}
				\int|\Delta\Pi(f_0)|^2\,\dd I_{\mathsf H}
				&\le Cr\int_{\R}(gV/D)^\alpha
				\big\{f_0(\xi)^2+\Pi(f_0)^2\big\}\,\dd y,\\
				\int|\Delta\bar Y_\tau(\phi)|^2\,\dd I_{\mathsf H}
				&\le C\big\{\bar Y_\tau(F^{1/p-1}\phi^2)
				+D^{-1}\bar Z_\tau(F^{1/p-1}\phi^2)\big\}.
			\end{aligned}
		\]
		For the first inequality use $a_\tau w\le\lambda$. For the second,
		argue as in the estimate of $\int e^{-v}(1+\lambda)v^2\,\dd I$, keeping the factor
		$\phi^2/F^2$ in the integral. The right hand sides are bounded after stopping since
		$F^\alpha f_0^2\le C e^{-\xi^2/(2p)}$, $F^{1/p-1}\phi^2$ is bounded and $g^\alpha\le Z$.
		As $\Pi(f_0)\ge1$ both before and after a jump, $|\Delta\log\Pi(f_0)|\le|\Delta\Pi(f_0)|$.
		We may therefore remove the spatial cutoffs and integrate up to the stopping times.
		Letting these times increase and applying Fatou's lemma gives \eqref{v:gaverage}.

		\emph{Step 4. A lower bound on a Laplace transform.}
		Choose $0<\delta<1/4$ so that $(1-8\delta)/p>a$ and put $f(\xi)=e^{-\delta\xi^2}$.
		Fix $b>e$. If $\bar Y_u(f)>2\log b/b$, then $e^{-b\bar Y_u(f)}\le b^{-2}$.
		Thus to show that $\bar Y_u(f)$ is often small we seek a lower bound on the mean
		of this exponential, averaged over $u$. For $\theta\ge0$, define
		\[
			W(\theta,\xi):=e^{p\theta}V_{e^\theta-1}(F+bf)(e^{\theta/2}\xi).
		\]
		Thus $\partial_\theta W=(A+p)W-W^\alpha$ and $W\ge F$ by comparison. We need two bounds,
		with $L_b=\log(1+C_\delta\log b)$,
		\begin{equation}\label{v:gw}
			W(L_b)\le C_\delta'\phi,\qquad
			\|W(\theta)\|_\infty^{1/p}
			\le\frac{p C b^{1/p}e^\theta}{1+C b^{1/p}(e^\theta-1)} .
		\end{equation}
		The second follows by comparison with the constant initial value $\|F+bf\|_\infty\le C b$.
		For the first let $I_b=[-A_0\sqrt{\log b},A_0\sqrt{\log b}]$ with $\delta A_0^2/2\ge2$.
		Outside $I_b$, $F+bf\le C b^{-1}p_{1/\delta}$. Using the Gaussian supersolution
		from the derivation of \eqref{eq:profile}, we obtain, for $v>0$,
		\[
			V_v(F+bf)(y)
			\le C v^{-p}\exp\left\{-\frac{3\dist(y,I_b)^2}{8v}\right\}
			+C b^{-1}p_{v+1/\delta}(y).
		\]
		To see this, replace $v$ by $v+\eta$ in the first term. For $\eta>0$ small enough this term
		dominates the initial data on $I_b$. It is a supersolution on $I_b$ and on each of the two
		complementary half-lines, and its spatial derivative vanishes on both sides
		of each endpoint. The second term is a nonnegative solution of the heat equation
		and dominates the initial data off $I_b$ at $v=0$. Their sum is therefore a supersolution.
		Apply comparison and let $\eta\downarrow0$. At $v=C_\delta\log b$ the interval scaled
		by $(1+v)^{-1/2}$ has bounded length. The inequality $(|x|-u)_+^2\ge5x^2/6-5u^2$
		for $u\ge0$, together with $(1+v)/(v+1/\delta)\ge3/4$ for $C_\delta$ large,
		bounds $W(L_b,\xi)$ by $C_\delta'e^{-5\xi^2/16}$. Here $b^{-1}(1+v)^{p-1/2}$ is bounded.
		This proves \eqref{v:gw}.

		Fix $u\in[\tau_0+L_b,\ell-1]$ and use the interval $[u-L_b,u]$, which lies
		in $[\tau_0,\ell_t]$. On it put $\theta=u-\tau$ and
		\[
			H_\tau=\exp\{-\bar Y_\tau(W(\theta)-F)\},\qquad
			m(\theta)=\frac{a p C b^{1/p} e^\theta}{1+C b^{1/p}(e^\theta-1)} .
		\]
		We claim that the following inequality holds up to time $\omega$.
		\begin{equation}\label{v:gh}
			\operatorname{drift} H_\tau\ge -m(\theta)H_{\tau-}.
		\end{equation}
		Indeed, $\theta=u-\tau$ gives $\partial_s \theta=-1/r$, so the test
		$\widehat V(s,y)=r^{-p}W(\theta,\xi)$ satisfies
		\[
			(\partial_s+\tfrac12\partial_{yy})\widehat V
			=r^{-p-1}\big((A+p)W-\partial_\theta W\big)=\widehat V^\alpha .
		\]
		The ratio of the Laplace martingales for $Y$ with tests $\widehat V$ and $V$ is $H_\tau$.
		Under the law tilted by the denominator this ratio has zero drift, and the compensator
		per unit of $\tau$ is $e^{-v}\dd I$. The additional drift under $\mathsf H$,
		divided by $H_{\tau-}$, is
		\[
			-a\int e^{-v}w
			\big(1-e^{-Y^{c_0}\zeta(\widehat V-V)}\big)\,\dd I
			\ge -a\Pi\big(r_Y(W(\theta)^{1/p}-F^{1/p})\big)\ge -m(\theta).
		\]
		Indeed, replacing $w$ by $\lambda$ gives the first lower bound by subtracting the second
		identity in \eqref{eq:levy} at the arguments $Y^{c_0}V$ and $Y^{c_0}\widehat V$.
		The last bound uses $r_Y\le1$ and \eqref{v:gw}.

		For this interval define
		\[
			K_b=(\log b)^{(1+pa)/2},\qquad
			\chi_\tau=\left(1-K_b^{-1}\int_{u-L_b}^{\tau}(1+\mathcal J)\,\dd v\right)_+,
			\qquad
			s_b(\theta)=\exp\left\{-\int_0^\theta m(v)\,\dd v\right\}.
		\]
		By \eqref{v:gh} the drift of $s_b(\theta)\chi_\tau H_\tau$ is bounded below
		by $-s_b(\theta)(1+\mathcal J)/K_b$, since $\theta$ decreases at unit speed.
		Direct integration gives
		\begin{equation}\label{v:gs}
			\begin{aligned}
				s_b(\theta)&=(1+C b^{1/p}(e^\theta-1))^{-pa},\\
				s_b(L_b)&\ge c_\delta b^{-a}(\log b)^{-pa},
				\qquad \int_0^{L_b}s_b(\theta)\,\dd \theta\le C b^{-a}.
			\end{aligned}
		\end{equation}
		Here $pa<1$ ensures $\int_0^\infty(e^\theta-1)^{-pa}\,\dd \theta<\infty$.

		For an integrable family $\Psi_u$, define
		\[
			[\Psi]_\ell:=\frac1\ell\int_{\tau_0+L_b}^{\ell-1}
			\E_{\mathsf H}\Psi_u\,\dd u .
		\]
		For fixed $b$, $[1]_\ell\to1/2$ as $\ell\to\infty$. Let
		\[
			A_u=\{u-L_b<\omega,\ \bar Y_{u-L_b}(\phi)\le C_2,\
			\log \Pi_{u-L_b}(f_0)\le C_2\}.
		\]
		Since $u-L_b\ge\tau_0$ and $u\le\ell-1<\ell_t$, Markov's inequality, \eqref{v:gstopprob}
		and \eqref{v:gaverage} give $[\1_{A_u^c}]_\ell\le o(1)+C/C_2$. Taking $C_2$ large
		independently of $b$ gives $\liminf_{\ell\to\infty}[\1_{A_u}]_\ell\ge1/4$. On $A_u$,
		\eqref{v:gw} implies $H_{u-L_b}\ge e^{-C_\delta' C_2}$. We multiply the drift inequality
		for the product by $\1_{A_u}$, stop at $u\wedge\omega$ and then average over $u$.
		The product is bounded by one, so the contribution of $\{\omega\le u\}$ is $o(1)$
		for each fixed $b$. By Fubini the average drift loss is bounded by
		\[
			\frac{1}{\ell K_b}
			\left(\int_0^{L_b}s_b(\theta)\,\dd \theta\right)
			\E_{\mathsf H}\int_{\tau_0}^{\omega}(1+\mathcal J)\,\dd\tau
			\le C b^{-a}/K_b .
		\]
		These same bounds justify removal of localizing times by dominated convergence.
		Since $(\log b)^{pa}=o(K_b)$ and $W(0)-F=bf$, \eqref{v:gs} yields,
		for all sufficiently large fixed $b$,
		\begin{equation}\label{v:glower}
			\liminf_{\ell\to\infty}
			\left[\1_{A_u\cap\{\omega>u\}}\chi_u e^{-b\bar Y_u(f)}\right]_\ell
			\ge c_\delta b^{-a}(\log b)^{-pa} .
		\end{equation}

		\emph{Step 5. A lower bound on $1+\mathcal J$.}
		On $A_u$, by \eqref{v:gpi}, the process
		\[
			\Pi_\tau(f_0)\exp\left\{-C_3\int_{u-L_b}^{\tau}(1+\mathcal J)\,\dd v\right\},
			\qquad u-L_b\le\tau\le u,
		\]
		stopped at $\omega$, is a nonnegative local supermartingale for $C_3$
		sufficiently large. Consequently
		\[
			\left[\1_{A_u\cap\{\omega>u,\ \chi_u>0\}}\Pi_u(f_0)\right]_\ell
			\le e^{C_2+C_3K_b}=b^{o(1)}\qquad(b\to\infty),
		\]
		where $K_b=o(\log b)$. Thus the contribution to \eqref{v:glower} from $\{\Pi_u(f_0)>b\}$
		is at most $b^{-1+o(1)}$, while that from $\{\bar Y_u(f)>2\log b/b\}$ is at most
		$b^{-2}$. As $a<1$, the events
		\[
			B_u=A_u\cap\{\omega>u,\ \chi_u>0,\ \Pi_u(f_0)\le b,\
			\bar Y_u(f)\le2\log b/b\}
		\]
		satisfy $\liminf_{\ell\to\infty}[\1_{B_u}]_\ell \ge c b^{-a}(\log b)^{-pa}$ for large
		fixed $b$. On $B_u$, \eqref{v:gsmall} gives $\bar X_u(f)\le3\log b/b$ for large $\ell$.

		For almost every $u<\omega$ the mass ratio in the rescaled coordinates is
		\[
			\frac{\dd\Pi_u}{\dd\bar X_u}(\xi)
			=\frac{F(\xi)}{D}\frac{Z_s(y)}{X_s(y)},\qquad
			y=x+\sqrt r\,\xi,\quad s=s(u),
		\]
		with zero assigned on $\{X_s(y)=0\}$. This identity holds under $\mathsf H$
		by absolute continuity. Using $1-p\alpha=-p$ to rescale the integral defining $I_*$,
		we obtain from \eqref{v:gcost}, \eqref{v:bounds} and H\"older's inequality
		\[
			C(1+\mathcal J)\ge I_*
			\ge c_0^\alpha\int\left(\frac{\dd\Pi}{\dd\bar X}\right)^\alpha
			\dd\bar X
			\ge c_0^\alpha\frac{\Pi(f^{1-c_0})^\alpha}{\bar X(f)^{1/p}} .
		\]
		Since $f_0\ge e^{\xi^2/8}$, Jensen's inequality gives
		$\Pi(f^{1-c_0})\ge\Pi(f_0^{-8\delta/(p\alpha)}) \ge\Pi(f_0)^{-8\delta/(p\alpha)}$. On $B_u$
		these inequalities give $1+\mathcal J\ge c b^{(1-8\delta)/p}(\log b)^{-1/p}$. Multiply
		by $\1_{B_u}$ and average. By \eqref{v:gaverage}, $[\1_{B_u}(1+\mathcal J)]_\ell\le C$,
		so for fixed $b$ the lower bound on $\liminf_{\ell\to\infty}[\1_{B_u}]_\ell$ gives
		\[
			C\ge c b^{(1-8\delta)/p-a}(\log b)^{-1/p-pa}.
		\]
		The right side diverges as $b\to\infty$ by the choice of $\delta$.
		This contradiction proves the lemma.
	\end{proof}

	\subsection{Growth on successive time intervals}\label{v:multisec}

	Recall that $h_j=2^{-j}$, $\varepsilon=h_J$ and $t_j=h_j-\varepsilon$.
	We shall apply Lemma~\ref{v:gain} on the intervals $[t_j,t_{j-1}]$ in the order $j=J,\ldots,1$.
	Each interval has length $h_j$. On rescaling it to have length one, the initial mass difference
	becomes $M_{t_j}/h_j^p$. To allow for the intervals on which the hypotheses of the lemma fail,
	we seek a lower bound on $M_{t_j}$ proportional to $h_j^\beta$ with $\beta>p$.

	\begin{lemma}\label{v:multi}
		Let $1<p<10/9$ and fix $\beta>p$. For all sufficiently small $\eta>0$ and then
		all sufficiently small $\lambda>0$, the following holds for any $C_0\ge0$ and
		$0<c_-\le c_+<\infty$. Suppose the ordered solutions of \eqref{eq:spde} have deterministic
		initial states with $Z_0=m\delta_0$, $c_-\varepsilon^p\le m\le c_+\varepsilon^p$ and
		\begin{equation}\label{v:mscreen}
			I_j=h_j^{-p}Y_0(e^{-y^2/(64h_j)}),\qquad
			\sum_{j=1}^k(1-e^{-\lambda I_j})\le\eta k+C_0
			\quad(1\le k\le J).
		\end{equation}
		There is a constant $c_*>0$, independent of $J$, the initial states and the joint law
		of the ordered solutions, such that under $\dd Q=(M_1/m)\,\dd P$,
		\[
			Q\{M_v\ge 2c_*(\varepsilon+v)^\beta
			\text{ for all }0\le v\le1-\varepsilon\}\ge 9/10 .
		\]
	\end{lemma}

	\begin{proof}
		We choose $\delta>0$ so that $6\delta<4-p\log 2$ and $7\delta<(\beta-p)\log 2$.
		The constants in the proof may depend on the parameters fixed in the lemma,
		but are uniform in $J$ and in the choice of the two solutions.

		\emph{Step 1. Control the number of exceptional scales.}
		After rescaling the $j$th interval, the two quantities in the hypotheses
		of Lemma~\ref{v:gain} become
		\[
			A_j=h_j^{-p}Y_{t_j}(e^{-y^2/(32h_j)}),\qquad
			R_j=h_j^{-1}\pi_{t_j}(y^2).
		\]
		We show that for suitable $\eta,\lambda$ there are $R,C<\infty$ such that,
		with $Q$-probability at least $1-2/50$,
		\begin{equation}\label{v:mbad}
			\#\{1\le j\le k:A_j\vee R_j>R\}\le\delta k+C
			\qquad(1\le k\le J).
		\end{equation}

		For $0\le s\le t_j$, define
		\[
			f_{j,s}:=h_j^{-p}P_{t_j-s}(e^{-y^2/(32h_j)}),\qquad
			D^j_s:=\exp\{-\lambda Y_s(f_{j,s})\}.
		\]
		Since $t_j\le h_j$, convolution of the two Gaussian functions gives $Y_0(f_{j,0})\le I_j$.
		At the other endpoint $D^j_{t_j}=e^{-\lambda A_j}$. Writing $f=f_{j,s}$,
		we claim that the drift rate of $D^j$ under $Q$ is
		\[
			a^j_s(\lambda)=D^j_{s-}\left[
			\lambda^\alpha Y_{s-}(f^\alpha)
			-\frac{\alpha\lambda^{\alpha-1}}{M_{s-}}
			\int_\R f(y)^{\alpha-1}g_s(y)Y_s(y)^{1-c_0}\,\dd y
			\right].
		\]
		To see this, we apply the product formula to $MD^j$ under $P$.
		Since the test function solves the backward heat equation, the heat terms cancel.
		The first identity in \eqref{eq:levy} gives the drift of the exponential. For the cross
		term use the second identity to integrate $zg_s(y)(e^{-z\lambda f(y)Y_s(y)^{c_0}}-1)$
		in $z$. Dividing the drift of the product by $M_{s-}$ gives the assertion,
		initially with the mass difference stopped away from zero. By \eqref{v:bounds},
		$\|f\|_\infty^{\alpha-1}\le h_j^{-1}$ and $\sup_{x\ge0}xe^{-x}<\infty$,
		\[
			|a^j_s(\lambda)|\le C\lambda^{1/p}/h_j .
		\]
		Replacing $\lambda$ by $2\lambda$ gives the drift of $(D^j)^2$.
		Comparing this with the drift given by It\^o's formula, we see that the predictable
		quadratic variation of the local martingale part of $D^j$ has derivative
		$a^j_s(2\lambda)-2D^j_{s-}a^j_s(\lambda)$, bounded by $C\lambda^{1/p}/h_j$.
		This bound is independent of the stopping level. Since $\inf_{s\le1}M_s>0$ $Q$-a.s.,
		we may remove the stopping times and obtain a square-integrable martingale.

		Denote by $B_j$ the value at $t_j$ of the martingale part starting at zero.
		Applying Cauchy--Schwarz to the predictable covariation over the common time interval gives
		\[
			|\E_Q B_iB_j|\le C\lambda^{1/p}
			\frac{t_i\wedge t_j}{\sqrt{h_i h_j}}
			\le C\lambda^{1/p}2^{-|i-j|/2}.
		\]
		In particular $\E_Q(\sum_{j=1}^k B_j)^2\le C\lambda^{1/p} k$.
		We now apply Lemma~\ref{lem:prefix} to the $B_j$, taking $\delta=\eta$ in that lemma.
		Summing the drift bounds and using \eqref{v:mscreen}, we get, except
		on a set of $Q$-probability at most $1/50$,
		\[
			\sum_{j=1}^k(1-e^{-\lambda A_j})
			\le (2\eta+C\lambda^{1/p})k+C_0+C_{\eta,\lambda}
			\qquad(1\le k\le J).
		\]
		Each $A_j>1/\lambda$ contributes at least $1-e^{-1}$. Choose $\eta$ and then $\lambda$
		small enough that the coefficient of $k$ is at most $\delta(1-e^{-1})/2$.

		We next estimate the number of $j\le k$ for which $R_j>R$. Since $\pi_0=\delta_0$,
		\eqref{v:heat} gives $\E_Q R_j\le1$ and, by Jensen's inequality,
		$\E_Q R_j^2\le h_j^{-2}P_{t_j}(y^4)(0)\le3$. For $i\ge j$ the same identity gives
		\[
			\E_Q[R_j\mid\mathcal F_{t_i}]
			=2^{j-i}R_i+(t_j-t_i)/h_j .
		\]
		Thus $\Cov_Q(R_i,R_j)=2^{j-i}\Var_Q(R_i)$ for $i\ge j$, so $\Var_Q(\sum_{j=1}^k R_j)\le Ck$.
		Lemma~\ref{lem:prefix} applied to $R_j-\E_QR_j$ gives $\sum_{j=1}^kR_j\le 2k+C$ for all $k$
		except on a set of $Q$-probability at most $1/50$. Take $R\ge\max\{1/\lambda,4/\delta\}$.
		Then $\sum_{j=1}^k\1_{\{R_j>R\}}\le(2k+C)/R$. Together with the count for $A_j$ this gives
		\eqref{v:mbad}, with $C_0$ in \eqref{v:mscreen} affecting only the additive constant.

		\emph{Step 2. Apply the growth estimate conditionally.} On
		the joint canonical space, let $\mathcal F_s$ be the $\sigma$-field generated by the two
		measure-valued processes and $N$ up to time $s$. For each deterministic $t_j$,
		disintegrate $P$ with respect to $\mathcal F_{t_j}$ before augmenting the filtration.
		Since we have not assumed that the solutions are strong, we check that under almost every
		conditional law the two processes are again ordered solutions, now starting from their
		values at the conditioning time. The path and point measure spaces are standard
		Borel. To check independence of future Poisson increments under the conditional laws,
		we first test against a countable algebra generating the past at rational elapsed times
		and then use right continuity.
		By the Lebesgue differentiation theorem,
		the predictable densities of $X$ and $Y$ can be recovered almost everywhere as
		the respective limits of $P_{1/n}X_{s-}(y)$ and $P_{1/n}Y_{s-}(y)$. We set each density
		equal to zero wherever the corresponding limit does not exist or is infinite.
		These versions agree with the original densities almost everywhere under $P$.
		The identities $X_{s-}(\dd y)=X_s(y)\,\dd y$ and $Y_{s-}(\dd y)=Y_s(y)\,\dd y$ for almost
		every $s$ therefore hold under almost every conditional law. For a test of compact support,
		truncate the coefficients at a fixed height and retain only marks of size in $[1/n,n]$
		after $t_j$. The compensated sums are measurable functions of the two paths and $N$.
		By the estimates for small and large jumps we may first let $n\to\infty$.
		We then use \eqref{eq:weakLp} to remove the truncation of the coefficients.
		Both limits hold in probability under $P$ and almost every conditional law,
		since the integral of either mass over time has finite conditional expectation.
		For a countable dense family of tests and rational elapsed times, take subsequences along
		which the convergence holds $P$-almost surely. The equations then hold for these tests
		and times under almost every conditional law. Approximation in $C^2$ on fixed compact
		supports and right continuity give the equations for all smooth tests of compact support.
		For $\phi\in\mathcal S(\R)$ apply this to $\phi\chi(\cdot/n)$,
		where $\chi\in C_c^\infty(\R)$ equals one near zero. The functions and their second
		derivatives converge uniformly and \eqref{eq:weakLp} gives convergence of the stochastic
		integrals. The same countable reduction preserves the order of the two processes.

		We now rescale the conditional equations on the interval of length $h_j$,
		dividing spatial distances by $\sqrt{h_j}$. For $0\le v\le1$,
		define $\bar X_v(B):=h_j^{-p}X_{t_j+h_jv}(\sqrt{h_j}B)$ and similarly for $Y$.
		The densities are multiplied by $h_j^{-\gamma}$. Map each future mark $(s,y,z)$
		to $((s-t_j)/h_j,y/\sqrt{h_j},z/h_j^{3/(2\alpha)})$. The factor $h_j^{3/2}$
		from time and space cancels the factor $h_j^{-3/2}$ from the L\'evy measure,
		leaving the intensity unchanged. Since $(\gamma+3/2)/\alpha=p$, the coefficient
		of the noise is just that in \eqref{eq:spde}.

		The two bounds required in Lemma~\ref{v:gain} are now bounds on $A_j$ and $R_j$.
		Since $M_{t_j}>0$ $Q$-a.s., Bayes' formula and the martingale property of $M$ give
		$M_{t_{j-1}}/M_{t_j}$ as the density of the conditional law under $Q$ relative
		to that under $P$ on this interval.

		Take $K,z_*$ from Lemma~\ref{v:gain} with this $R$ and $L=4$.
		Write $\Gamma_j=\log(M_{t_j}/h_j^p)$ for $0\le j\le J$ and put
		\[
			W_j=(K+1)\wedge\log(M_{t_{j-1}}/M_{t_j}),\qquad
			\bar W_j=\E_Q[W_j\mid\mathcal F_{t_j}],\qquad 1\le j\le J .
		\]
		The rescaled initial difference has mass $e^{\Gamma_j}$, so Lemma~\ref{v:gain}
		gives $\bar W_j\ge4$ whenever $A_j\vee R_j\le R$ and $\Gamma_j\le\log z_*$.
		On every step, \eqref{v:down} gives
		\[
			Q\left\{\sup_{t_j\le v\le t_{j-1}}\log(M_{t_j}/M_v)>u
			\,\middle|\,\mathcal F_{t_j}\right\}\le e^{-u}
			\qquad (u>0).
		\]
		It follows that $\bar W_j\ge-1$ and $\E_Q W_j^2\le C_K$. The $W_j-\bar W_j$ are martingale
		differences in decreasing order of $j$. We need their partial sums in the opposite order.
		By orthogonality we still have $\E_Q(\sum_{j=1}^k(W_j-\bar W_j))^2\le C_K k$.
		We apply Lemma~\ref{lem:prefix} to these partial sums. For the second
		estimate below we sum the preceding tail bounds over $j$ with $u=C+\delta j$.
		Outside two sets of $Q$-probability at most $1/50$ each, we obtain
		\begin{align*}
			\sum_{j=i+1}^k(W_j-\bar W_j)&\ge-C-\delta k
			&&(0\le i<k\le J),\\
			\sup_{t_j\le v\le t_{j-1}}\log(M_{t_j}/M_v)&\le C+\delta j
			&&(1\le j\le J).
		\end{align*}

		\emph{Step 3. Sum from the last crossing.} Work
		on the event on which both preceding bounds and \eqref{v:mbad} hold. If
		$i<J$ and $\Gamma_i<\log z_*$, take the least $k>i$ with $\Gamma_k\ge\log z_*$,
		or $k=J$ if none exists. Then $\Gamma_k\ge\min\{\log z_*,\log c_-\}$.
		For $i<j<k$ we have $\Gamma_j<\log z_*$. By \eqref{v:mbad}, $\bar W_j\ge4$ for $i<j\le k$
		with at most $\delta k+C+1$ exceptions, counting $k$ itself. As $\bar W_j\ge-1$
		for the exceptional indices, $\sum_{j=i+1}^k\bar W_j\ge4(k-i)-5(\delta k+C+1)$.
		Adding $\sum_{j=i+1}^k(W_j-\bar W_j)\ge-C-\delta k$ and using $h_{j-1}=2h_j$, we obtain
		\begin{align*}
			\Gamma_i
			&\ge\Gamma_k+\sum_{j=i+1}^k W_j-p(k-i)\log 2\\
			&\ge -C+(4-p\log 2)(k-i)-6\delta k
			\ge -C-6\delta i .
		\end{align*}
		In the last inequality we used $6\delta<4-p\log 2$. By increasing $C$ we obtain
		the same bound for the remaining indices, including $J$. Between the endpoints
		the logarithm of the mass can decrease from its initial value by at most $C+\delta j$,
		so for $t_j\le v\le t_{j-1}$,
		\[
			M_v\ge e^{-C}h_j^p e^{-7\delta j}
			\ge e^{-C}h_j^\beta
			\ge 2^{-\beta}e^{-C}(\varepsilon+v)^\beta.
		\]
		The second inequality uses $7\delta<(\beta-p)\log 2$. Taking $2c_*\le 2^{-\beta}e^{-C}$
		proves the lemma, since the total failure probability is at most $4/50<1/10$.
	\end{proof}

	\subsection{Returning to the mass cutoff}\label{sec:transfer}

	For fixed $d>0$ the exponentials used in Lemma~\ref{v:gain} have an additional drift term.
	In fact, for the backward test $V$ used there, the drift of $e^{-X_s(V)}$ is
	\[
		e^{-X_{s-}(V)} X_{s-}\big(\psi_d(V)-V^\alpha\big)\,\dd s
	\]
	by \eqref{eq:branch-cutoff}. To form $G_s$ we would have to divide the difference
	of the drift terms by the initial mass difference, which is of order $\varepsilon^p$.
	We therefore fix $J$ (and hence $\varepsilon=2^{-J}$) before letting $d\downarrow0$ and apply
	Lemma~\ref{v:multi} to the limiting pair. No rate of convergence uniform in $J$ is needed.

	\begin{proposition}\label{prop:growth}
		Suppose $\Lambda<1$ and $\mu\ne0$. For the parameters in \eqref{eq:packingparams}
		there is a choice of the tests in Section~\ref{sec:marks} and a constant $c_*>0$ such
		that for each sufficiently large $J$ and all sufficiently small $d>0$ depending on $J$,
		the regularized pair of Section~\ref{sec:ordered} satisfies
		\begin{equation}\label{eq:envelope}
			Q\{M_s\ge c_*(\varepsilon+s)^\beta
			\text{ for all }0\le s\le1-\varepsilon\}\ge 4/5 .
		\end{equation}
		The bound is uniform in the accepted history.
	\end{proposition}

	\begin{proof}
		We first choose $\eta$ as in Lemma~\ref{v:multi} and then take $\lambda$ small enough
		for both that lemma and Proposition~\ref{prop:screen}. We use these values in the selection
		rule and fix $K_0$ as in Lemma~\ref{m:packing}. Consider the smaller initial state $Y_0$
		after translation to the origin. At an accepted mark the bounds imposed before the jump
		give \eqref{v:mscreen} for the pre-jump state with an additive constant independent of $J$.
		The atom added to obtain $Y_0$ contributes at most
		\[
			C\lambda\sum_{j=1}^J(\varepsilon/h_j)^p\le C'\lambda
		\]
		to any partial sum, by the Lipschitz bound for $1-e^{-x}$ on $[0,\infty)$. Also
		$Z_0=m_i\delta_0$ with the bounds \eqref{m:markmass}. Fix $c_*$ using Lemma~\ref{v:multi}
		with these constants. Thus $J$ may be fixed after all the constants have been chosen.

		If \eqref{eq:envelope} fails for arbitrarily small cutoffs,
		choose a sequence $d_n\downarrow0$ and, for each $n$, a deterministic pair
		of initial states for which \eqref{eq:envelope} fails at cutoff $d_n$.
		The pre-jump states lie in a weakly compact set by Section~\ref{sec:marks}.
		The same holds after translations by $-x_i$, $|x_i|\le1/4$, and addition of atoms
		of bounded mass at zero. Along a subsequence both initial states converge weakly,
		with difference converging to $m\delta_0$ where $m_n=M^n_0\to m\ge c_-\varepsilon^p>0$.
		For fixed $J$, the Gaussian test functions are bounded and continuous,
		so the limiting states satisfy the same closed inequalities.

		Steps~2--4 of the proof of Proposition~\ref{prop:existence} apply jointly to the pair
		and the common noise even with varying initial measures. Indeed, for each $t>0$,
		$\lambda_n\Rightarrow\lambda$ implies that $P_t\lambda_n\to P_t\lambda$ pointwise
		and $\lambda_n(1)\to\lambda(1)$. Scheff\'e's lemma gives convergence in $L^1(\R)$
		and dominated convergence gives space--time $L^1$ convergence on bounded time intervals.
		This yields the uniform translation and tail bounds for the heat terms.
		The stochastic estimates require only bounded initial masses, and the initial pairings
		converge by weak convergence. Taking a joint subsequential limit on all integer
		time horizons gives two solutions of \eqref{eq:spde} driven by the same noise.
		Since the positive cone of $L^1$ is closed, the limiting densities are ordered
		almost everywhere. Right continuity gives the order of the measures at every time.
		Denoting the respective laws by $P_n,P$, we have
		\[
			M^n\ \Longrightarrow\ M\quad\text{in }L^1([0,1])
		\]
		by spatial integration. We do not need uniqueness of the joint limit,
		since Lemma~\ref{v:multi} applies to every such limit.

		Evaluation at a fixed time is not defined on $L^1([0,1])$. We shall use averages over
		short intervals twice, first to express the lower bound as an open condition and then
		to replace the density at time one in the change of measure. Put $T_0=1-\varepsilon$,
		$b(s)=c_*(\varepsilon+s)^\beta$ and $\dd Q_n/\dd P_n=M^n_1/m_n$, $\dd Q/\dd P=M_1/m$.
		For $0<r<\varepsilon/2$ let
		\[
			O_r=\left\{w\in L^1([0,1]):
			\inf_{0\le s\le T_0}
			\left(\frac1r\int_s^{s+r} w(v)\,\dd v-\frac32 b(s)\right)>0
			\right\}.
		\]
		The averaging map is continuous from $L^1([0,1])$ to $C([0,T_0])$ equipped
		with the uniform norm. Hence $O_r$ is open. Whether a path belongs to $O_r$ is determined
		by its values up to time $1-\varepsilon/2$. By the martingale property of $M^n$ under $P_n$, we have
		\[
			Q_n(M^n\in O_r)=
			\E_{P_n}\left[\1_{\{M^n\in O_r\}}
			\frac{2}{\varepsilon m_n}\int_{1-\varepsilon/2}^{1}M^n_v\,\dd v\right].
		\]
		On the positive cone the product of $\1_{O_r}$ and the integral is nonnegative
		and lower semicontinuous. Since $m_n\to m>0$, the Portmanteau theorem gives
		$\liminf_n Q_n(M^n\in O_r)\ge Q(M\in O_r)$. If $M_s\ge2b(s)$ on $[0,T_0]$, monotonicity
		of $b$ and right continuity of $M$ at $T_0$ give $M\in O_r$ for all sufficiently small $r$.
		Thus Lemma~\ref{v:multi} and Fatou's lemma give $\liminf_{r\downarrow0}Q(M\in O_r)\ge9/10$.

		Even when all the averages satisfy the lower bound, the mass itself may fall below it.
		To estimate the probability of this event, put $\tau=\inf\{s\le T_0:M^n_s<b(s)\}\wedge T_0$
		and $D_r=\sup_{0\le v\le r}|M^n_{\tau+v}-M^n_\tau|$. If the mass falls below the boundary,
		then $M^n_\tau\le b(\tau)$ by right continuity. If in addition $M^n\in O_r$,
		the average starting at $\tau$ exceeds $3b(\tau)/2$, so $D_r\ge b(\tau)/2$ and
		$M^n_{\tau+r}\le b(\tau)+D_r\le3D_r$. The event $\{M^n_{\tau+r}\le3D_r\}$ is measurable at
		$\tau+r$. By optional sampling, \eqref{eq:weakLp} on $(\tau,\tau+r]$ and \eqref{m:coeff},
		\[
			\begin{aligned}
				Q_n(M^n_{\tau+r}\le3D_r)
				&\le \frac{3}{m_n}\E_{P_n} D_r
				\le \frac C{m_n}
				\left(\E_{P_n}\int_\tau^{\tau+r}M^n_v\,\dd v\right)^{1/\alpha}
				= C r^{1/\alpha}m_n^{1/\alpha-1}.
			\end{aligned}
		\]
		The last equality uses $\E_{P_n}M^n_{\tau+v}=m_n$ for deterministic $0\le v\le r$.
		Since $m_n\ge c_-\varepsilon^p$ and $p(1/\alpha-1)=-1/\alpha$, we obtain
		\[
			\begin{aligned}
				Q_n\{M^n_s\ge b(s)\text{ for all }s\le T_0\}
				&\ge Q_n(M^n\in O_r)-C r^{1/\alpha}m_n^{1/\alpha-1}\\
				&\ge Q_n(M^n\in O_r)-C'(r/\varepsilon)^{1/\alpha}.
			\end{aligned}
		\]
		Keeping $J$ and $r$ fixed, we take the lower limit as $n\to\infty$ and use the preceding
		bound for $O_r$ to obtain
		\[
			\liminf_{n\to\infty}Q_n\{M^n_s\ge b(s)\text{ for all }s\le T_0\}
			\ge Q(M\in O_r)-C'(r/\varepsilon)^{1/\alpha}.
		\]
		Let $r\downarrow0$. Since $\varepsilon=2^{-J}$ is fixed, the error tends to zero
		and the lower limit on the left is at least $9/10$. This contradicts the failure
		of \eqref{eq:envelope} along the sequence.
	\end{proof}

	\subsection{Separation by a single change of quantile}\label{sec:separation}

	\begin{proposition}\label{prop:separation}
		Suppose $\Lambda<1$ and $\mu$ is a nonzero finite nonnegative measure.
		There exist two solutions of \eqref{eq:spde} started from $\mu$, in the same filtration
		and driven by the same Poisson random measure, such that
		\[
			\int_1^3 \Prob\{X^1_s\ne X^2_s\}\,\dd s>0 .
		\]
	\end{proposition}

	\begin{proof}
		For the regularized process driven by $N$, define
		\[
			A_d(N):=\int_1^3 X_s^d(1)\,\dd s .
		\]
		We show that $A_d$ is not Cauchy in probability as $d\downarrow0$. If it were,
		its limit could be approximated by a function of the marks above a fixed positive size.
		Changing a smaller mark leaves this function unchanged. We shall count accepted
		marks for which changing that mark alone alters $A_d$ by at least a fixed amount,
		and estimate the second moment of this count.

		Fix the parameters in \eqref{eq:packingparams} and use the selection
		rule of Proposition~\ref{prop:growth}. For each sufficiently large $J$
		take $\varepsilon=2^{-J}$ and $0<d=d_J\le\varepsilon^p/J$ small enough
		for \eqref{m:markmass}, \eqref{eq:packing} and \eqref{eq:envelope}.
		All sums below run over marks accepted on the original configuration. For each such $i$
		we compare the processes driven by $N$ and $T_iN$, leaving all other marks unchanged.
		The change of quantile interchanges the two paths and preserves acceptance at $i$.
		Their ordered difference, larger minus smaller, is therefore invariant under $T_i$.

		We first estimate the probability of success at one mark. Take the usual augmentation
		of the filtration generated by $N$, with all the independent uniforms known at time zero.
		In Lemma~\ref{m:packing} they were revealed at the candidate times to compensate future
		proposals. Both bounds in \eqref{eq:packing} still hold here since one is unconditional
		and the other pathwise. Set $s_i=\infty$ if the $i$th candidate is absent. By the strong
		Markov property of $N$, on $\{s_i<\infty\}$ the shifted Poisson random measure after $s_i$
		is independent of $\mathcal F_{s_i}$. Thus, conditionally on $\mathcal F_{s_i}$, the two
		continuations on acceptance give the pair of Section~\ref{sec:ordered} with $M_0=m_i$.
		The conditional estimates hold almost surely on the indicated events, simultaneously
		for the countably many indices. For now use the time and space coordinates centered
		at $(s_i,x_i)$ and write $t_*=1-\varepsilon$.

		Choose $\delta>0$ so that $a=(2+\delta)\beta<B$. For $r=1,1/2,1/4,\ldots$
		set $\tau_r=b r^{2+\delta}$, with $0<b<1/8$. Call the mark successful if
		\begin{equation}\label{v:success}
			\begin{aligned}
				M_v&\ge c_*(\varepsilon+v)^\beta\quad(0\le v\le t_*),
				\qquad M_{t_*}\le K,\\
				Z_v([-r/8,r/8])&\ge 3M_v/4
				\quad(0\le v\le2\tau_r,\ \text{all such }r).
			\end{aligned}
		\end{equation}
		Let $E_i$ be the event that candidate $i$ is accepted and satisfies
		\eqref{v:success}. We claim that $b,K$ can be fixed independently
		of $i,J$ so that on acceptance
		\begin{equation}\label{v:single}
			c m_i\le\Prob(E_i\mid\mathcal F_{s_i})\le C m_i .
		\end{equation}
		By \eqref{m:piheat}, $\pi_v(y^2)$ is a nonnegative $Q$-submartingale of mean $v$.
		If the spatial bound in \eqref{v:success} fails for $r$, more than a quarter
		of the normalized mass lies outside $[-r/8,r/8]$ for some $v\le2\tau_r$.
		Then $\pi_v(y^2)>r^2/256$. Applying Doob's inequality, we see that the $Q$-probability
		of this event is at most $512\tau_r/r^2=512br^\delta$. It suffices to apply the inequality
		on finite grids increasing to the rational times and the endpoint, since the mass
		of the open complement is lower semicontinuous under weak convergence from the right.
		Choose $b$ so that $\sum_r 512br^\delta\le1/10$.

		To estimate the upper tail of $M_{t_*}$, we use $0\le\Delta J_s(y,z)\le zg_s(y)$ and
		\[
			\E_P\int_0^{t_*}\!\int_\R g_s^\alpha\,\dd y\,\dd s
			\le \E_P\int_0^{t_*}M_{s-}\,\dd s\le m_i .
		\]
		Thus \eqref{eq:weakLp} gives $P(M_{t_*}>u)\le C m_i u^{-\alpha}$ for $u\ge2m_i$.
		Integrating the tail yields
		\[
			Q(M_{t_*}>K)=m_i^{-1}\E_P[M_{t_*}\1_{\{M_{t_*}>K\}}]
			\le C K^{1-\alpha}
		\]
		for all large $K$. Choose $K$ so that this probability is at most $1/10$.
		Combining the two estimates with \eqref{eq:envelope} gives $Q(E_i)\ge3/5$.
		On $E_i$ we have $c_*\le M_{t_*}\le K$. Since the density of $Q$ at $t_*$ is $M_{t_*}/m_i$,
		changing back to the original law gives \eqref{v:single}.

		We next consider two accepted marks and return to the original time and space coordinates.
		For the change at $i$, write $Z^i_t$ for the difference of the larger and smaller
		processes and $M^i_t$ for its mass at time $t\ge s_i$. Put $\ell_i=s_i+t_*$.
		We group pairs of accepted marks $i<j$ according to the dyadic classes $r\le\dist(i,j)<2r$,
		taking $r=1$ for all distances at least one. At time $s_j$ we know whether both marks were
		accepted and to which class the pair belongs. On this event we claim that
		\begin{equation}\label{v:simultaneous}
			\Prob(E_i\cap E_j\mid\mathcal F_{s_j})
			\le C \varepsilon^p r^{-a}M^i_{s_j\wedge\ell_i}.
		\end{equation}
		If $s_j-s_i\ge\tau_r$, success at $i$ implies $M^i_{s_j\wedge\ell_i}\ge c_*\tau_r^\beta$.
		The assertion now follows by applying \eqref{v:single} at $j$ and using \eqref{m:markmass}.

		In the remaining case $|x_i-x_j|\ge r$. We can therefore estimate the two masses
		using test functions with disjoint supports. For $k=i,j$ take a smooth function
		$0\le f_k\le1$ equal to one within $r/8$ of $x_k$, supported within $r/3$
		of $x_k$ and satisfying $\|f_k''\|_\infty\le Cr^{-2}$. Put $D^k_t=Z^k_t(f_k)$.
		Set $\sigma=\inf\{t\ge s_j:D^k_t<M^k_t/2\text{ for some }k\in\{i,j\}\}$,
		where $\inf\varnothing=\infty$. Before $\sigma$ the drift of $D^k$
		is $Z^k_t(f_k'')/2\le Cr^{-2}M^k_t\le2Cr^{-2}D^k_t$. After $s_j$ the two pairs are driven
		by the same noise. Since $f_if_j=0$ and the Poisson points occur at distinct times,
		the purely discontinuous martingale parts of $D^i$ and $D^j$ have no common jumps.
		The product formula therefore shows that $e^{-C(t-s_j)/r^2}D^i_tD^j_t$,
		stopped at $\sigma$, is a nonnegative local supermartingale for sufficiently large $C$.
		For $v=s_j+\tau_r$, localization and Fatou's lemma give
		\[
			\E[\1_{\{\sigma>v\}}D^i_v D^j_v\mid\mathcal F_{s_j}]
			\le C M^i_{s_j}m_j .
		\]
		Here $M^i_{s_j}$ includes the effect of the original mark at $s_j$ on the pair for $i$.
		Since $v-s_j\le v-s_i\le2\tau_r<t_*$, on $E_i\cap E_j$ we have by \eqref{v:success}
		that $\sigma>v$, $D^i_v\ge(3/4)c_*\tau_r^\beta$ and $M^j_v\le2D^j_v$.
		These conditions are $\mathcal F_v$-measurable. Also $E_j$ requires $M^j_{\ell_j}\ge c_*$,
		so the martingale property gives $\Prob(E_j\mid\mathcal F_v)\le M^j_v/c_*$.
		Restricting to the three conditions and conditioning at $s_j$ gives
		\[
			\Prob(E_i\cap E_j\mid\mathcal F_{s_j})
			\le C\tau_r^{-\beta}
			\E[\1_{\{\sigma>v\}} D^i_v D^j_v\mid\mathcal F_{s_j}]
			\le C\tau_r^{-\beta}M^i_{s_j}m_j .
		\]
		This proves \eqref{v:simultaneous}.

		Let $S:=\sum_i\1_{E_i}$ denote the number of successful marks.
		By \eqref{eq:packing} and \eqref{m:markmass}, $\sum_i m_i\le C$ pathwise.
		Indeed, all candidates lie in $[1,2]\times[-1/4,1/4]$, so $\dist(i,j)\le1$.
		Apply \eqref{eq:packing} with radius one at the first accepted mark, if any.
		Hence \eqref{v:single} and the first part of \eqref{eq:packing} imply $c\le\E S\le C$.
		For $i<j$ let $C_{ij}(r)$ be the event that both marks are accepted and their distance
		belongs to the class $r$. This event is in $\mathcal F_{s_j\wedge2}$, since the candidate
		list is complete at time $2$. On acceptance at $i$, $s_i\le s_j\wedge2$ and $\ell_i\le3$.
		Conditionally on $\mathcal F_{s_i}$, the mass process started at $s_i$ and stopped
		at $\ell_i$ is a true martingale by \eqref{m:heat}. With the mass terms set to zero off
		acceptance at $i$, optional sampling at $s_j\wedge2$ gives
		\[
			\begin{aligned}
				\E[\1_{C_{ij}(r)} M^i_{s_j\wedge\ell_i}]
				&=\E\!\left[\1_{C_{ij}(r)}
				\E[M^i_{\ell_i}\mid\mathcal F_{s_j\wedge2}]\right]\\
				&=\E[\1_{C_{ij}(r)} M^i_{\ell_i}] .
			\end{aligned}
		\]
		Here $s_j\le2$ on $C_{ij}(r)$, even though $s_j$ may exceed $\ell_i$.
		Multiplying \eqref{v:simultaneous} by $\1_{C_{ij}(r)}$, taking expectations
		and summing first over $j>i$ gives
		\[
			\begin{aligned}
				\sum_{j>i}\Prob(E_i\cap E_j\cap C_{ij}(r))
				&\le C r^{-a}\E\!\left[M^i_{\ell_i}
				\sum_{j>i}\varepsilon^p\1_{C_{ij}(r)}\right]\\
				&\le C r^{B-a}\E M^i_{\ell_i}.
			\end{aligned}
		\]
		Here we applied \eqref{eq:packing} with radius $2r$ (also for $r=1$ since $\dist(i,j)\le1$).
		As $\E M^i_{\ell_i}=\E m_i$ and $\sum_r r^{B-a}<\infty$, Tonelli's theorem gives
		\begin{equation}\label{v:second}
			\E S^2\le \E S+C\sum_r r^{B-a}\E\sum_i M^i_{\ell_i}
			=\E S+C\sum_r r^{B-a}\E\sum_i m_i\le C .
		\end{equation}

		The two paths agree before $s_i$ and remain ordered thereafter, so the difference of their
		masses has one sign throughout $[1,3]$. For $J\ge2$ we have $t_*\ge3/4$. On $E_i$,
		integrating the lower bound in \eqref{v:success} over elapsed times in $[1/2,3/4]$ gives
		\[
			|A_d(T_iN)-A_d(N)|\ge c_*2^{-\beta}/4=:c_{\rm sep} ,
		\]
		since $1\le s_i\le2$. Suppose now that $A_{d_J}$ is Cauchy in probability, with limit $A$.
		Then $A$ is measurable with respect to $N$ and integrable by Fatou's
		lemma and \eqref{m:heat}. Let $H_\kappa(N)=\E[A\mid N|_{\{z\ge\kappa\}}]$,
		choosing a version depending only on the restricted measure.
		As $\kappa\downarrow0$ these restrictions generate the Poisson $\sigma$-field,
		so $H_\kappa\to A$ in $L^1$. For fixed $\kappa$ and large $J$, $2z_\varepsilon<\kappa$
		and hence $H_\kappa(T_iN)=H_\kappa(N)$. Put $D=\{|A_d-H_\kappa|\ge c_{\rm sep}/2\}$.
		On $E_i$ the triangle inequality gives $\1_D(N)+\1_D(T_iN)\ge1$.
		As $T_i$ preserves the joint law of $N$ and the uniforms and leaves $E_i$ invariant,
		\[
			\E[\1_{E_i}\1_D(T_iN)]=\E[\1_{E_i}\1_D(N)].
		\]
		Summing over $i$ and applying the Cauchy--Schwarz inequality, we obtain
		\[
			c\le \E S\le 2\E[S\1_D]\le C\Prob(D)^{1/2}
		\]
		by \eqref{v:second}. But by taking $\kappa$ small and then $J$ large we can make
		the right-hand side arbitrarily small, a contradiction.

		We can therefore choose two sequences of cutoffs tending to zero for which the corresponding
		values of $A_d$ on the same noise differ by at least $\xi>0$ with probability at least
		$\xi$. We apply Steps~2--4 of the proof of Proposition~\ref{prop:existence} jointly
		to the two fields and $N$. Taking a diagonal subsequence over integer time horizons,
		we obtain two solutions $X^1,X^2$ driven by the same noise in the joint filtration.
		Since integration over $[1,3]\times\R$ is continuous in $L^1$, we obtain
		by the Portmanteau theorem
		\[
			\Prob\left\{\left|\int_1^3 (X^1_s(1)-X^2_s(1))\,\dd s\right|
			\ge\xi\right\}\ge\xi .
		\]
		Translating both processes back leaves the time interval unchanged and gives the same
		translated noise for both. The assertion follows from Tonelli's theorem.
	\end{proof}

	\begin{proof}[Proof of Theorem~\ref{thm:main}]
		Proposition~\ref{prop:spectral} gives continuity and strict decrease of $\Lambda_\alpha$.
		By Proposition~\ref{prop:certificate} in Section~\ref{sec:cert},
		$\Lambda_\alpha-1$ has opposite signs at the endpoints of \eqref{eq:enclosure}.
		Hence there is a unique $\alpha_c$ in this interval with $\Lambda_{\alpha_c}=1$. Weak
		existence for every $\mu\in\MF$ follows from Mytnik~\cite[Theorems~1.5 and~1.6]{Mytnik},
		as noted in Section~\ref{sec:regularization}. If $\alpha\le\alpha_c$,
		then $\Lambda\ge1$ and Proposition~\ref{prop:unique} gives~{\rm(i)}. If $\alpha>\alpha_c$,
		then $\Lambda<1$ and Proposition~\ref{prop:separation} gives~{\rm(ii)}.
		Since \eqref{eq:separation-times} rules out pathwise uniqueness for every nonzero initial
		measure in this range, no other value can satisfy both assertions. Finally,
		if $\mu=0$, \eqref{eq:conditional} implies that almost surely the total mass is zero
		at every nonnegative rational time. By right continuity, it is then zero at all times.
	\end{proof}

\end{document}